\documentclass{article}

\usepackage[utf8]{inputenc}
\usepackage[T1]{fontenc}
\usepackage{amsmath,amsfonts,amssymb}
\usepackage{amsthm,upref}
\usepackage[a4paper]{geometry}
\usepackage{color} 
\usepackage[dvipsnames]{xcolor}
\usepackage{graphicx}
\usepackage{subcaption}
\usepackage{tabularx,float}
\usepackage[hidelinks]{hyperref}
\usepackage{comment} 
\usepackage{tabularx} 
\usepackage{enumerate,mathrsfs}
\usepackage{bm} 

\usepackage{fullpage}

\newtheorem{thm}{Theorem}[section]

\newtheorem{proposition}[thm]{Proposition}

\newtheorem{lemma}[thm]{Lemma}
\newtheorem{remark}[thm]{Remark}

\newcommand{\eps}{\varepsilon}

\newcommand{\R}{\mathbb{R}}
\newcommand{\D}{{\mathrm D}}

\newcommand{\dd}{{\mathrm d}}
\newcommand{\transpose}{\textnormal{T}}
\newcommand{\e}{{\mathrm e}}

\usepackage{todonotes}

\title{On the Existence of Steady Flame Fronts in Multiple Asymptotic Regimes}
\author{S.~Jelbart\thanks{Adelaide University, School of Mathematical Sciences, Ingkarni Wardli, 5000 Adelaide, Australia. Email: sam.jelbart@adelaide.edu.au}}

\date{}

\begin{document}
	
	\maketitle
	
	\begin{abstract}
		We study travelling waves in a classical model of laminar flame propagation. In addition to the wave speed, there are two important parameters: the Lewis number/diffusivity ratio $\textup{Le}$ and the Zeldovich number $\beta$, which scales with the activation energy of the reaction. We consider two different regimes, both of which are relevant in applications: (i) $\sigma = 1 / \beta \ll 1$ with fixed $\eps = 1 / \textup{Le} > 0$, and (ii) $0 \leq \eps \ll 1$ and $0 < \sigma \ll 1$. In case (i), we present a rigorous proof for existence, as well as a rigorous asymptotic estimate for the minimum wave speed. These results compliment and extend existing results obtained with different methods in \cite{Berestycki1985}, and confirm the predictions of formal asymptotic methods. In case (ii) we identify three different regions $\mathcal R_1, \mathcal R_2, \mathcal R_3$ of the small parameter plane, and show that the structure of the wave as $(\eps, \sigma) \to (0,0)$ varies when $(0,0)$ is approached from within $\mathcal R_1, \mathcal R_2$ or $\mathcal R_3$. We present a rigorous proof for existence and novel asymptotic formulae for the minimum wave speed in $\mathcal R_1$ and $\mathcal R_3$. The proofs rely on geometric singular perturbation theory, geometric blow-up techniques and local normal forms to tackle a range of analytical obstacles which arise because of the presence of two small parameters, a singular exponential nonlinearity, nested slow manifolds and slow-fast dynamics beyond the standard form. More generally, this work shows how recent advances in the field can be used to shed new light on an important problem which dates back to the 1930s.
	\end{abstract}
	
	\bigskip
	
	\smallskip
	
	

\section{Introduction}
\label{sec:Introduction}

We study travelling waves in a well-known model for laminar flame propagation. The model can be formulated as a dimensionless system of reaction-diffusion equations of the form
\begin{equation}
	\label{eq:main_original}
	\theta_t = \theta_{xx} + \frac{1}{2} \theta \psi \sigma^{-2} \e^{- (1 - \theta) / \sigma } , \qquad 
	\psi_t = \eps \psi_{xx} - \frac{1}{2} \theta \psi \sigma^{-2} \e^{- (1 - \theta) / \sigma} ,
\end{equation}
where $x \in \R$, $t \geq 0$, $\theta = \theta(x,t) \in [0,1]$ is the so-called reduced temperature of the reaction, and $\psi = \psi(x,t) \in [0,1]$ is the reduced mass fraction associated with the reactive species, i.e.~with the fuel or oxidant. The reaction term derives from an Arrhenius law for a first order reaction with negligible heat loss, although it is subsequently adapted in order to resolve the so-called \textit{cold boundary difficulty}; further details are given in Section \ref{sec:main_results} below. The parameter $\varepsilon = \textup{Le}^{-1}$ is the inverse of the thermal diffusivity ratio $\textup{Le} > 0$, known as the \textit{Lewis number}, and $\sigma = \beta^{-1}$ is the inverse of the \textit{Zeldovich number} $\beta > 0$, which scales with the activation energy of the reaction.

There is a significant literature on the existence and stability of travelling waves in systems that are either equivalent or closely related to system \eqref{eq:main_original}; see e.g.~\cite{Clavin1985,Clavin2016,Williams1985} and the many references therein. Here we are interested in existence when either or both of the parameters $\sigma, \eps$ are small. We take a dynamical systems approach, based on the fact that the existence problem can be shown to be equivalent to the problem of identifying a heteroclinic connection between an unstable node $\mathcal Q_1:(0,0,1)$ and a saddle $\mathcal Q_2:(1,0,0)$ in the following system of ODEs:
\begin{equation}
	\label{eq:main_intro}
	\begin{split}
		\theta' &= \eps \eta , \\
		\eta' &= \eps \left[ c \eta - \frac{1}{2} \psi \theta \sigma^{-2} \e^{- (1 - \theta) / \sigma} \right] , \\
		\psi' &= - c - \eta + c ( \theta + \psi ) ,
	\end{split}
\end{equation}
where $c > 0$ denotes the wave speed associated with a travelling wave. 
Existing analyses indicate the existence of a family of travelling waves for all $c \geq \bar c > 0$ (we refer again to \cite{Clavin1985,Clavin2016,Williams1985}), where $\bar c$ denotes the minimum wave speed. We are primarily interested in what we refer to herein as \textit{strong heteroclinic connections} which correspond to travelling waves which propagate at the minimum wave speed $\bar c$. We also seek asymptotic estimates for $\bar c$ as a function of $\eps$ and $\sigma$. The problem is non-trivial due to the fact that system \eqref{eq:main_intro} is singularly perturbed with respect to both $\eps \to 0$ and $\sigma \to 0$. 

\begin{figure}[t!]
		\centering
		\begin{subfigure}[t]{0.35\textwidth}
			\centering
			\includegraphics[width=\textwidth]{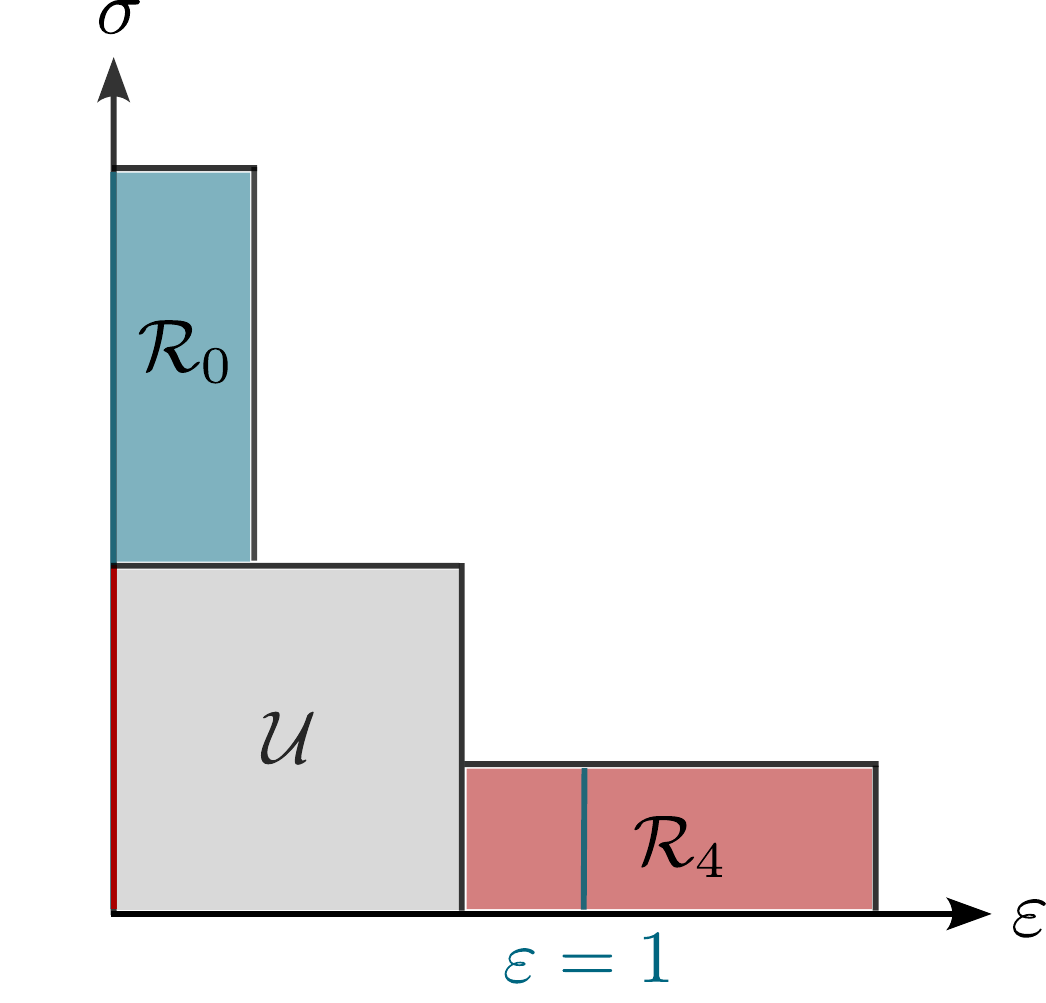}
			\caption{Pre-existing results.}
			\label{fig:par_plane_regions_old}
		\end{subfigure}
		\qquad \qquad
		\begin{subfigure}[t]{0.35\textwidth}
			\centering
			\includegraphics[width=\textwidth]{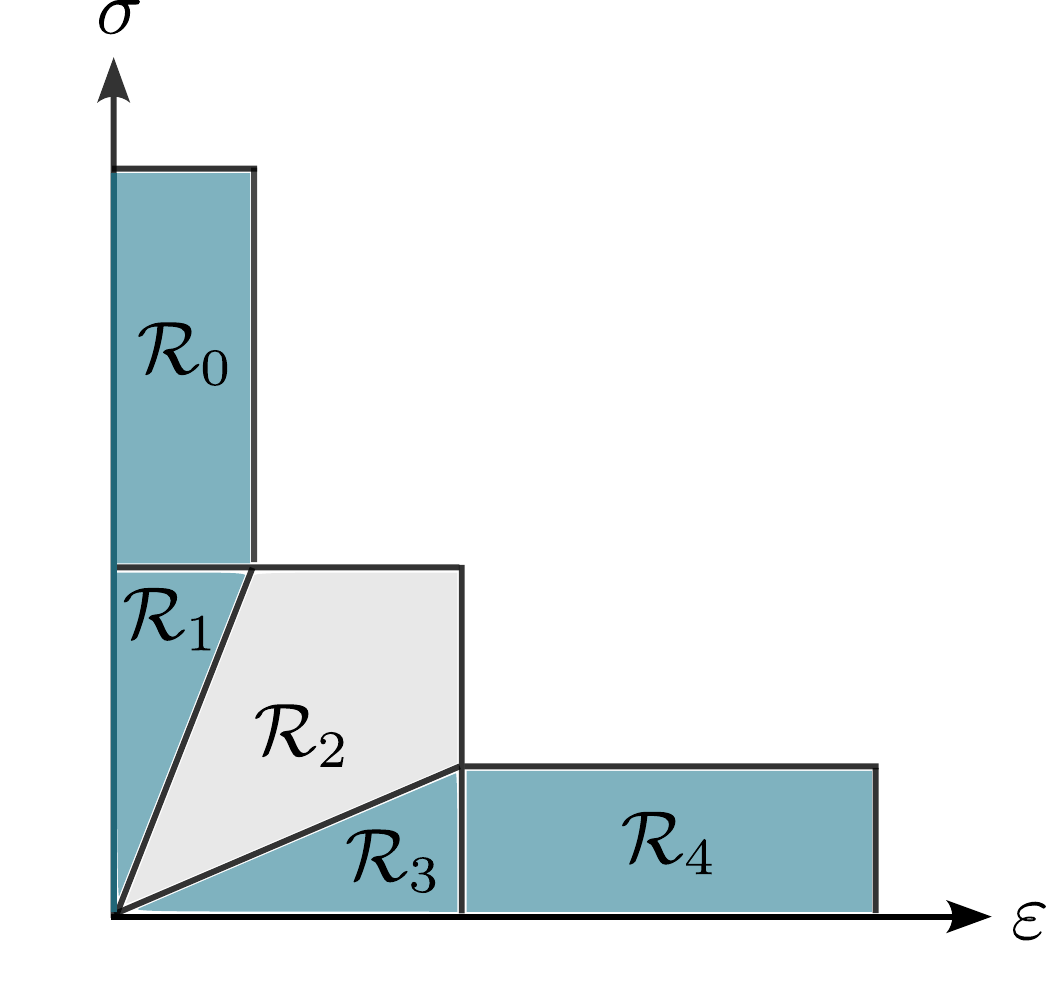}
			\caption{Results of this work.}
			\label{fig:par_plane_regions_now}
		\end{subfigure}
	\caption{(a) Schematic representation of our understanding of existence for travelling waves in system \eqref{eq:main_original} in different asymptotic regions of the $(\eps,\sigma)$-plane, thanks to pre-existing work. Existence has been shown rigorously using GSPT in shaded blue region $\mathcal R_0$ (when $0 \leq \eps \ll 1$ and $\sigma > 0$), and via GSPT and blow-up along the blue $\eps = 1$ slice of the shaded red region $\mathcal R_4$ (where $\eps > 0$ and $0 \leq \sigma \ll 1$). Rigorous results on existence and convergence as $\sigma \to 0$ from \cite{Berestycki1985} apply in $\mathcal R_4$, and formal asymptotic results based on HAEA apply in both $\mathcal R_4$ and along the red line shown for $\eps = 0$ and $0 < \sigma \ll 1$. Except for the line along $\eps = 0$, the author is unaware of rigorous or formal existence results in the neighbourhood $\mathcal U$ about $(0,0)$. (b) Contributions of this work; the colour-coding is the same. We prove rigorous results which complement the results from \cite{Berestycki1985} and the HAEA analyses in $\mathcal R_4$ (hence why this region is now shown in blue), as well as novel and rigorous asymptotic results in the sectors $\mathcal R_1, \mathcal R_3 \subset \mathcal U$.}
	\label{fig:par_plane_regions}
\end{figure}

The relevant aspects of our current understanding when either or both of $\eps, \sigma$ are asymptotically small are summarised in Figure \ref{fig:par_plane_regions_old}, and outlined in the text below. Note the colour-coding for different asymptotic regimes. Regions for which there are rigorous results based on Geometric Singular Perturbation Theory (GSPT) \cite{Fenichel1979,Jones1995,Kuehn2015,Wechselberger2019} and geometric blow-up techniques \cite{Dumortier1996,Kristiansen2019c,Krupa2001a} are shown in blue. The shaded red region is described by the results in \cite{Berestycki1985} (see below for details) and formal asymptotic findings based on \textit{High Activation Energy Asymptotics (HAEA)} \cite{Clavin2016,Williams1985,Zeldovich1938}. Finally, regions for which we have neither rigorous nor formal asymptotic results are shaded grey. It is worth noting that many of these results were derived for systems that are closely related (rather than identical) to system \eqref{eq:main_original}. Their inclusion here is justified by an informed expectation that their counterpart should also hold, with minor adaptations, for system \eqref{eq:main_original}; the differences between the models being compared here stem from the way in which the cold boundary difficulty is resolved, and the consequences of alternative formulations only arise at higher asymptotic orders.

\begin{figure}[t!]
	\centering
	\includegraphics[scale=0.35]{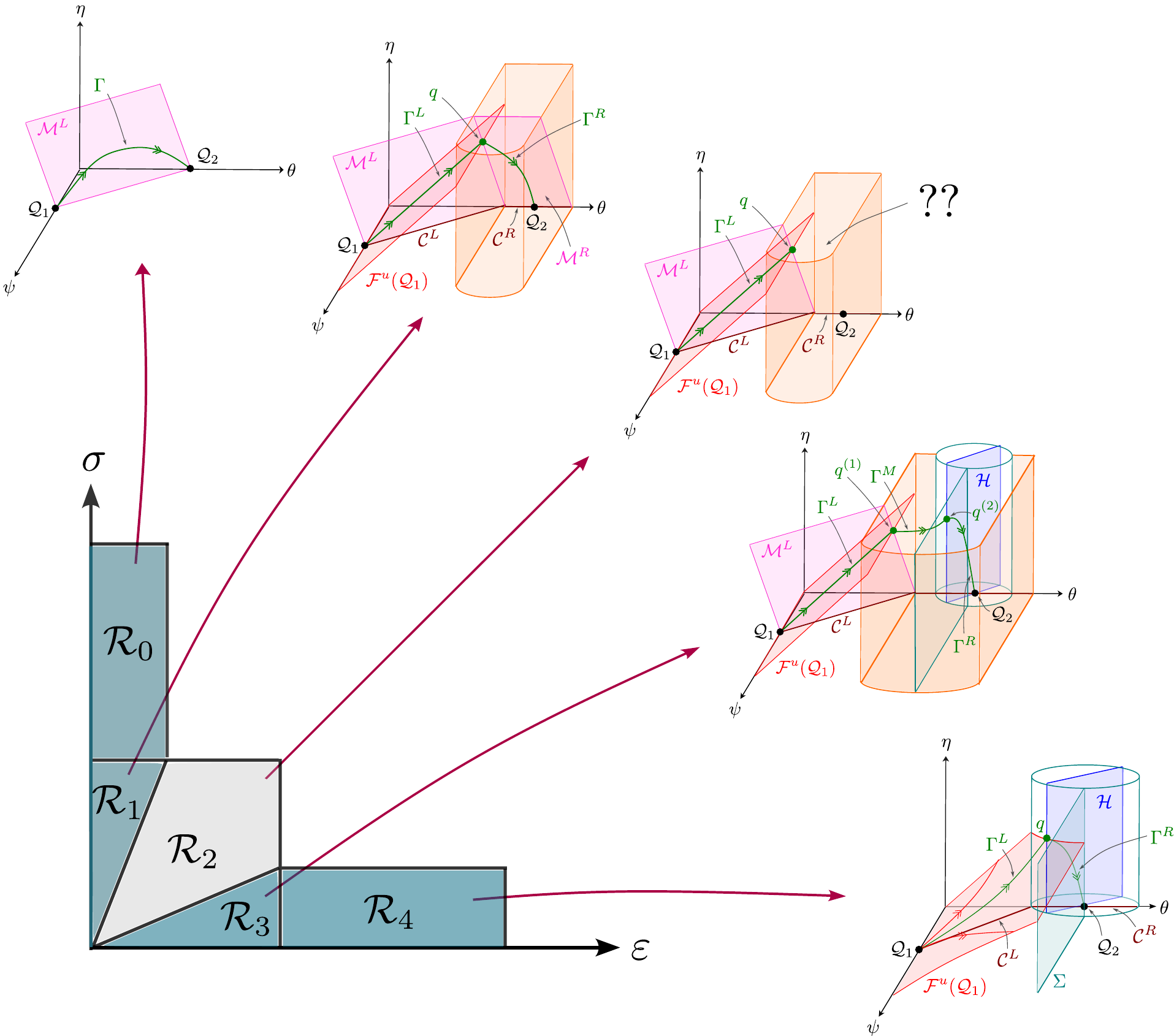}
	\caption{Schematic representation of the singular geometry and dynamics in each of the asymptotic regimes $\mathcal R_i$, $i \in \{0,1,2,3,4\}$. All of the objects appearing in the figure are identified in the text; here it suffices to observe the different structure associated with the singular heteroclinic orbit $\Gamma$, shown here in green, which (i) connects the node $\mathcal Q_1$ to the saddle $\mathcal Q_2$, and (ii) is later shown to perturb to the travelling wave solution of interest. Existence in $\mathcal R_0$, where $\Gamma$ consists of only one segment, was shown in \cite{Ghazaryan2012}. 
	Geometric blow-up transformations are required in order to resolve degeneracies associated with the singular exponential nonlinearity in the reaction term when $0 < \sigma \ll 1$, i.e.~in the remaining four regions $\mathcal R_i$ ($i \geq 1$). In this work, we present distinct constructions for $\Gamma$ in $\mathcal R_1$, $\mathcal R_3$ and $\mathcal R_4$, and prove that $\Gamma$ perturbs to the travelling wave of interest in each of these three regions. The author was unable to construct a singular orbit $\Gamma$ in $\mathcal R_2$; the `missing piece' is indicated with question marks. We have also permitted a slight abuse of notation by denoting the vertical axis by $\eta$ in all $5$ regimes; in later sections, this axis is scaled in an $(\eps,\sigma)$-dependent way in different asymptotic regimes $\mathcal R_i$.}
	\label{fig:par_plane_regions_new}
\end{figure}

The infinite Lewis number case with $\eps = 0$ ($\textup{Le} = \infty$), and the neighbouring asymptotic regime $0 < \eps \ll 1$ ($1 \ll \textup{Le} < \infty$), 
is relevant in applications which involve the burning of high density fluids at high temperatures \cite{Balasuriya2007,Clavin2016,Ghazaryan2012,Williams1985}. Rigorous proofs for existence, linear and nonlinear stability can be found in the work of Jones and Ghazaryan; see \cite{Ghazaryan2012} for an existence proof using GSPT, and \cite{Ghazaryan2009,Ghazaryan2009b} for results on linear and nonlinear stability. The existence proof in \cite{Ghazaryan2012} utilises the slow-fast structure of system \eqref{eq:main_intro} in the region labelled $\mathcal R_0$ in Figures \ref{fig:par_plane_regions}-\ref{fig:par_plane_regions_new}. In particular, for fixed $\sigma > 0$, system \eqref{eq:main_intro} has a normally repelling critical manifold $\mathcal M$ when $\eps = 0$, which by Fenichel theory \cite{Fenichel1979,Jones1995} perturbs to a nearby slow manifold $\mathcal M_\eps$ for all $0 \leq \eps \ll 1$; see Figure \ref{fig:par_plane_regions_new} for a sketch of the geometry and dynamics in the singular limit.\footnote{In the formulation of the problem presented in \cite{Ghazaryan2012}, the slow manifold $\mathcal M_\eps$ is normally \textit{attracting}, not repelling. We present the time-reversed case here to simplify comparisons with the other results of this work.} This allowed the authors to establish existence via a Melnikov-type argument in a planar system which governs the slow flow on $\mathcal M_\eps$. While \cite{Ghazaryan2012} does not provide a leading order estimate for the minimum wave speed $\bar c$ as $\eps \to 0$, an empirical estimate in this regime can be found in the earlier work \cite{Balasuriya2007}. Interestingly, this work also showed that the leading order correction to $\bar c$ is proportional to the \textit{ratio} $\beta / \textup{Le} = \eps / \sigma$. They noted that correction terms that scale with the ratio $\beta / \textup{Le}$ had, to the best of their knowledge, not appeared in the literature. One of the contributions of this article will be to explain why this is natural when both $\eps$ and $\eps / \sigma$ are small.

The asymptotic regime $0 < \sigma \ll 1$ ($1 \ll \beta < \infty$) corresponds to a reaction rate with high activation energy. This regime is particularly relevant in combustion theory, and has received considerable attention since the pioneering work of Zeldovich and Frank-Kamenetskii in the 1930s \cite{Zeldovich1938}. We refer to this as the \textit{ZFK regime}. 
One of the key insights of \cite{Zeldovich1938} was that the limit as $\sigma \to 0$ leads to a separation between convective-diffusive and reactive-diffusive zones when $\theta < 1$ and $\theta = 1 + \mathcal O(\sigma)$ respectively, due to the singular exponential term $\e^{-(1-\theta) / \sigma}$ in the reaction. This inspired a substantial body of formal asymptotic work based on HAEA; the reader is referred again to \cite{Clavin1985,Clavin2016,Williams1985} for significant coverage of the results that have been obtained in this area. Analyses based on HAEA point to the existence of travelling waves in the shaded red region denoted by $\mathcal R_4$ in Figure \ref{fig:par_plane_regions_old}. These results include explicit parameterisations for the relevant solutions at the formal leading order as $\sigma \to 0$, as well as asymptotic estimates for $\bar c$ as $\sigma \to 0$ with $\eps > 0$ fixed. Some of these findings were rigorously justified in \cite{Berestycki1985}. Among other things, the authors in \cite{Berestycki1985} proved the existence of travelling waves which converge to a limiting profile that features a jump discontinuity in the derivative, for a limiting wave speed that agrees with formal leading order predictions for $\bar c$ based on HAEA. This was achieved by (i) reformulating the travelling-wave equations as a nonlinear fixed-point problem on a bounded interval and using Leray–Schauder degree theory to establish existence, and (ii) using a priori estimates that are uniform in the domain size to extend this result to the unbounded domain. Despite the results in \cite{Berestycki1985} and the wealth of formal asymptotic results based on HAEA, however, rigorous treatments based on GSPT in the ZFK strip which would parallel Jones \& Ghazaryan's results in $\mathcal R_0$ appear to be lacking, possibly due to the singular exponential term (singularities of this kind have traditionally been seen as obstacles to analyses based on GSPT and geometric blow-up). A notable exception and precursor to this work is \cite{Jelbart2025b}, where the authors proved existence in the unity Lewis number case with $\eps = 1$ using GSPT and geometric blow-up; hence the single blue line segment shown in Figure \ref{fig:par_plane_regions}. This followed from a string of publications over the last decade which have shown how the dynamics due to singular exponential terms can be analysed using geometric blow-up techniques, see e.g.~\cite{Bossolini2017b,Jelbart2022c,Kristiansen2017,Kristiansen2020,Kristiansen2026}.

Finally, aside from the formal analyses which contain results on existence when $\eps = 0$ and $0 < \sigma \ll 1$ (justifying the red line up to but not including $(0,0)$ in Figure \ref{fig:par_plane_regions_old}), for which we refer to e.g.~\cite{Weber1997}, the author is unaware of results in the neighbourhood about $(0,0)$, denoted by $\mathcal U$ and shaded grey in Figure \ref{fig:par_plane_regions_old}, which corresponds to the doubly asymptotic regime where $0 \leq \eps \ll 1$ and $0 < \sigma \ll 1$.

\

This work builds and improves upon the situation in Figure \ref{fig:par_plane_regions_old}, and culminates in an understanding that is summarised in Figure \ref{fig:par_plane_regions_now}. This involves the following contributions in particular:
\begin{itemize}
	\item[(i)] A rigorous geometric treatment in the ZFK regime when $\eps > 0$ is arbitrary but fixed (region $\mathcal R_4$ in Figure \ref{fig:par_plane_regions_now});
	\item[(ii)] A rigorous geometric extension of Jones \& Ghazaryan's results in $\mathcal R_0$ into the sector $\mathcal R_1 \subset \mathcal U$ within which $\eps / \sigma \ll 1$, shown in Figure \ref{fig:par_plane_regions_now};
	\item[(iii)] A rigorous geometric extension of the results in $\mathcal R_4$ (described in (i)) into the sector $\mathcal R_3 \subset \mathcal U$ within which $\sigma / \eps \ll 1$, shown in Figure \ref{fig:par_plane_regions_now}. 
\end{itemize}
We also provide rigorous asymptotic estimates for the minimum wave speed $\bar c$ in all three cases. To the best of the author's knowledge, the estimates in $\mathcal R_1$ and $\mathcal R_3$ are novel.

All of the results are derived using GSPT, the geometric blow-up method and normal forms. Thus, this work can be seen as a natural continuation of the work in \cite{Jelbart2025b}. Similar methods have proven to be useful in other problems from combustion theory, e.g.~in the study of detonation and deflagration waves in reacting-gas models \cite{Brauner2026,Gasser1993,Gasser2016}. From a mathematical point of view, a key contribution of this work is that it demonstrates the utility of recent advances in these areas which allow for the rigorous, geometric treatment of non-trivial problems with multiple singular limits, singular exponential nonlinearities, slow-fast dynamics beyond the standard form and three time-scale dynamics; all of these features will arise in the course of the analysis. For the reader who is well-versed in this area, the singular geometry and dynamics associated with system \eqref{eq:main_intro} in each asymptotic regime $\mathcal R_i$, $i \in \{0,1,2,3,4\}$, is sketched in Figure \ref{fig:par_plane_regions_new}. All of the dynamical objects that are indicated in the figure will be identified in the manuscript; here it is sufficient to note that the (singular and concatenated) heteroclinic orbit which one aims to understand the perturbation of is shown in green, and that the shaded orange and cylindrical surfaces are blow-up manifolds that are needed to resolve the boundary layer structure near $\theta = 1$. As noted above, the singular geometry and dynamics in $\mathcal R_0$ was described in \cite{Ghazaryan2012}. The situation in the remaining regimes $\mathcal R_i$ are considered in this work.

The results for fixed $\eps > 0$ and $0 < \sigma \ll 1$, i.e.~in region $\mathcal R_4$, are obtained by extending the approach applied to the `gaseous case' with $\eps = 1$ in \cite{Jelbart2025b}. When $\eps = 1$, there is a symmetry which allows for the reduction of system \eqref{eq:main_original} to a single reaction-diffusion equation. This reduction is no longer possible when $\eps \neq 1$. Nevertheless, 
the overall approach in \cite{Jelbart2025b}, which is based upon the application of the geometric blow-up method to resolve a singular exponential nonlinearity as in e.g.~\cite{Jelbart2025b,Jelbart2022c,Kristiansen2017}, can be applied in order to obtain a rigorous geometric characterisation here as well. 

The results in $\mathcal U$ are more difficult to obtain, since both $\eps$ and $\sigma$ are small in these regimes. Singular perturbation problems with multiple small parameters are expected to exhibit different singular limits when the limit is taken along paths contained in different regions of the small parameter plane \cite{Jelbart2026b,Baumgartner2024,deMaesschalck2011,Jelbart2026,Kristiansen2024,Kuehn2022b}. In order to keep track of the different possibilities, we perform a preliminary blow-up in the $(\eps, \sigma)$-parameter space, and then proceed to study the dynamics in parameter charts which correspond to regions of the $(\eps, \sigma)$-plane where $0 \leq \eps \ll \sigma \ll 1$, $0 < \eps \sim \sigma \ll 1$ and $0 < \sigma \ll \eps \ll 1$; the corresponding analyses are used in order to describe the dynamics and singular limits in the regions denoted $\mathcal R_1$, $\mathcal R_2$ and $\mathcal R_3$ in Figures \ref{fig:par_plane_regions}-\ref{fig:par_plane_regions_new}. The conceptual appeal of this approach was nicely illustrated in the recent work \cite{Baumgartner2024}. We provide a rigorous proof and characterisation of travelling waves in $\mathcal R_1$ and $\mathcal R_3$. This includes rigorous asymptotic estimates for $\bar c$ as a function of $(\eps_1, \sigma)$ where $\eps_1 = \eps / \sigma$ in $\mathcal R_1$, and $(\eps, \sigma_3)$ where $\sigma_3 = \sigma / \eps$ in $\mathcal R_3$. Unfortunately, the author was unable to obtain analogous results in $\mathcal R_2$: although it is possible to identify a blown-up space within which the dynamics are resolved in the relevant domains, it still remains to identify a candidate heteroclinic orbit with the relevant properties in the reactive-diffusive zone. This is why there are question marks in Figure \ref{fig:par_plane_regions_new}. Questions which relate to the problems identified in $\mathcal R_2$ are deferred to future work.

\

The rest of the paper is structured as follows: in Section \ref{sec:main_results} we formulate the problem in dynamical systems terms, and state our main results on the existence of travelling waves in $\mathcal R_1$ and $\mathcal R_4$. Section \ref{sec:ZFK_proof} contains the geometric blow-up and proof of our main result in the ZFK strip, i.e.~in region $\mathcal R_4$. Section \ref{sec:proofs_U} contains the geometric blow-up analysis when both $\eps, \sigma \ll 1$, i.e.~in $\mathcal U$, as well as proofs for our main results in $\mathcal R_1$ and $\mathcal R_3$. We conclude with a summary and outlook in Section \ref{sec:conclusion}.

\section{Problem formulation and the main results}
\label{sec:main_results}

As noted in Section \ref{sec:Introduction}, we look for travelling waves in the reaction-diffusion system defined by
\[
\theta_t = \theta_{xx} + \frac{1}{2} \theta \psi \sigma^{-2} \e^{- (1 - \theta) / \sigma } , \qquad 
\psi_t = \eps \psi_{xx} - \frac{1}{2} \theta \psi \sigma^{-2} \e^{- (1 - \theta) / \sigma} ,
\]
where $x \in \R$, $t \geq 0$, $\theta = \theta(x,t) \in [0,1]$ and 
$\psi = \psi(x,t) \in [0,1]$. 
We assume that $0 < \sigma \ll 1$ throughout. Thus, we are considering the case of high activation energy; the so-called \textit{ZFK regime}. We work with a larger parameter interval for $\eps$, and consider $\eps \in [0,M]$ for some fixed but not necessarily small $M > 0$. This will include, but is not limited to, the case with $0 \leq \eps \ll 1$. 

\begin{remark}
	Requiring $\eps \in [0,M]$ and $0 < \sigma \ll 1$ means that we have restricted to a subset of the $(\eps, \sigma)$-plane which contains the regions $\mathcal R_i$ with $i = 1,2,3,4$ in Figure \ref{fig:par_plane_regions}, but not $\mathcal R_0$ (which has already been treated in \cite{Ghazaryan2012}).
\end{remark}

The travelling wave problem can be recast as a steady-state problem in the usual fashion by introducing $z = x + c t$, where $c>0$ is the wave speed to be solved for, and considering the coupled ODE system
\begin{equation}
	\label{eq:2nd_order_odes}
	\theta_{zz} - c \theta_z + \frac{1}{2} \theta \psi \sigma^{-2} \e^{- (1 - \theta) / \sigma } = 0 , \qquad 
	\eps \psi_{zz} - c \psi_z - \frac{1}{2} \theta \psi \sigma^{-2} \e^{- (1 - \theta) / \sigma} = 0 .
\end{equation}
We look for travelling wave solutions $(\theta(z), \psi(z))$ which satisfy the end-state conditions
\[
\lim_{z \to -\infty} (\theta(z), \psi(z)) = (0, 1) , \qquad 
\lim_{z \to +\infty} (\theta(z), \psi(z)) = (1, 0) ,
\]
and
\[
\lim_{z \to \pm \infty} (\dot \theta(z), \dot \psi(z)) = (0, 0) ,
\]
where the dot denotes differentiation with respect to $z$. This is a particularly delicate problem when both $\eps$ and $\sigma$ are small, because system \eqref{eq:2nd_order_odes} is singularly perturbed with respect to both $\eps \ll 1$ and $\sigma \ll 1$. 
The $\sigma \to 0$ limit in particular leads to a boundary layer structure because
\[
\lim_{\sigma \to 0} \e^{-(1 - \theta) / \sigma} = 
\begin{cases}
	0, & \theta < 1, \\
	1, & \theta = 1.
\end{cases}
\]
Beginning with Zeldovich and Frank-Kamenetskii's work in the 1930's \cite{Zeldovich1938}, formal asymptotic analyses have taken this into account by distinguishing the \textit{convective-diffusive} and \textit{reactive-diffusive} zones, which are characterised by $\theta < 1$ and $\theta = 1 + \mathcal O(\sigma)$ as $\sigma \to 0$ respectively.

\begin{remark}
	\label{rem:reaction}
	A `more physical model' for the reaction rate is $\tfrac{1}{2} \psi \sigma^{-2} \e^{- (1 - \theta) / \sigma }$, as opposed to the form $\tfrac{1}{2} \theta \psi \sigma^{-2} \e^{- (1 - \theta) / \sigma }$ which appears in system \eqref{eq:main_original}; see e.g.~\cite{Clavin1985,Clavin2016,Williams1985} and the references therein. The extra factor of $\theta$ is included to side-step the so-called \textit{cold boundary difficulty}, which arises in the former case because $\tfrac{1}{2} \psi \sigma^{-2} \e^{- (1 - \theta) / \sigma} = \tfrac{1}{2} \sigma^{-2} \e^{-1/\sigma} > 0$ is non-zero at the unburnt state $(\theta, \psi) = (0,1)$, which makes the travelling wave problem formulated above ill-posed. Although it is somewhat artificial to include the extra factor of $\theta$, it is not expected to have a significant impact on the dynamics because (i) the reaction term is exponentially small as $\sigma \to 0$ on $\theta < 1$, and (ii) $\theta \sim 1$ in the reactive-diffusive zone, so that $\tfrac{1}{2} \psi \sigma^{-2} \e^{- (1 - \theta) / \sigma} \sim \tfrac{1}{2} \theta \psi \sigma^{-2} \e^{- (1 - \theta) / \sigma}$. The most common alternative to resolving the cold-boundary difficulty is to introduce an ignition temperature/cut-off, see e.g.~\cite{Buckmaster1982,Clavin1984}. We have chosen not to incorporate the cut-off for simplicity, however, we believe that it could be incorporated here using the GSPT and geometric blow-up based approach which has been developed and applied in e.g.~\cite{Dumortier2010,Popovic2007,Popovic2011,Popovic2024}.
\end{remark}

Now let $\eta = \dot \theta$ and $\phi = \dot \psi$, and consider system \eqref{eq:2nd_order_odes} as a first order system of the form
\begin{equation}
	\label{eq:existence_system_4d}
	\begin{split}
		\dot \theta &= \eta , \\
		\dot \eta &= c \eta - \frac{1}{2} \theta \psi \sigma^{-2} \e^{- (1 - \theta) / \sigma} , \\
		\dot \psi &= \phi , \\
		\eps \dot \phi &= c \phi + \frac{1}{2} \theta \psi \sigma^{-2} \e^{- (1 - \theta) / \sigma} .
	\end{split}
\end{equation}
Here, travelling waves correspond to heteroclinic connections between the equilibria $Q_1 : (0, 0, 1, 0)$ and $Q_2 : (1, 0, 0, 0)$. System \eqref{eq:existence_system_4d} can be reduced to a $3$-dimensional system using the conserved quantity $\eta + \eps \phi - c ( \theta + \psi )$ (the existence of this quantity follows from the fact that the reaction term cancels when the two equations in \eqref{eq:main_original} are added together). Since we require that $Q_1$ and $Q_2$ are in the level set of interest, solutions of interest satisfy $\eta + \eps \phi - c ( \theta + \psi ) = - c$. This allows us to eliminate the $\phi$ equation by setting
\[
\eps \phi = c (\theta + \psi) - \eta - c .
\]
We therefore consider the $3$-dimensional system
\[
\begin{split}
	\dot \theta &= \eta , \\
	\dot \eta &= c \eta - \frac{1}{2} \theta \psi \sigma^{-2} \e^{- (1 - \theta) / \sigma} , \\
	\eps \dot \psi &= - c - \eta + c ( \theta + \psi ) .
\end{split}
\]
If we write this on the $\zeta = z / \eps$ scale, we arrive at system \eqref{eq:main_intro}, i.e.~at
\begin{equation}
	\label{eq:main}
	\begin{split}
		\theta' &= \eps \eta , \\
		\eta' &= \eps \left[ c \eta - \frac{1}{2} \psi \theta \sigma^{-2} \e^{- (1 - \theta) / \sigma} \right] , \\
		\psi' &= - c - \eta + c ( \theta + \psi ) ,
	\end{split}
\end{equation}
where the prime denotes differentiation with respect to $\zeta$. As noted in Section \ref{sec:Introduction}, system \eqref{eq:main} has two equilibria, $\mathcal Q_1 : (0, 0, 1)$ and $\mathcal Q_2 : (1, 0, 0)$. These correspond to the equilibria $Q_1$ and $Q_2$ in system \eqref{eq:existence_system_4d} respectively.

The Jacobian at $\mathcal Q_1$ has eigenvalues
\[
\lambda_1 = c, \qquad 
\lambda_2 = \frac{\eps}{2} \left( c + \sqrt{c^2 - 2 \sigma^{-2} \e^{-1/\sigma}} \right) , \qquad 
\lambda_3 = \frac{\eps}{2} \left( c - \sqrt{c^2 - 2 \sigma^{-2} \e^{-1/\sigma}} \right) .
\]
Notice that $\lambda_1, \lambda_2, \lambda_3 > 0$ for all fixed $c >0$ and $(\eps, \sigma) \in (0,\eps_0) \times (0,\sigma_0)$ with sufficiently small $\eps_0, \sigma_0 > 0$, that $\lambda_2 \sim \eps c$ and $\lambda_3 \sim 0$ as $\sigma \to 0$, and that both $\lambda_2, \lambda_3 \to 0$ as $\eps \to 0$. 
The first of these properties implies that $\mathcal Q_1$ is an unstable node, and the second implies the existence of a unique $2$-dimensional strong unstable manifold $W^{uu}(\mathcal Q_1)$ which is tangent to the $2$-dimensional plane spanned by the eigenvectors associated with $\lambda_1$ and $\lambda_2$ for each fixed $\eps > 0$. Due to the third property, care must be taken to ensure that $W^{uu}(\mathcal Q_1)$ can be controlled in a uniform way when $0 \leq \eps \ll 1$. For the sake of exposition we shall assume for the moment that this is possible; further details will be given in Section \ref{sec:CV_zone} (Lemma \ref{lem:unstable_manifold_cv_zone} in particular).

The eigenvalues associated with the Jacobian at $\mathcal Q_2$ are roots $\lambda_i$, $i \in \{1,2,3\}$ of the cubic polynomial
\[
p(\lambda) := \lambda^3 - c (1 + \eps) \lambda^2 + \eps \left(c^2 - \frac{1}{2} \sigma^{-2} \right) \lambda + \frac{1}{2} c \eps^2 \sigma^{-2} .
\]
In this case, direct calculations show that the corresponding trace and determinant satisfy
\[
\lambda_1 + \lambda_2 + \lambda_3 = c ( 1 + \eps ) > 0, \qquad 
\lambda_1 \lambda_2 \lambda_3 = - \frac{1}{2} c \eps^2 \sigma^{-2} < 0,
\]
respectively, which implies that $\mathcal Q_2$ is saddle-type with a $1$-dimensional ($2$-dimensional) stable (unstable) manifold $W^s(\mathcal Q_2)$ ($W^u(\mathcal Q_2)$).

Travelling wave solutions to system \eqref{eq:main_original} correspond to heteroclinic connections from $\mathcal Q_1$ to $\mathcal Q_2$. Such solutions must necessarily connect to $\mathcal Q_2$ along $W^s(\mathcal Q_2)$. Given that $\dim (W^u(\mathcal Q_1)) = 3$, (physically relevant) heteroclinic connections are expected to exist for all wave speeds $c$ that are greater than some minimum wave speed $\bar c$. 
Existing analyses \cite{Clavin2016,Jelbart2025b,Williams1985} suggest that the heteroclinic connection corresponding to the minimum wave speed will lie in the intersection $W^{uu}(\mathcal Q_1) \cap W^s(\mathcal Q_2)$. In this case, we refer to the relevant trajectory as a \textit{strong heteroclinic connection}. Our primary aim from this point on is to find and characterise strong heteroclinic connections between $\mathcal Q_1$ and $\mathcal Q_2$ in system \eqref{eq:main} with $0 < \sigma \ll 1$ and $\eps \in [0, M]$.

\subsection{Main results}
\label{sub:main_results}

\begin{figure}[t!]
	\centering
	\includegraphics[scale=0.35]{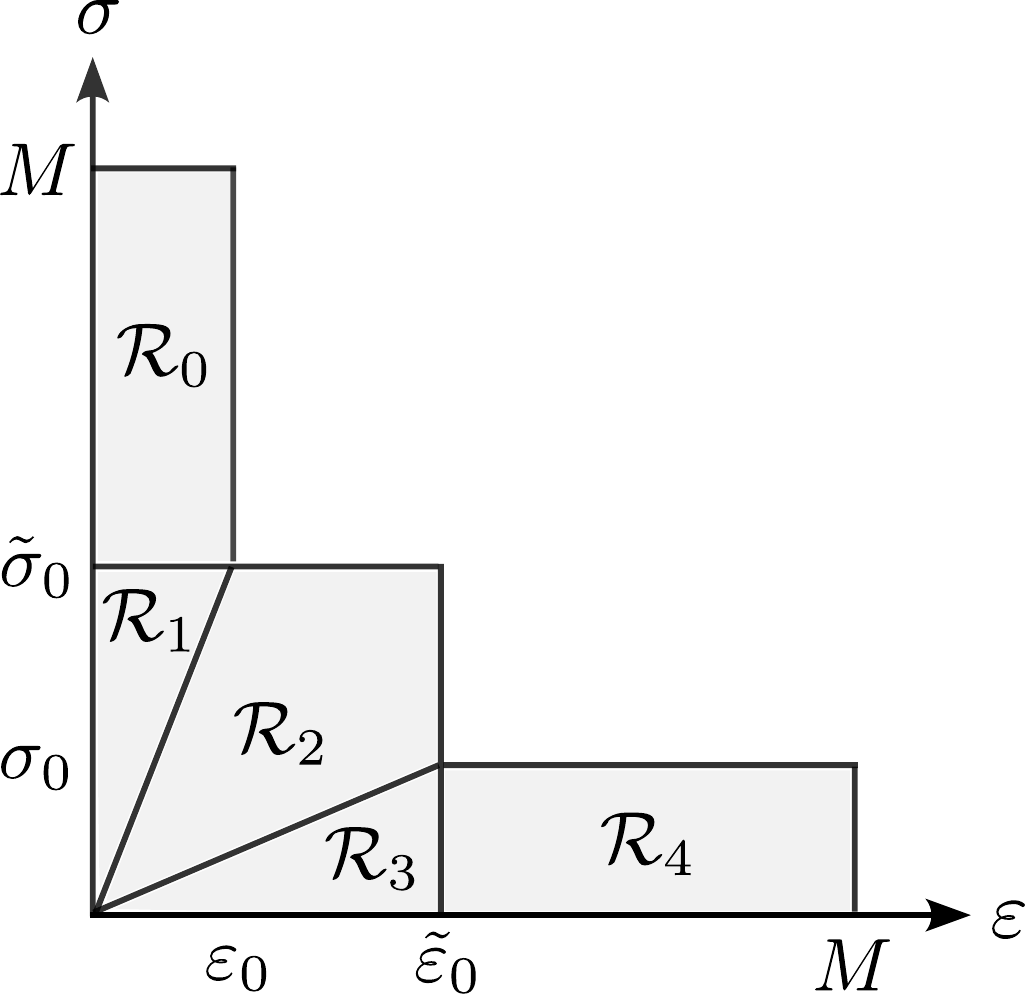}
	\caption{The asymptotic regions $\mathcal R_i$, $i \in \{0, 1, 2, 3, 4\}$, along with the constants $\eps_0, \tilde \eps_0, \sigma_0, \tilde \sigma_0, M > 0$ used to define them.}
	\label{fig:sectors}
\end{figure}

In order to state the main results, it will be helpful to define the regions $\mathcal R_i$ more precisely. Let $M, \tilde \eps_0, \eps_0, \tilde \sigma_0, \sigma_0$ be positive constants satisfying
\[
M > \tilde \eps_0 > \eps_0 > 0, \qquad 
M > \tilde \sigma_0 > \sigma_0 > 0.
\]
Now write $\mathcal U := [0,\tilde \eps_0) \times (0, \tilde \sigma_0)$, and define regions $\mathcal R_0$ and $\mathcal R_4$ via
\[
\mathcal R_0 := [0,\eps_0) \times [\tilde \sigma_0,M] , \qquad
\mathcal R_4 := [\tilde \eps_0,M] \times (0,\sigma_0) ,
\]
see Figure \ref{fig:sectors}. The `sectors' $\mathcal R_1, \mathcal R_2$ and $\mathcal R_3$ can be defined via
\[
\begin{split}
	\mathcal R_1 &:= \{ (\eps, \sigma) \in \mathcal U : 0 \leq \eps < \beta_1 \sigma \} , \\
	\mathcal R_2 &:= \{ (\eps, \sigma) \in \mathcal U : \beta_3 \eps \leq \sigma \leq \eps / \beta_1 \} , \\
	\mathcal R_3 &:= \{ (\eps, \sigma) \in \mathcal U : 0 < \sigma \leq \beta_3 \eps \} , 
\end{split}
\]
where we are free to choose $\beta_1 = \eps_0 / \tilde \sigma_0 > 0$ and $\beta_3 = \sigma_0 / \tilde \eps_0 > 0$ as in Figure \ref{fig:sectors}.

\

Our first result asserts the existence of a strong heteroclinic connection in the ZFK strip, i.e.~in region $\mathcal R_4$.

\begin{thm}
	\label{thm:main_0}
	\textup{(Travelling waves in $\mathcal R_4$)}
	Fix $\eps > 0$. Then there exists a $\sigma_0 > 0$ and a $C^0$-continuous function $\bar c : [0, \sigma_0) \to \R$ such that for all $\sigma \in (0, \sigma_0)$ system \eqref{eq:main} has a strong heteroclinic connection $\Gamma_\sigma$ between $\mathcal Q_1$ and $\mathcal Q_2$ when $c = \bar c(\sigma)$. Moreover,
	\begin{equation}
		\label{eq:wave_speed_ZFK_strip}
		\bar c(0) = \eps^{-1/2} 
	\end{equation}
	and $\Gamma_\sigma \to \Gamma_0 = \Gamma^L \cup \Gamma^R$ in Hausdorff distance as $\sigma \to 0$, where
	\begin{equation}
		\label{eq:Gamma_0_ZFK_strip}
		\Gamma^L := \left\{ \left(\theta, \eps^{-1/2} \theta, 1 - \theta^{1/\eps} \right) : \theta \in [0,1] \right\} , \qquad
		\Gamma^R := \left\{ (1, \eta, 0) : \eta \in \left[0, \eps^{-1/2} \right] \right\} .
	\end{equation}
	If $c \neq \bar c(\sigma)$ and $\sigma \in (0, \sigma_0)$, there is no strong heteroclinic connection.
\end{thm}

\begin{remark}
	\label{rem:previous_results}
	See \cite[Sec.~8.2.3]{Clavin2016} for a formal leading order construction in the ZFK strip which applies to the closely related problem defined by \eqref{eq:main_original} except with the reaction term in Remark \ref{rem:reaction}. It is also worth comparing Theorem \ref{thm:main_0} with the results in \cite{Berestycki1985}. In that work, the authors began by proving existence of at least one travelling wave for any fixed $\sigma > 0$; a non-asymptotic regime that is not at all covered by Theorem \ref{thm:main_0} (which only applies when $0 < \sigma \ll 1$). They then proceeded to prove (i) existence of a travelling wave which converges to a limiting profile with a jump discontinuity in the derivative as $\sigma \to 0$, and (ii) convergence of the wave speed for this particular wave to an expression which (after translating between nondimensionalisations) coincides with \eqref{eq:wave_speed_ZFK_strip}. Theorem \ref{thm:main_0} asserts the properties (i) and (ii), and provides additional details about the convergence of the wave $\Gamma_\sigma$ and the wave speed $\bar c(\sigma)$ as a $C^0$-function of $\sigma$. It also provides additional information that is relevant to the selection mechanism associated with the minimum wave speed: it is correlated with a unique strong heteroclinic connection in system \eqref{eq:main}.
\end{remark}

\begin{remark}
	The authors in \cite{Jelbart2025b} showed that the minimum wave speed function $\bar c$ is $C^\infty$ in the special case when $\eps = 1$. The fact that $\bar c$ is only $C^0$ in Theorem \ref{thm:main_0} appears to be a genuine difference when $\eps \neq 1$, rather than an analytical artefact of the proof. Further details are given in Remark \ref{rem:smoothness} below, however, we do not provide a proof of this claim.
\end{remark}

Theorem \ref{thm:main_0} asserts the existence of a strong heteroclinic connection $\Gamma_\sigma$, corresponding to a travelling wave solution in \eqref{eq:main_intro} which propagates with minimum wave speed $\bar c(\sigma) \sim 1 / \sqrt{\eps}$ as $\sigma \to 0$. The formula \eqref{eq:wave_speed_ZFK_strip} agrees with the formula obtained in \cite{Berestycki1985} and formal asymptotic prediction based on HAEA, see e.g.~\cite[Sec.~8.2.3]{Clavin2016}. In this sense, Theorem \ref{thm:main_0} complements and extends the results in \cite{Berestycki1985} (see Remark \ref{rem:previous_results} above), and provides further rigorous grounding for the HAEA results. The proof -- which is given in Section \ref{sec:ZFK_proof} -- follows the same approach that was taken for the $\eps = 1$ case considered in \cite{Jelbart2025b}. It relies on the geometric blow-up technique as a method for connecting the dynamics between the convective-diffusive zone, for which $\theta < 1$ as $\sigma \to 0$, and the reactive-diffusive zone, for which $\theta \sim 1$ as $\sigma \to 0$. The blow-up construction allows for the construction of a `singular heteroclinic orbit' $\overline \Gamma_0$, which is the blown-up pre-image of the concatenated orbit $\Gamma^L \cup \Gamma^R$ defined in the theorem; this is indicated in Figure \ref{fig:par_plane_regions_new} (we permit an abuse of notation by denoting the blown-up pre-image by $\Gamma^L \cup \Gamma^R$ as well). $\overline \Gamma_0$ exists for any fixed $\eps > 0$, and a blown-up version of $\Gamma_\sigma$ is obtained as a perturbation of $\overline \Gamma_0$. Local normal forms play an important role in the matching between the two main regimes. 

\

We turn now to existence in the region $\mathcal R_1 \subset \mathcal U$. Here it is useful to rewrite system \eqref{eq:main} in terms of the \textit{ratio} $\eps_1 := \eps / \sigma$ instead of $\eps$, which is assumed to be small in $\mathcal R_1$. Theorem \ref{thm:main_0} shows that the minimum wave speed $\bar c$ and the derivative $\eta$ along $\Gamma^L$ scale with $\eps^{-1/2} = (\eps_1 \sigma)^{-1/2}$; this motivates a rescaling of $c$ and $\eta$ when $\eps \ll 1$. In $\mathcal R_1$, we consider the system
\begin{equation}
	\label{eq:main_P_sigma_results}
	\begin{split}
		\theta' &= \sigma \eps_1 \tilde \eta , \\
		\tilde \eta' &= \sigma \eps_1 \left[ \tilde c \tilde \eta - \frac{1}{2} \theta \psi \sigma^{-1} \e^{- (1 - \theta) / \sigma} \right] , \\
		\psi' &= - \tilde c - \tilde \eta + \tilde c ( \theta + \psi ) ,
	\end{split}
\end{equation}
which is obtained from system \eqref{eq:main} after applying the scalings
\[
\tilde \eta = \sqrt{\sigma} \eta, \qquad 
\tilde c = \sqrt{\sigma} c , \qquad \eps = \sigma \eps_1 ,
\]
together with a rescaling of the independent variable which is equivalent to multiplication of the vector field by $\sqrt \sigma$.

\begin{thm}
	\label{thm:main_1}
	\textup{(Travelling waves in $\mathcal R_1$)}
	Consider system \eqref{eq:main_P_sigma_results}. There exists an $\eps_{10} > 0$, a $\sigma_0 > 0$ and a $C^0$-continuous function $\bar c : [0,\eps_{10}) \times [0, \sigma_0) \to \R$ such that for all $(\eps_1, \sigma) \in [0, \eps_{10}) \times (0, \sigma_0)$, there is a strong heteroclinic connection $\Gamma_{\eps_1, \sigma}$ between $\mathcal Q_1$ and $\mathcal Q_2$ when $\tilde c = \bar c(\eps_1, \sigma)$. Moreover
	\begin{equation}
		\label{eq:wave_speed_R1}
		\bar c(0, 0) = \frac{1}{\sqrt{2}} ,
	\end{equation}
	and $\Gamma_{\eps_1, \sigma} \to \Gamma_{0,0} = \Gamma^L \cup \Gamma^R$ in Hausdorff distance as $(\eps_1, \sigma) \to (0, 0)$ from within $\mathcal R_1$, where
	\[
	\Gamma^L := \left\{ \left(\theta, \frac{1}{\sqrt{2}} \theta, 1 \right) : \theta \in [0,1] \right\}, \qquad
	\Gamma^R := \left\{ \left(1, \tilde \eta, \sqrt{2} \tilde \eta \right) : \tilde \eta \in \left[ 0, \frac{1}{\sqrt{2}} \right] \right\} .
	\]
	If $\tilde c \neq \bar c(\eps_1, \sigma)$ and $(\eps_1, \sigma) \in [0, \eps_{10}) \times (0, \sigma_0)$, there is no strong heteroclinic connection.
\end{thm}

\begin{remark}
	In terms of the original wave speed $c$ in system \eqref{eq:main}, the leading order estimate for the minimum wave speed in $\mathcal R_1$ is $c \approx \sqrt{\sigma / 2}$.
\end{remark}

Theorem \ref{thm:main_1} extends the existence results from \cite{Ghazaryan2009} from $\mathcal R_0$ into $\mathcal R_1 \subset \mathcal U$; we refer again to Figure \ref{fig:par_plane_regions}. It shows that system \eqref{eq:main_original} supports a travelling wave corresponding to a strong heteroclinic connection in \eqref{eq:main} when $(\eps, \sigma) \in \mathcal R_1$. We note that this result also applies in the infinite Lewis number case $\eps = 0$, which corresponds to $\eps_1 = 0$ in the statement. Our findings agree with existing formal analyses based on HAEA when $\eps = 0$, at least insofar as the leading order expression for the wave speed in \eqref{eq:wave_speed_R1} agrees with the dimensional form in \cite[eqn.~(8.2.45)]{Clavin2016} (see also \cite{Weber1997}). To the best of the authors' knowledge, those aspects of Theorem \ref{thm:main_1} which pertain to the region of $\mathcal R_1$ with $0 < \eps \ll1$ corresponding to a large but non-infinite Lewis number are novel. The proof is given in Section \ref{sub:proof_R1}. As in the proof of Theorem \ref{thm:main_0}, it relies on geometric blow-up as a means for matching the dynamics across reactive-diffusive and convective-diffusive zones. The singular heteroclinic orbit which is shown to perturb to the relevant heteroclinic solution in the blown-up space is sketched in Figure \ref{fig:par_plane_regions_new}; here it appears again as a concatenated orbit $\Gamma^L \cup \Gamma^R$. As before, we allow an abuse of notation by using $\Gamma^L$ and $\Gamma^R$ to denote orbit segments both before (in the theorem) and after (in the figure) blow-up. The segments $\Gamma^L$ and $\Gamma^R$ are not the same as in $\mathcal R_4$. Indeed, the characteristics of the wave differ quite significantly: since $0 \leq \eps_1 \ll 1$, there are additional slow manifolds in both convective-diffusive and reactive-diffusive zones. Moreover, the limiting profile has a jump discontinuity in $\psi$ at $\theta = 1$, in contrast to the non-smooth but nevertheless $C^0$ limiting profile in region $\mathcal R_4$.

\begin{remark}
	The proof of Theorem \ref{thm:main_1} shows that $\bar c$ is $C^0$ in $\sigma$, but $C^k$-smooth in $\eps_1$. In particular, for each fixed but sufficiently small $\sigma > 0$ we have $\bar c(\eps_1, \sigma) = \bar c(0, \sigma) + \mathcal O(\eps_1)$ as $\eps_1 \to 0$. This is consistent with the findings in \cite{Balasuriya2007}, which showed that the leading order correction scales with $\eps_1 = \eps / \sigma = \beta / \textup{Le}$ in the neighbouring region $\mathcal R_0$.
\end{remark}

Finally, we obtain the following results concerning existence in $\mathcal R_3 \subset \mathcal U$. This time it is the ratio $\sigma_3 := \sigma / \eps$ that is small. Our main results in $\mathcal R_3$ will be stated in terms of the rescaled system
	\begin{equation}
		\label{eq:main_P_eps_results}
		\begin{split}
			\theta' &= \eps \tilde \eta , \\
			\tilde \eta' &= - \frac{1}{2} \psi \theta \sigma_3^{-2} \e^{- (1 - \theta) / (\eps \sigma_3)}  + \eps \tilde c \tilde \eta , \\
			\psi' &= - \tilde c - \tilde \eta + \tilde c ( \theta + \psi ) ,
		\end{split}
	\end{equation}
which is obtained from system \eqref{eq:main} after applying the scalings
	\[
	\tilde \eta = \sqrt{\eps} \eta, \qquad 
	\tilde c = \sqrt{\eps} c , \qquad \sigma = \eps \sigma_3 ,
	\]
together with a rescaling of the independent variable that is equivalent to multiplication of the vector field by $\sqrt \eps$. Note that we permitted an abuse of notation by reusing the labels $\tilde c$ and $\tilde \eta$.

\begin{thm}
	\label{thm:main_3}
	\textup{(Travelling waves in $\mathcal R_3$)}
	Consider system \eqref{eq:main_P_eps_results}. There exists an $\eps_0 > 0$, a $\sigma_{30} > 0$ and a $C^0$-continuous function $\bar c : [0, \eps_0) \times [0, \sigma_{30}) \to \R$ such that for all $(\eps, \sigma_3) \in (0, \eps_0) \times (0, \sigma_{30})$, there is a strong heteroclinic connection $\Gamma_{\eps, \sigma_3}$ between $\mathcal Q_1$ and $\mathcal Q_2$ when $\tilde c = \bar c(\eps, \sigma_3)$. Moreover
	\begin{equation}
		\label{eq:wave_speed_R3}
		\bar c(0, 0) = 1 ,
	\end{equation}
	and $\Gamma_{\eps, \sigma_3} \to \Gamma_{0,0} = \Gamma^L \cup \Gamma^M \cup \Gamma^R$ in Hausdorff distance as $(\eps, \sigma_3) \to (0, 0)$ from within $\mathcal R_3$, where
	\begin{equation}
		\label{eq:Gamma_R3}
			\Gamma^L := \left\{ (\theta, \theta, 1) : \theta \in [0,1) \right\} , \qquad
			\Gamma^M := \left\{ (1, 1, \psi) : \psi \in (0,1] \right\} , \qquad
			\Gamma^R := \left\{ (1, \tilde \eta, 0) : \tilde \eta \in [0, 1] \right\} .
	\end{equation}
	If $\tilde c \neq \bar c(\eps, \sigma_3)$ and $(\eps, \sigma_3) \in (0, \eps_0) \times (0, \sigma_{30})$, there is no strong heteroclinic connection.
\end{thm}

\begin{remark}
	In terms of the original wave speed $c$ in system \eqref{eq:main}, the leading order estimate for the minimum wave speed in $\mathcal R_3$ is $c \approx \sqrt \eps$.
\end{remark}

Theorem \ref{thm:main_3} can be viewed as an extension of the existence results in Theorem \ref{thm:main_0}, which hold in $\mathcal R_4$, into $\mathcal R_3$. In particular, since $c = \eps^{-1/2} \tilde c$ here, the wave speed estimates \eqref{eq:wave_speed_ZFK_strip} and \eqref{eq:wave_speed_R3} agree when $\eps > 0$ is fixed. The proof, which is given in Section \ref{sub:proof_R3}, relies on similar techniques. In this case, the geometric blow-up construction leads to a singular heteroclinic orbit consisting of the three distinct orbit segments shown in Figure \ref{fig:par_plane_regions_new}. The blown-down image of this candidate orbit is given by $\Gamma_{0,0} := \Gamma^L \cup \Gamma^M \cup \Gamma^R$, where $\Gamma^L, \Gamma^M, \Gamma^R$ are defined in \eqref{eq:Gamma_R3}. As in $\mathcal R_1$, this wave is `shock-like' in the sense that the limiting profile $\Gamma_{0,0}$ features a jump discontinuity in $\psi$ when $\theta = 1$. In $\mathcal R_3$, however, this transition itself separates into two distinct stages corresponding to perturbations along $\Gamma^M$ and $\Gamma^R$. The author is unaware of any rigorous or formal asymptotic counterparts to results in Theorem \ref{thm:main_3}.

\section{Existence in the ZFK strip}
\label{sec:ZFK_proof}

In order to prove Theorem \ref{thm:main_0}, we fix $\eps > 0$ and consider system \eqref{eq:main}. Because there is a degeneracy along the set
\begin{equation}
	\label{eq:Sigma}
	\Sigma := \left\{ (1, \eta, \psi) : \eta \in \R, \psi \in [0,1] \right\} 
\end{equation}
when $\sigma = 0$, we need to consider the problem in the convective-diffusive and reactive-diffusive zones $\theta < 1$ respectively $\theta \sim 1$ separately.

\subsection{Convective-diffusive zone}

Letting $\sigma \to 0$ leads to the following limiting problem in the convective-diffusive zone, i.e.~on $\{ \theta < 1 \}$:
\begin{equation}
	\label{eq:layer_problem_cv_zone_zfk}
	\begin{split}
		\theta' &= \eps \eta , \\
		\eta' &= \eps c \eta , \\
		\psi' &= - c - \eta + c ( \theta + \psi ) .
	\end{split}
\end{equation}
This system has a 1-dimensional critical manifold $\mathcal C^L := \{ (\theta, 0, 1 - \theta) : \theta \in [0,1) \}$, which is normally hyperbolic and repelling with non-trivial eigenvalues equal to $\eps c, c > 0$ for all $\theta \in [0,1)$. Thus, system \eqref{eq:main} is slow-fast in non-standard form. 
We could continue to calculate the reduced problem on $\mathcal C^L$, however, we are primarily interested in solutions within the $2$-dimensional fast fiber with base point $\mathcal Q_1 \in \mathcal C^L$. The fast fibers when $\sigma = 0$ are readily shown to be given by constant level sets of the conserved quantity $c \theta - \eta$, and it is the zero level set (fast fiber)
\[
\mathcal F^u(\mathcal Q_1) := \{ (\theta, c \theta, \psi) : \theta \in [0,1], \psi \in [0,1] \}
\]
in particular that contains $\mathcal Q_1$.

The following result characterises the strong unstable manifold $W^{uu}(\mathcal Q_1)$ as a perturbation of $\mathcal F^u(\mathcal Q_1)$ for all $0 < \sigma \ll 1$.

\begin{lemma}
	\label{lem:cv_zfk}
	Fix $\eps, c > 0$, $k \in \mathbb N_{\geq 1}$ and $\alpha \in (0,1)$. There exists a $\sigma_0 > 0$ such that for all $\sigma \in [0, \sigma_0)$, the intersection of the strong unstable manifold $W^{uu}(\mathcal Q_1)$ with $\{ \theta \in [0,\alpha] \}$ is a graph of the form
	\[
	W^{uu}(\mathcal Q_1)|_{\theta \in [0,\alpha]} = \left\{ (\theta, \eta^u(\theta, \psi, \sigma), \psi ) : \theta \in [0,\alpha], \psi \in [0,1] \right\} ,
	\]
	where $\eta^u$ 
	is $C^k$-smooth and satisfies
	\begin{equation}
		\label{eq:w^u_st_asymptotics_zfk}
		\eta^u(\theta, \psi, \sigma) = c \theta + \mathcal O(\sigma^k) 
	\end{equation}
	as $\sigma \to 0$, uniformly over $(\theta, \psi) \in [0, \alpha] \times [0, 1]$.
\end{lemma}

\begin{proof}
	Fix $k \in \mathbb N_{\geq 1}$. Since $\mathcal C^L$ is normally hyperbolic, Fenichel theory guarantees the persistence of $\mathcal F^u(\mathcal Q_1)|_{\theta \in [0,\alpha]}$ as a $C^k$-smooth manifold for all $0 < \sigma \ll 1$ sufficiently small. Since the base point $\mathcal Q_1$ is still an equilibrium when $\sigma > 0$, the perturbed fast fiber is precisely $W^{uu}(\mathcal Q_1)$. Formal calculations using a suitable invariance equation and the fact that the reaction term is exponentially small with respect to $\sigma \to 0$ show that the correction is $\mathcal O(\sigma^k)$ as $\sigma \to 0$, as in \eqref{eq:w^u_st_asymptotics_zfk}.
\end{proof}

Lemma \ref{lem:cv_zfk} shows that $W^{uu}(\mathcal Q_1)$ is $\mathcal O(\sigma^k)$-close to $\mathcal F^u(\mathcal Q_1)$ as $\sigma \to 0$ on $\theta \in [0,\alpha]$.

\begin{remark}
	\label{rem:LO_soln_cv}
	Using $\eta = c \theta$ to eliminate the equation for $\eta'$, we find that the dynamics in $\mathcal F^u(\mathcal Q_1)$ are governed by a planar system for $(\theta', \psi')$, with orbits satisfying
	\[
	\frac{\dd \psi}{\dd \theta} = \frac{\psi - 1}{\eps \theta} .
	\]
	This equation is separable, and can be solved directly to show that when $\sigma = 0$, there is a unique solution which connects $\mathcal Q_1$ to the point $(1,c,0) \in \Sigma$. This solution is contained in the curve segment
	\[
	\Gamma^L = \left\{ \left( \theta, c \theta, 1 - \theta^{1/\eps} \right) : \theta \in [0,1] \right\} 
	\]
	that appears (for a specific $c$-value) in the definition of $\Gamma_0$ in Theorem \ref{thm:main_0}.
\end{remark}

\subsection{Reactive-diffusive zone}

In order to analyse system \eqref{eq:main} in the reactive-diffusive zone, where $\theta = 1 + \mathcal O(\sigma)$ as $\sigma \to 0$, we consider the extended system
\[
\begin{split}
	\theta' &= \eps \eta , \\
	\eta' &= \eps \left[ c \eta - \frac{1}{2} \psi \theta \sigma^{-2} \e^{- (1 - \theta) / \sigma} \right] , \\
	\psi' &= - c - \eta + c ( \theta + \psi ) , \\
	\sigma' &= 0 ,
\end{split}
\]
which is not defined along the degenerate set $\Sigma \times \{0\}$. We shall (partially) resolve this degeneracy with a blow-up transformation of the form
\begin{equation}
	\label{eq:blow-up_zfk}
	r \geq 0 , \ (\bar \theta, \bar \psi, \bar \sigma) \in \mathbb S^2 \mapsto 
	\begin{cases}
		\theta = 1 + r \bar \theta, \\
		\psi = r \bar \psi, \\
		\sigma = r \bar \sigma .
\end{cases}
\end{equation}
This transformation does not act upon $\eta$, which means that the $1$-dimensional subset $\mathcal L := \{ (1, \eta, 0, 0) : \eta \in \R \} \subset \Sigma \times \{0\}$ is blown-up to a `cylinder of spheres' that is naturally identified with $\mathbb S^2 \times \R$. The analysis in the reactive-diffusive zone will be carried out in the scaling chart $\mathcal K_2 : \bar \sigma = 1$, however later we shall also need the directional chart $\mathcal K_1 : \bar \theta = -1$. Local coordinates will be denoted by 
\[
\mathcal K_1 : (\theta, \eta, \psi, \sigma) = (1 - r_1, \eta, r_1 \psi_1, r_1 \sigma_1), \qquad 
\mathcal K_2 : (\theta, \eta, \psi, \sigma) = (1 + r_2 \theta_2, \eta, r_2 \psi_2, r_2), 
\]
and the change of coordinate formula is given by
\[
\theta_2 = - \sigma_1^{-1}, \qquad 
\psi_2 = \sigma_1^{-1} \psi_1, \qquad
r_2 = r_1 \sigma_1, \qquad \sigma_1 > 0.
\]
We shall also use $r_2 = \sigma$ when representing the equations in chart $\mathcal K_2$.

\begin{remark}
	The blow-up transformation defined by \eqref{eq:blow-up_zfk} only `partially' resolves the degeneracy along $\Sigma \times \{0\}$ because it only blows up the $1$-dimensional subset $\mathcal L \subset \Sigma \times \{0\}$. We have chosen to include $\psi$ in the blow-up here because preliminary investigations showed that (i) a subsequent blow-up involving $\psi$ is needed if one blows up $\Sigma \times \{0\}$ first, and (ii) the unresolved degeneracy along $(\Sigma \times \{0\}) \setminus \mathcal L$ does not play a role in the analysis.
\end{remark}

The equations in $\mathcal K_2$ are given by
\begin{equation}
	\label{eq:K2_main_zfk}
	\begin{split}
		\theta_2' &= \eps \eta , \\
		\eta' &= - \frac{\eps}{2} (1 + \sigma \theta_2) \psi_2 \e^{\theta_2} + \eps \sigma c \eta , \\
		\psi_2' &= - \eta + \sigma c ( \theta_2 + \psi_2 ) ,
	\end{split}
\end{equation}
where the prime now indicates differentiation with respect to $\zeta_2 = \sigma^{-1} \zeta$, and we have suppressed the additional equation $r_2' = 0$ since it implies that $r_2 = \sigma$ here. The limiting system when $\sigma \to 0$, i.e.~
\begin{equation}
	\label{eq:K2_layer_zfk}
	\begin{split}
		\theta_2' &= \eps \eta , \\
		\eta' &= - \frac{\eps}{2} \psi_2 \e^{\theta_2} , \\
		\psi_2' &= - \eta ,
	\end{split}
\end{equation}
has a 1-dimensional critical manifold along the $\theta_2$-axis, which shows that system \eqref{eq:K2_main_zfk} is slow-fast in non-standard form. This feature will be helpful below, however for now it suffices to note that the layer problem \eqref{eq:K2_layer_zfk} has a conserved quantity $\eps \psi_2 + \theta_2$, and that the equilibrium $\mathcal Q_2$ is at $(0,0,0)$ in these coordinates. Imposing the requirement that $\mathcal Q_2$ is in the level set of interest, we have that $\eps \psi_2 = - \theta_2$; in what follows we will also refer occasionally to the corresponding set
\[
\mathcal H := \left\{ (\theta_2, \eta, -\eps^{-1} \theta_2) : \theta_2 \leq 0, \eta \in \R \right\} .
\]
The dynamics induced by the layer problem \eqref{eq:K2_layer_zfk} on $\mathcal H$ are governed by the planar system
\[
\begin{split}
	\theta_2' &= \eps \eta , \\
	\eta' &= \frac{1}{2} \theta_2 \e^{\theta_2} ,
\end{split}
\]
which has solutions contained within level sets of the Hamiltonian function
\[
H(\theta_2, \eta) = \eps \frac{\eta^2}{2} - \frac{( \theta_2 - 1 )}{2} \e^{\theta_2} .
\]
In particular, the stable manifold $W^s(\mathcal Q_2)$ (when $\sigma = 0$) is contained within the level set defined by $H(\theta_2, \eta) = \tfrac{1}{2}$. The following result describes the perturbation of $W^s(\mathcal Q_2)$ for all $0 \leq \sigma \ll 1$ on compact domains.

\begin{lemma}
	\label{lem:K2_zfk}
	Fix $\delta, \eps, c > 0$ and any $k \in \mathbb N_{\geq 1}$. There exists a $\sigma_0 > 0$ such that for all $\sigma \in [0,\sigma_0)$, the intersection of the stable manifold $W^s(\mathcal Q_2)$ with the phase space region defined by $\theta_2 \in [-\delta^{-1}, 0]$ is a graph of the form
	\[
	W^s(\mathcal Q_2)|_{\theta_2 \in [-\delta^{-1}, 0]} = \left\{ (\theta_2, \eta^s(\theta_2, \sigma), \psi_2^s(\theta_2, \sigma) ) : \theta_2 \in [- \delta^{-1}, 0] \right\} .
	\]
	The functions $\eta^s$ and $\psi_2^s$ are $C^k$-smooth in their arguments and satisfy
	\begin{equation}
		\label{eq:w^s_leading_order}
		\eta^s(\theta_2,0) = \sqrt{\eps^{-1} \left( 1 + \e^{\theta_2} \left(\theta_2 - 1\right) \right)} , \qquad 
		\psi_2^s(\theta_2,0) = -\eps^{-1} \theta_2 .
	\end{equation}
\end{lemma}

\begin{proof}
	We first show that $\mathcal Q_2$ is saddle-type when $0 < \sigma \ll 1$, with a 1-dimensional stable manifold $W^s(\mathcal Q_2)$. The main observation is that system \eqref{eq:K2_main_zfk} is slow-fast in non-standard form $(\theta_2', \eta', \psi_2')^\transpose = N f(\theta_2, \eta, \psi_2) + \sigma G(\theta_2, \eta, \psi_2)$, where
	\[
	N := 
	\begin{pmatrix}
		\eps & 0 \\
		0 & - \frac{1}{2} \eps \e^{\theta_2} \\
		-1 & 0
	\end{pmatrix},
	\qquad 
	f(\theta_2, \eta, \psi_2) := 
	\begin{pmatrix}
		\eta \\
		\psi_2
	\end{pmatrix} ,
	\qquad 
	G(\theta_2, \eta, \psi_2) := 
	\begin{pmatrix}
		0 \\
		- \frac{1}{2} \eps \theta_2 \psi_2 \e^{\theta_2} + \eps c \eta \\
		c(\theta_2 + \psi_2) 
	\end{pmatrix} ,
	\]
	and the critical manifold is given by $\mathcal C^R := \left\{ (\theta_2, 0, 0) : \theta_2 \in \R \right\}$ when $\sigma = 0$. Systems in this form have received significant attention in recent years, and the results that we appeal to below have been elaborated upon in detail in \cite{Wechselberger2019}. The first such result is that non-trivial eigenvalues associated with the Jacobian along $\mathcal C^R$ coincide with the eigenvalues of the $2 \times 2$ matrix
	\[
	\D f N |_{\mathcal C^R} = 
	\begin{pmatrix}
		0 & - \frac{1}{2} \eps \e^{\theta_2} \\
		-1 & 0
	\end{pmatrix} ,
	\]
	which has $\det(\D f N|_{\mathcal C^R}) = - \tfrac{1}{2} \eps \e^{\theta_2} < 0$. Thus $\mathcal C^R|_{|\theta_2| \leq \delta^{-1}}$ is a normally hyperbolic line of (resonant) saddles. The second result is that the reduced problem can be calculated explicitly using the formula
	\[
	(\dot \theta_2, \dot \eta, \dot \psi_2)^\transpose = \Pi^{\mathcal C^R}_{\mathcal N} G(\theta_2, 0, 0) , 
	\]
	where $\Pi^{\mathcal C^R}_{\mathcal N} = \mathbb I_3 - N (\D f N)^{-1} \D f |_{\mathcal C^R}$ denotes the linear projection along $\mathcal N = \textup{col}(N)$ onto the tangent bundle $\textup{T}\mathcal C^R$. Evaluating this in our case leads to
	\[
	\dot \theta_2 = \eps c \theta_2 ,
	\]
	where the dot represents differentiation with respect to the `slow' independent variable $\zeta = \sigma \zeta_2$. Thus $\mathcal Q_2$ is an asymptotically unstable equilibrium for the reduced problem on $\mathcal C^R$. Fenichel theory and regular perturbation theory now imply that for each fixed $k \in \mathbb N$, there exists a $\sigma_0 > 0$ such that for all $\sigma \in [0,\sigma_0)$, the stable manifold $W^s(\mathcal Q_2)$ is a $C^k$-smooth, $1$-dimensional curve defined by $\eta = \eta^s(\theta_2,\sigma)$ and $\psi_2 = \psi_2^s(\theta_2,\sigma)$ on $\theta_2 \in [-1/\delta, 0]$. The limiting analysis presented just prior to the statement of the lemma implies the leading order expressions in \eqref{eq:w^s_leading_order} (one solves $H(\theta_2, \eta) = \tfrac{1}{2}$ for $\eta$ in order to obtain the former).
\end{proof}

\begin{remark}
	\label{rem:Gamma^R}
	The branch of the global stable manifold $W^s(\mathcal Q_2)$ that intersects $\{\theta \leq 0\}$ when $\sigma = 0$ is contained in
	\[
	\Gamma^R := \left\{ \left(\theta_2, \eta^s(\theta_2, 0), - \eps^{-1} \theta_2 \right) : \theta_2 \leq 0 \right\} ,
	\]
	where $\eta^s(\theta_2, 0)$ is given by the first expression in \eqref{eq:w^s_leading_order}.
\end{remark}

\subsection{Connection in chart $\mathcal K_1$}

Since $\eta^s(\theta_2, 0) \to \eps^{-1/2}$ as $\theta_2 \to - \infty$, the formal leading order condition for a heteroclinic connection is
\[
\lim_{\theta \to 1^-} \eta^u(\theta, \psi, 0) = c = \eps^{-1/2} = \lim_{\theta_2 \to -\infty} \eta^s(\theta_2, 0) ,
\]
where we recall that $\eta^u(\theta, \psi, 0) = c \theta$. Geometrically, if $c =\eps^{-1/2}$ then $\Gamma = \Gamma^L \cup \Gamma^R$ defines a singular heteroclinic orbit; recall the definitions for $\Gamma^L$ and $\Gamma^R$ in Remarks \ref{rem:LO_soln_cv} and \ref{rem:Gamma^R} respectively. In order to prove that this connection persists when $0 < \sigma \ll 1$, we need to consider the dynamics in chart $\mathcal K_1$.

Following a desingularisation which amounts to multiplication of the right-hand side by $r_1 / (\eps \eta)$ (we will only be interested in the dynamics for $\eta > 0$), the equations in $\mathcal K_1$ are given by
\begin{equation}
	\label{eq:mathcal_K1_eqns_zfk}
	\begin{split}
		r_1' &= - r_1 , \\
		\eta' &= - \frac{1}{2} (1 - r_1) \eta^{-1} \psi_1 \sigma_1^{-2} \e^{-1 / \sigma_1} + c r_1 , \\
		\psi_1' &= ( \psi_1 - \eps^{-1} ) + c r_1 \eps^{-1} \eta^{-1} ( \psi_1 - 1 ) , \\
		\sigma_1' &= \sigma_1 .
	\end{split}
\end{equation}
Note that we have permitted a slight abuse of notation by allowing the prime to denote differentiation with respect to the new independent variable, which we shall denote by $\zeta_1$. System \eqref{eq:mathcal_K1_eqns_zfk} has a normally hyperbolic line of saddle equilibria along
\begin{equation}
	\label{eq:L_zfk}
	L := \left\{ (0, \eta, \eps^{-1}, 0): \eta \in \R \right\} ,
\end{equation}
with nonzero eigenvalues $-1$, $1$ and $1$. In order to identify a heteroclinic connection corresponding to an intersection $W^{uu}(\mathcal Q_1) \cap W^s(\mathcal Q_2)$ when $0 < \sigma \ll 1$, we need to understand the passage past $L$ in a neighbourhood about the point $q: (0,c,\eps^{-1},0) \in L$. We begin with a preliminary transformation into local normal form.

\begin{lemma}
	\label{lem:normal_form_zfk_1}
	The nonlinear transformation defined by
	\begin{equation}
		\label{eq:u_transformation_zfk}
		\eta = - c r_1 + f(u, v, \sigma_1), \qquad 
		\psi_1 = v + g(r_1) , \qquad \eta > 0,
	\end{equation}
	where
	\[
	f(u,v,\sigma_1) = \sqrt{u^2 - \left( \eps^{-1} + (v + \eps^{-1}) \sigma_1^{-1} \right) \e^{- 1 / \sigma_1} } , \qquad
	g(r_1) = r_1^{-1} \left( 1 - (1 - r_1)^{1/\eps} \right) ,
	\]
	transforms system \eqref{eq:mathcal_K1_eqns_zfk} into
	\begin{equation}
		\label{eq:mathcal_K1_eqns_zfk_transformed}
		\begin{split}
			r_1' &= - r_1, \\
			u' &= r_1 F(r_1, u, v, \sigma_1) , \\
			v' &= v + r_1 \eps^{-1} H(r_1, u, v, \sigma_1) , \\
			\sigma_1' &= \sigma_1 .
		\end{split}
	\end{equation}
	Here $F(r_1, u, v, \sigma_1) := \sigma_1^{-2} \e^{- 1 / \sigma_1} \widetilde F(r_1, u, v, \sigma_1)$, where $\widetilde F$ is smooth on $\{ u > 0 \}$ and can be calculated explicitly, and the function $H$ is smooth on $\{ u > 0 \}$ and satisfies
	\begin{equation}
		\label{eq:H}
		H(r_1, u, v, \sigma_1) := \frac{1 - g(r_1)}{1 - r_1} + c \frac{1 - g(r_1) - v}{c r_1 - f(u, v, \sigma_1)} = \frac{1 - g(r_1)}{1- r_1} - \frac{1 - g(r_1) - v}{(u/c) - r_1} + \mathcal O(\sigma_1^N) 
	\end{equation}
	for any $N \in \mathbb N$ as $\sigma_1 \to 0$. In particular, $H(r_1, c, 0, 0) = 0$.

	The relevant branch of the inverse transformation is given by
	\[
	u = \sqrt{( \eta + cr_1 )^2 + \left( \eps^{-1} + (v + \eps^{-1}) \sigma_1^{-1} \right) \e^{- 1 / \sigma_1} } , \qquad
	v = \psi_1 - g(r_1) ,
	\]
	and $g$ has asymptotics $g(r_1) = \eps^{-1} + \mathcal O(r_1)$ as $r_1 \to 0$.
\end{lemma}

\begin{proof}
	Applying the transformation \eqref{eq:u_transformation_zfk} to system \eqref{eq:mathcal_K1_eqns_zfk} proves the result directly.
\end{proof}

\begin{figure}[t!]
	\centering
	\includegraphics[scale=0.4]{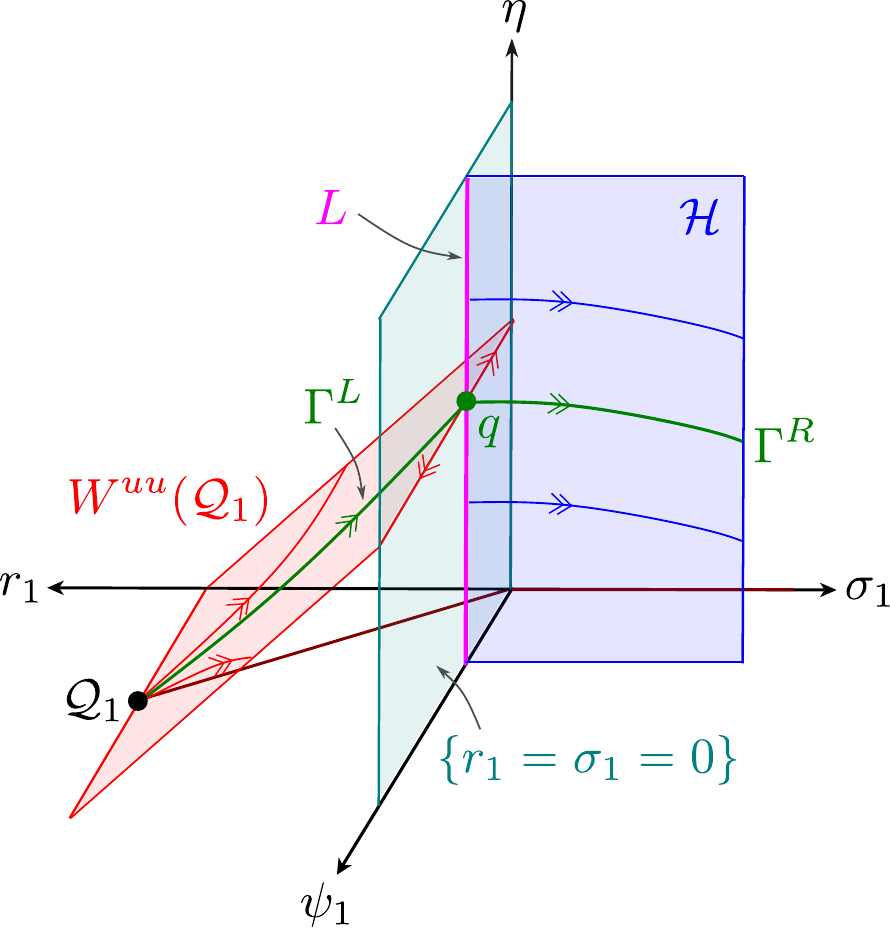}
	\qquad \qquad
	\includegraphics[scale=0.4]{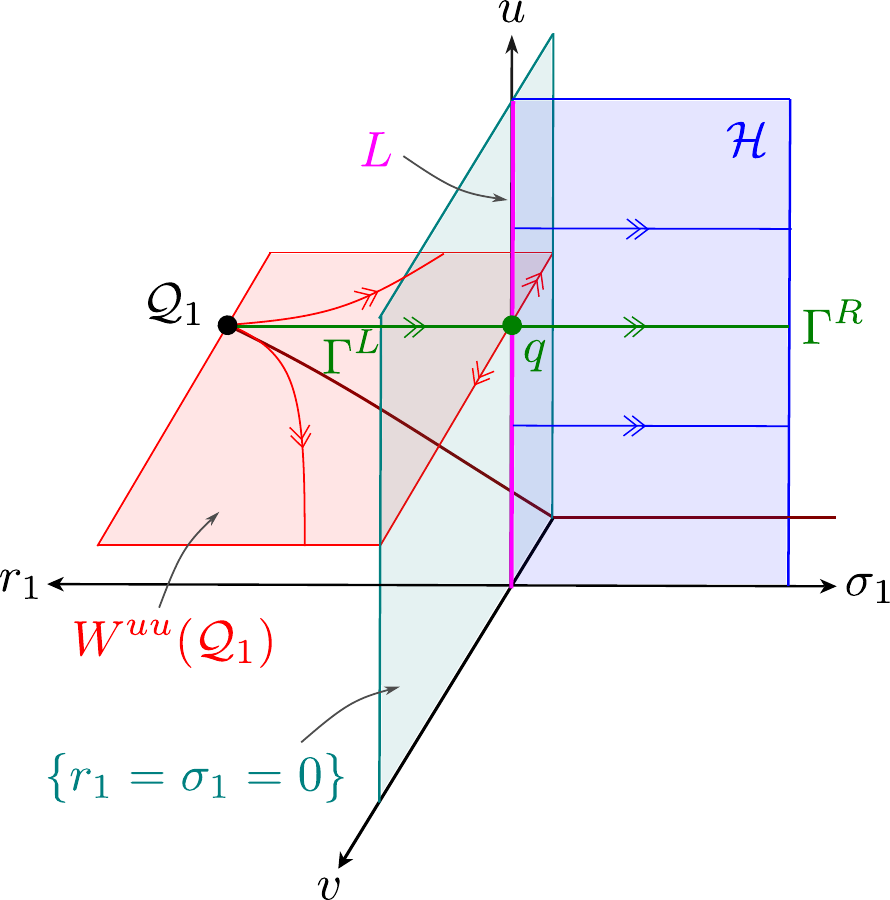}
	\caption{Schematic representation of the normal form transformation defined in Lemma \ref{lem:normal_form_zfk_1}, when $c = 1 / \sqrt{\eps}$. We sketch the singular geometry and dynamics only in an effort to represent the most important features in the $4$-dimensional phase space in one figure; in particular, everything bounded to the left (right) of the invariant plane $\{r_1 = \sigma_1 = 0\}$ shown in light blue is assumed to lie in $\{ \sigma_1 = 0 \}$ ($\{ r_1 = 0 \}$). The left figure shows the singular geometry and dynamics in the original $(r_1, \eta, \psi_1, \sigma_1)$-coordinates, and the right figure shows the singular geometry and dynamics in the normal form coordinates $(r_1, u, v, \sigma_1)$. A number of sets including $W^{uu}(\mathcal Q_1)$ (red), $\mathcal H$ (dark blue), $\Gamma^L$ and $\Gamma^R$ (green) are rectified along or parallel to coordinate axes by the transformation. Note that we use the same notation for these objects before and after the transformation. The equilibrium $\mathcal Q_1$, the line of saddles $L$ and the point $q \in L$ about which the local passage is of interest are shown in black, magenta and green respectively. If $c \neq 1 / \sqrt{\eps}$, then $\Gamma^L$ and $\Gamma^R$ do not connect at $q$.}
	\label{fig:zfk_normal_form}
\end{figure}

The transformation \eqref{eq:u_transformation_zfk} is designed to rectify important dynamical objects along different coordinate axes. This is sketched in Figure \ref{fig:zfk_normal_form}, which shows the limiting geometry and dynamics when $c =\eps^{-1/2}$. In particular:
\begin{itemize}
	\item $\mathcal F^u(\mathcal Q_1)$ aligns with $r_1 \in [0,1], u = c, v \geq -\max\{1, \eps^{-1} \}, \sigma_1 = 0$;
	\item $W^{uu}(\mathcal Q_1)$ aligns with $r_1 \in [0,1], u = c, v \geq -\max\{1, \eps^{-1} \}, \sigma_1 \in [0, \delta]$;
	\item $\Gamma^L$ is given by $r_1 \in [0,1], u=c, v=0, \sigma_1 = 0$;
	\item $\mathcal H$ aligns with $r_1 = 0, u > 0, v = 0, \sigma_1 \geq 0$, and is foliated by orbits with $r_1 = 0, u = const., v = 0, \sigma_1 \geq 0$;
	\item $W^s(\mathcal Q_1)$ aligns with $r_1 \in [0,\rho], u=\eps^{-1/2}, v=0, \sigma_1 \geq 0$;
	\item $\Gamma^R$ is given by $r_1 = 0, u = \eps^{-1/2}, v=0, \sigma_1 \geq 0$.
\end{itemize}
The normal form in Lemma \ref{lem:normal_form_zfk_1} can be used to generate a fairly direct proof of the existence of a heteroclinic connection for a $C^0$ wave speed $c = \bar c (\sigma)$.

\begin{remark}
	\label{rem:smoothness}
	In \cite{Jelbart2025b} the authors, following \cite{deMaesschalck2016}, applied a sequence of near-identity transformations 
	in order to achieve better control over the (transformed) $u'$ equation in the special case with $\eps = 1$. This allowed them to prove that the wave speed function $\bar c$ is $C^\infty$. Preliminary calculations when $\eps \neq 1$ show that in order to do better than $C^0$, one also requires better control over the $v'$ equation. Given the presence of resonant saddles in the $(r_1,v)$-planes with fixed $u = const.$ values that foliate the $\{\sigma_1 = 0\}$ problem, it seems reasonable a priori to expect logarithmic corrections when $\eps \neq 1$.
\end{remark}

We now analyse the flow past $q$. This is more easily achieved by reversing the orientation so that the $v$-component is attracting, so we shall consider the time-reversal of system \eqref{eq:mathcal_K1_eqns_zfk_transformed}, namely
\begin{equation}
	\label{eq:mathcal_K1_eqns_zfk_transformed_3}
	\begin{split}
		r_1' &= r_1, \\
		u' &= - r_1^2 F(r_1, u, v, \sigma_1) , \\
		v' &= - v - r_1 \eps^{-1} H(r_1, u, v, \sigma_1) , \\
		\sigma_1' &= - \sigma_1 .
	\end{split}
\end{equation}
We introduce the sections
\[
\begin{split}
	\Delta^L &:= \left\{ (\rho, u, v, \sigma_1) : | u- c | \leq \kappa , |v| \leq \gamma , \sigma_1 \in [0, \delta] \right\} , \\
	\Delta^R &:= \left\{ (r_1, u, v, \delta) : r_1 \in [0, \rho], | u - c | \leq \kappa, |v| \leq \gamma \right\} ,
\end{split}
\]
where the constants $\rho, \kappa, \gamma, \delta > 0$ are small but fixed ($\sigma$-independent), and consider the map $\pi : \Delta^R \to \Delta^L$ induced by the flow of system \eqref{eq:mathcal_K1_eqns_zfk_transformed_3}. 

\begin{proposition}
	\label{prop:K1_zfk}
	For sufficiently small but fixed $\rho, \kappa, \gamma, \delta > 0$ and any fixed $c, \eps > 0$, the transition map $\pi : \Delta^R \to \Delta^L$ is $C^0$-continuous and satisfies
	\begin{equation}
		\label{eq:pi_zfk}
		\pi : \left( r_1, u, v, \delta \right) \mapsto 
		\left( \rho, \phi_{u}(r_1, u, v, c), \phi_v(r_1, u, v, c) , \delta \rho^{-1} r_1 \right) ,
	\end{equation}
	where $\phi_{u}$ is $C^1$-smooth in all arguments, $\phi_v$ is $C^0$ in $r_1$, $C^1$-smooth in $(u, v, c)$, and
	\[
	\phi_{u}(r_1, u, v, \sigma_1, c) = u + \mathcal O(r_1 \ln r_1), 
	\qquad
	\phi_v(r_1, u, v, c) = \mathcal O(r_1 \ln r_1) ,
	\]
	as $r_1 \to 0$.
\end{proposition}

\begin{proof}
	Consider system \eqref{eq:mathcal_K1_eqns_zfk_transformed_3}. Solving the $r_1'$ and $\sigma_1'$ equations directly yields $r_1(\zeta_1) = r_1(0) \e^{\zeta_1}$ and $\sigma_1(\zeta_1) = \delta \e^{-\zeta_1}$. Evaluating the exit condition $r_1(Z_1) = \rho$ and using $\sigma = r_1(0) \delta$ shows that the `transition time' is
	\[
	Z_1 = \ln \left(\frac{\rho}{r_1(0)} \right) = \ln \left(\frac{\delta \rho}{\sigma} \right).
	\]
	This leads to $\sigma_1(Z_1) = \delta \rho^{-1} r_1(0)$, as required.
	
	Now consider the $u$ and $v$ components, starting with the former. Using $\sigma = r_1 \sigma_1$ and the fact that $F_1$ is flat with respect to $\sigma_1 \to 0$, we can rewrite the $u'$ equation as
	\[
	u' = \sigma^2 \widehat F(r_1, u, v, \sigma_1) , \qquad 
	\widehat F(r_1, u, v, \sigma_1) := - \sigma_1^{-2} F(r_1, u, v, \sigma_1),
	\]
	where $\widehat F(r_1, u, v, \sigma_1)$ is also smooth and flat with respect to $\sigma_1 \to 0$.
	The calculations above show that $r_1(\zeta_1) \in [0, \rho]$ and $\sigma_1(\zeta_1) \in [0, \delta]$ for all $\zeta_1 \in [0,Z_1]$, however, we do not yet know whether $u(\zeta_1)$ and $v(\zeta_1)$ remain bounded for all $\zeta_1 \in [0,Z_1]$. Nevertheless, the constraints $|u(0) - c| \leq \kappa \delta$ and $|v(0)| \leq \gamma$ on the initial conditions, together with continuity and local existence of solutions, guarantee that solutions will be contained within a compact set of the form $D := [0,\rho] \times [c - M_{u}, c + M_{u}] \times [-M_v, M_v] \times [0,\delta]$ for all $\zeta_1 \in [0, \widetilde Z_1]$, where $M_{u}, M_v > 0$ are constants and $\widetilde Z_1$ is defined via
	\[
	\widetilde Z_1 := \sup \{ \zeta_1 \in [0, Z_1] : |u(s_1) - c| \leq M_{u}, |v(s_1)| \leq M_v \ \forall s_1 \in [0,\zeta_1] \} .
	\]
	Since $\widehat F$ is smooth and $D$ is compact, there exists an $M > 0$ such that $\sup_D |\widehat F(r_1, u, v, \sigma_1)| \leq M$ for all $\zeta_1 \in [0, \widetilde Z_1]$. Hence
	\begin{equation}
		\label{eq:u_1_bound}
		| u(\zeta_1) - u(0) | \leq \sigma^2 \int_0^{\zeta_1} \left| \widehat F(r_1(\zeta_1'), u(\zeta_1'), v(\zeta_1'), \sigma_1(\zeta_1')) \right| \dd \zeta_1' \leq \sigma^2 M \zeta_1 , \qquad 
		\zeta_1 \in [0, \widetilde Z_1] .
	\end{equation}
	Since $\widetilde Z_1 \leq Z_1 = \mathcal O(\ln \sigma)$, we have that $|u(\zeta_1) - u(0)| = \mathcal O(\sigma \ln \sigma)$ and therefore that
	\begin{equation}
		\label{eq:u_estimate}
		u(\zeta_1) = u(0) + \mathcal O(\sigma \ln \sigma) , \qquad
		\zeta_1 \in [0, \widetilde Z_1] .
	\end{equation}
	
	We now consider 
	the $v$-component. Using \eqref{eq:H} to expand the $v'$ equation, 
	the equation for $v'$ can be written as
	\[
	v' = - v \left( 1 + \eps^{-1} \frac{r_1}{1 - r_1} \right) + R(r_1, u, v, \sigma_1, c) ,
	\]
	where the remainder term $R$ satisfies
	\[
	R(r_1, u, v, \sigma_1, c) := r_1 (u - c) R_1(r_1, u, v, \sigma_1, c) + r_1 \sigma R_2(r_1, u, v, \sigma_1, c) + r_1 \sigma_1^N R_3(r_1, u, v, \sigma_1, c) ,
	\]
	for $C^1$-smooth functions $R_i$, $i \in \{1,2,3\}$ that are uniformly bounded on $D$. Using the variation of constants formula we obtain
	\begin{equation}
		\label{eq:v_voc}
		v(\zeta_1) = \e^{-A(\zeta_1)} v(0) + \int_0^{\zeta_1} \e^{-(A(\zeta_1) - A(s_1))} R(s_1) \dd s_1, \qquad  \zeta_1 \in [0, \widetilde Z_1] ,
	\end{equation}
	where the integrating factor $A(\zeta_1)$ is given by
	\[
	A(\zeta_1) := \int_0^{\zeta_1} \left( 1 + \eps^{-1} \frac{r_1(s_1)}{1 - r_1(s_1)} \right) \dd s_1 = \zeta_1 + \eps^{-1} \ln \left( \frac{1 - r_1(0)}{1 - r_1(\zeta_1)} \right) .
	\]
	The homogeneous part is
	\[
	\e^{-A(\zeta_1)} v(0) = \e^{-\zeta_1} \left( \frac{1 - r_1(\zeta_1)}{1 - r_1(0)} \right)^{1/\eps} v(0) ,
	\]
	which is bounded for all $\zeta_1 \in [0,Z_1]$, and $\mathcal O(r_1(0)) = \mathcal O(\sigma)$ at $\xi = Z_1$. Since $r_1^{-1} R(r_1, u, v, \sigma_1, c)$ is uniformly bounded on $D$ 
	and the integral term satisfies
	\[
	\int_0^{\zeta_1} \e^{-(A(\zeta_1) - A(s_1))} R(s_1) \dd s_1 =
	r_1(0) \e^{-A(\zeta_1)} \int_0^{\zeta_1} \left( \frac{1 - r_1(s_1)}{1 - r_1(0)} \right)^{1/\eps} r_1(s_1)^{-1} R(s_1) \dd s_1 ,
	\]
	there exists a constant $C > 0$ such that
	\[
	\left| \int_0^{\zeta_1} \e^{-(A(\zeta_1) - A(s_1))} R(s_1) \dd s_1 \right| \leq 
	C r_1(0) \zeta_1 ,
	\]
	for all $\zeta_1 \in [0, \widetilde Z_1]$. Indeed, this bound is controlled up to $\widetilde Z_1 = Z_1$, where it is $\mathcal O(r_1(0) \ln(r_1(0))) = \mathcal O(\sigma \ln \sigma)$ as $\sigma \to 0$. It follows that $v(Z_1) = \mathcal O(\sigma \ln \sigma)$ as $\sigma \to 0$, as required. This implies that \eqref{eq:u_1_bound} holds for all $\zeta_1 \in [0,Z_1]$, and therefore that $u(Z_1) = u(0) + \mathcal O(\sigma^2 \ln \sigma)$ as $\sigma \to 0$, as required.
\end{proof}

\subsection{Proof of Theorem \ref{thm:main_0}}

\begin{figure}[t!]
	\centering
	\includegraphics[scale=0.4]{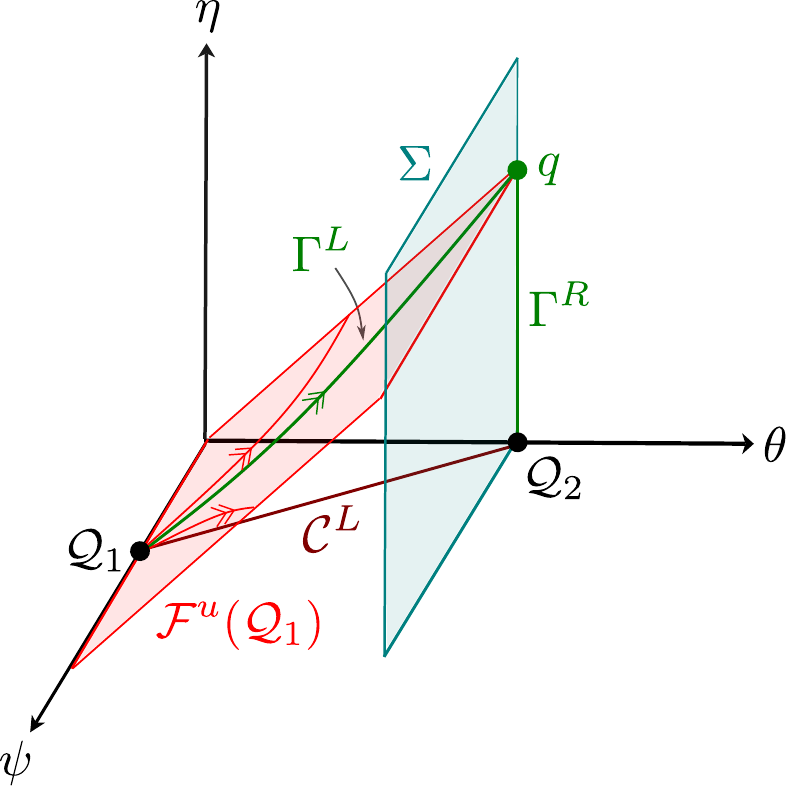}
	\qquad \qquad
	\includegraphics[scale=0.4]{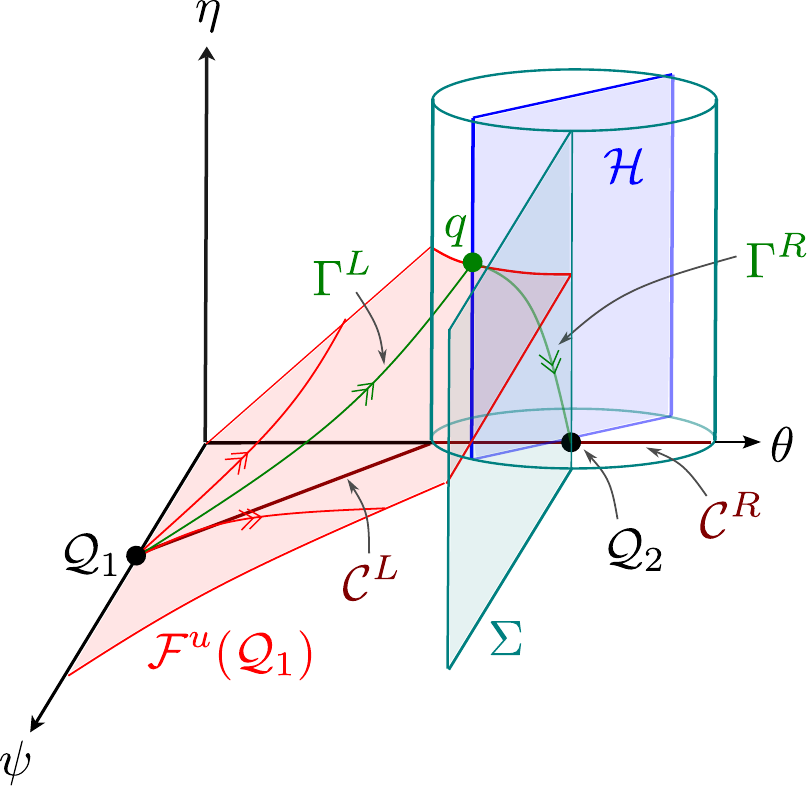}
	\caption{Global geometry and dynamics in the singular limit before (left) and after (right) blowing up the line along $\theta = 1, \psi = 0, \sigma = 0$ to a cylinder of spheres via \eqref{eq:blow-up_zfk}. The blow-up manifold is sketched here as a cylinder, and as in Figure \ref{fig:zfk_normal_form}, we sketch the dynamics in $\{ \bar \sigma = 0 \}$ ($\{ r = 0 \}$) on the outside (inside) of the blow-up manifold. The notation and colour conventions are the same as in Figure \ref{fig:zfk_normal_form}. The singular heteroclinic orbit $\Gamma^L \cup \Gamma^R$, as defined in \eqref{eq:Gamma^LR}, is shown here for the unique $c$-value $c = \eps^{-1/2}$ corresponding to a connection at the point $q$. Proposition \ref{prop:heteroclinic_zfk} shows that $\Gamma^L \cup \Gamma^R$ perturbs to a heteroclinic connection when $c = \bar c(\sigma)$ and $0 < \sigma \ll 1$.}
	\label{fig:zfk_blow-up}
\end{figure}

The matching conditions obtained from the formal leading order solution described in Remark \ref{rem:LO_soln_cv} and the leading order approximation for $W^s(\mathcal Q_2)$ in Lemma \ref{lem:K2_zfk} are as follows:
\[
\lim_{\theta \to 1^-} \eta^u(\theta, 0) = \lim_{\theta_2 \to -\infty} \eta^s(\theta_2, 0) , \qquad
\lim_{\theta \to 1^-} \psi^u(\theta, 0) = \lim_{\theta_2 \to -\infty} \left( \sigma \psi_2^s(\theta_2, 0) \right) |_{\sigma = 0} .
\]
Lemmas \ref{lem:cv_zfk} and \ref{lem:K2_zfk} show that the first of these is satisfied if
\[
c = \eps^{-1/2} ,
\]
whereas the second condition is satisfied for all $c, \eps > 0$, since
\[
\lim_{\theta \to 1^-} \psi_0^u(\theta) = \lim_{\theta_2 \to -\infty} \left( \sigma \psi_0^s(\theta_2) \right) |_{\sigma = 0} = 0 .
\]
Geometrically, this means that a singular heteroclinic orbit $\Gamma$ can be constructed for $c = \eps^{-1/2}$, for each $\eps > 0$. We can define it in $\mathcal K_1$ coordinates as $\Gamma := \Gamma^L \cup \Gamma^R$, where
\begin{equation}
	\label{eq:Gamma^LR}
	\begin{split}
		\Gamma^L &:= \left\{ (r_1, \eta^u(1 - r_1, 0) , g(r_1), 0 ) : r_1 \in [0,1] \right\} , \\
		\Gamma^R &:= \left\{ (0, \eta^s( - \sigma_1^{-1}, 0) , \sigma_1 \psi_2^s(-\sigma_1^{-1}, 0) , \sigma_1 ) : \sigma_1 \in [0,\infty) \right\} .
	\end{split}
\end{equation}
This is sketched in Figure \ref{fig:zfk_blow-up}. In order to prove Theorem \ref{thm:main_0}, we need to show that $\Gamma$ perturbs to a heteroclinic orbit in $W^{uu}(\mathcal Q_1) \cap W^s(\mathcal Q_2)$ for each $0 < \sigma \ll 1$.

Our strategy will be to measure the separation between $W^{uu}(\mathcal Q_1)$ and $W^s(\mathcal Q_2)$ in $\Delta^L$, in the $(u, v, \sigma_1)$-coordinates associated with system \eqref{eq:mathcal_K1_eqns_zfk_transformed_3} (recall that $r_1 = \rho$ in $\Delta^L$). In order to obtain a parameterisation of $W^{uu}(\mathcal Q_1) \cap \Delta^L$, we (i) use Lemma \ref{lem:cv_zfk} to rewrite $W^{uu}(\mathcal Q_1)$ in chart $\mathcal K_1$ coordinates; (ii) transform this to $(r_1, u, v, \sigma_1)$-coordinates using \eqref{eq:u_transformation_zfk}, and (iii) restrict this to $\Delta^L$ to obtain
\[
W^{uu}(\mathcal Q_1) \cap \Delta^L = \left\{ (\rho, u^{u,L}(v, \sigma_1,c), v, \sigma_1) : |v| \leq \gamma, \sigma_1 \in [0, \delta] \right\} ,
\]
where $u_1^{u,L}$ is a $C^k$-function satisfying $u^{u,L}(v,\sigma_1,c) = c + \mathcal O(\sigma_1^k)$ as $\sigma_1 \to 0$.

Now we need to identify an intersection of this set with $W^s(\mathcal Q_2) \cap \Delta^L$. A suitable parameterisation of $W^s(\mathcal Q_2) \cap \Delta^R$ is obtained in $(r_1, u, v)$-coordinates by (i) transforming the parameterisation of $W^s(\mathcal Q_2)$ from Lemma \ref{lem:K2_zfk} into chart $\mathcal K_1$ coordinates; (ii) transforming this to $(r_1, u, v, \sigma_1)$-coordinates using \eqref{eq:u_transformation_zfk}, and (iii) restricting this to $\Delta^R$. This leads to
\[
W^s(\mathcal Q_2) \cap \Delta^R = \left\{ \left(\rho, u^{s,R}(r_1,c), v^{s,R}(r_1,c), \sigma_1 \right) : r_1 \in [0, \rho] \right\} ,
\]
where the functions $u^{s,R}$ and $v^{s,R}$ are $C^k$-smooth and satisfy
\[
u^{s,R}(r_1, c) = \eps^{-1/2} + \mathcal O(\sigma_1) , \qquad 
v^{s,R}(r_1, c) = \mathcal O(\sigma_1) ,
\]
as $\sigma_1 \to 0$. Applying Proposition \ref{prop:K1_zfk} in order to extend this to $\Delta^L$ yields
\[
W^s(\mathcal Q_2) \cap \Delta^L = \left\{ \left(r_1, u^{s,L}(\sigma_1, c), v^{s,L}(\sigma_1,c), \delta \right) : \sigma_1 \in [0, \delta] \right\} ,
\]
where $u^{s,L}$ and $v^{s,L}$ are $C^0$ in $\sigma_1$ but $C^1$ in $c$, and
\[
u^{s,L}(\sigma_1,c) = \eps^{-1/2} + \mathcal O(\sigma_1 \ln \sigma_1) , \qquad 
v^{s,L}(\sigma_1,c) = \mathcal O(\sigma_1 \ln \sigma_1) ,
\]
as $\sigma_1 \to 0$.

Intersections between $W^{uu}(\mathcal Q_1) \cap \Delta^L$ and $W^s(\mathcal Q_2) \cap \Delta^L$ correspond to zeros of the distance function
\[
\widetilde{\mathcal D}(\sigma_1, v, c) := 
\begin{pmatrix}
	u^{u,L}(\sigma_1, v, c) - u^{s,L}(\sigma_1, c) \\
	v - v^{s,L}(\sigma_1, c) 
\end{pmatrix} .
\]
Using $\sigma_1 = \sigma \rho^{-1}$ (which holds in $\Delta^L$) to define $\mathcal D(v, c, \sigma) := \widetilde{\mathcal D}(\sigma \rho^{-1}, v, c)$, it follows that
\[
\mathcal D(v, c, \sigma) = 
\begin{pmatrix}
	c - \eps^{-1/2} + \mathcal O(\sigma \ln \sigma) \\
	v + \mathcal O(\sigma \ln \sigma) 
\end{pmatrix}  
\]
as $\sigma \to 0$. This leads naturally to the following result.

\begin{proposition}
	\label{prop:heteroclinic_zfk}
	There exists a $\sigma_0 > 0$ such that for all $\sigma \in [0,\sigma_0)$, there are locally unique and $C^0$ functions $\bar c : [0,\sigma_0) \to \R$ and $\bar v : [0,\sigma_0) \to \R$ such that
	\[
	\mathcal D(\bar v(\sigma), \bar c(\sigma), \sigma) = 0 
	\]
	for all $\sigma \in [0,\sigma_0)$, with
	\[
	\bar c(0) = \eps^{-1/2} , \qquad
	\bar v(0) = 0 .
	\]
\end{proposition}

\begin{proof}
	This follows from the (parameter-dependent) implicit function theorem, since $\mathcal D(0, \eps^{-1/2}, 0) = 0$ and
	\begin{equation}
		\label{eq:Jacobian}
		\frac{\partial \mathcal D}{\partial (v, c)} \left( 0, \eps^{-1/2}, 0 \right) = 
		\begin{pmatrix}
			0 & 1 \\
			1 & 0
		\end{pmatrix} 
	\end{equation}
	is non-singular with determinant $-1$.
\end{proof}

We are now in a position to complete the proof of Theorem \ref{thm:main_0}.

\begin{proof}[Proof of Theorem \ref{thm:main_0}]
	Proposition \ref{prop:heteroclinic_zfk} ensures the transversal intersection of $W^{uu}(\mathcal Q_1) \cap \Delta^L \times (0, \infty)$ and $W^s(\mathcal Q_2) \cap \Delta^L \times (0,\infty)$ along the $C^0$ curve
	\[
	\begin{split}
		\left( W^{uu}(\mathcal Q_1) \cap \Delta^L \times (0, \infty) \right) \cap& \left( W^s(\mathcal Q_2) \cap \Delta^L \times (0, \infty) \right) = \\
		&\left\{ (\rho, u^{s,L}(\sigma_1, \bar c(\rho \sigma_1)), \bar v(\rho \sigma_1), \sigma_1, \bar c(\rho \sigma_1)) : \sigma_1 \in [0,\rho] \right\}
	\end{split}
	\]
	in the extended $(r_1, u, v, \sigma_1, c)$-space (transversality follows from the fact that the Jacobian \eqref{eq:Jacobian} is non-singular). Since the blow-down map is well-defined for all $r_1 > 0$, we obtain an intersection of the original manifolds $W^{uu}(\mathcal Q_1)$ and $W^s(\mathcal Q_2)$ for all $\sigma = \rho \sigma_1 \in (0, \sigma_0)$, where $\sigma_0 = \rho \delta$ whenever $c = \bar c(\sigma)$.
	
	The fact that $\Gamma_\sigma = W^{uu}(\mathcal Q_1) \cap W^s(\mathcal Q_2)$ converges to $\Gamma^L \cup \Gamma^R$ in Hausdorff distance as $\sigma \to 0$ follows from Lemma \ref{lem:cv_zfk}, \ref{lem:K2_zfk} and Proposition \ref{prop:K1_zfk}. In particular, it follows from Lemma \ref{lem:cv_zfk} that $\Gamma_\sigma \cap \{ \theta \in [0, 1 - \rho] \}$ converges to the limiting solution $\Gamma^L \cap \{ \theta \in [0, 1-\rho] \}$ described in Remark \ref{rem:LO_soln_cv} at rate $\mathcal O(\sigma^k)$; Lemma \ref{lem:K2_zfk} implies that $\Gamma_\sigma \cap \{ \theta_2 \in [-\delta^{-1}, 0] \}$ converges to $\Gamma^R \cap \{ \theta \in [-\delta^{-1}, 0]\}$ at rate $\mathcal O(\sigma)$, and Proposition \ref{prop:K1_zfk} implies convergence to $\Gamma$ at rate $\mathcal O(\sigma \ln \sigma)$ in the domain $D$ specified in the proof of the proposition. Finally, the fact that there is no strong heteroclinic connection when $c \neq \bar c(\sigma)$ follows from the proof of Proposition \ref{prop:heteroclinic_zfk}: since the implicit function theorem ensures a (locally) unique solution, there are no other solutions to $\mathcal D(v, c, \sigma) = 0$ in the parameter region of interest.
\end{proof}

\section{Existence with two small parameters}
\label{sec:proofs_U}

In order to prove Theorems \ref{thm:main_1} and \ref{thm:main_3}, 
we need to consider system \eqref{eq:main} when both $\eps, \sigma \ll 1$. In the following, we assume that $(\eps, \sigma) \in \mathcal U$, where $\mathcal U = [0,\tilde \eps_0) \times (0, \tilde \sigma_0)$ for some $\tilde \eps_0, \tilde \sigma_0 > 0$ that will need to be fixed sufficiently small (recall the definitions at the beginning of Section \ref{sub:main_results}). In general, the geometry and dynamics of solutions can be expected to differ if the dual singular limit $(\eps, \sigma) \to (0,0)$ is taken along different paths in $\mathcal U$. 

\begin{remark}
	In what follows we abuse notation by recycling a lot of symbols that were used in earlier sections which covered a different asymptotic regime. Effort has been made to ensure that the meaning is clear from the context.
\end{remark}

\begin{figure}[t!]
	\centering
	\includegraphics[scale=0.45]{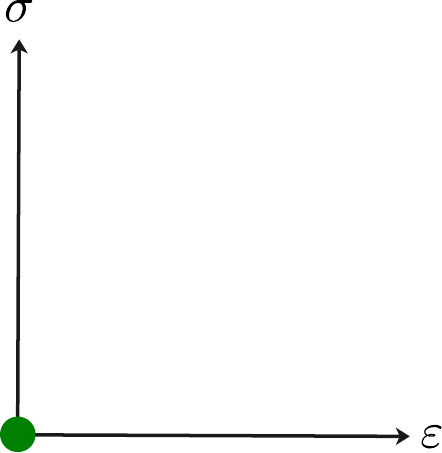}
	\qquad \qquad \qquad \qquad
	\includegraphics[scale=0.45]{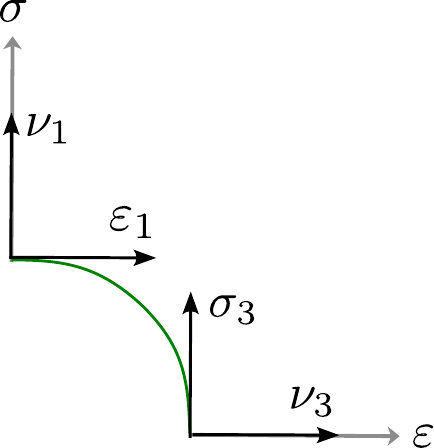}
	\caption{The $(\eps, \sigma)$-parameter space before (left) and after (right) the origin (green) is blown up to a circle (shaded green) via \eqref{eq:par_blow-up}. The figure on the right shows the local $(\eps_1, \nu_1)$ and $(\nu_3, \sigma_3)$ parameters associated with charts $\mathcal P_1$ and $\mathcal P_3$ respectively.}
	\label{fig:par_space_blow-up}
\end{figure}

In light of the observations above, we follow the approach developed in \cite{Jelbart2026b,Baumgartner2024} (see also earlier works such as \cite{deMaesschalck2011}) by considering \eqref{eq:main} and applying the parameter space blow-up
\begin{equation}
	\label{eq:par_blow-up}
	\nu \geq 0, \ (\bar \eps, \bar \sigma) \in \mathbb S^1 \mapsto
	\begin{cases}
		\eps = \nu \bar \eps, \\
		\sigma = \nu \bar \sigma ,
	\end{cases}
\end{equation}
which blows $(\eps, \sigma) = (0,0)$ up to a circle; this is shown in Figure \ref{fig:par_space_blow-up}. Note that $\eps, \sigma \geq 0$, so we restrict attention to the quarter circle corresponding to non-negative values of $\bar \eps, \bar \sigma$. Following this, we apply one more scaling
\[
\eta = \nu^{-1/2} \tilde \eta, \qquad c = \nu^{-1/2} \tilde c ,
\]
in order to control the growth of $\eta$ and $\bar c$ as $\nu \to 0$ (see the expressions for $\bar c$ and $\Gamma^L$ in Theorem \ref{thm:main_0}). This leads to
\[
\begin{split}
	\theta' &= \nu \bar \eps \tilde \eta , \\
	\tilde \eta' &= \nu \bar \eps \left[ \tilde c \tilde \eta - \frac{1}{2} \psi \theta \nu^{-1} \bar \sigma^{-2} \e^{- (1 - \theta) / \nu \bar \sigma} \right] , \\
	\psi' &= - \tilde c - \tilde \eta + \tilde c ( \theta + \psi ) ,
\end{split}
\]
where we have permitted an abuse of notation by allowing the prime to denote differentiation to a rescaled independent variable (we have multiplied the right-hand side by $\nu^{1/2}$). In order to simplify notation, we permit a further abuse of notation by dropping the tildes and consider
\begin{equation}
	\label{eq:main_2}
	\begin{split}
		\theta' &= \nu \bar \eps \eta , \\
		\eta' &= \nu \bar \eps \left[ c \eta - \frac{1}{2} \psi \theta \nu^{-1} \bar \sigma^{-2} \e^{- (1 - \theta) / \nu \bar \sigma} \right] , \\
		\psi' &= - c - \eta + c ( \theta + \psi ) ,
	\end{split}
\end{equation}
with $0 \leq \nu \ll 1$, $(\bar \eps, \bar \sigma) \in \mathbb S^1 \cap [0,\infty)^2$ and $c> 0$. The analysis in the convective-diffusive zone will apply directly to this system. In the reactive-diffusive zone, we work in two different parameter charts associated with the blow-up \eqref{eq:par_blow-up}: $\mathcal P_1 : \bar \sigma = 1$ and $\mathcal P_3 : \bar \eps = 1$. We denote the local coordinates/parameters by
\[
\mathcal P_1 : \bar \sigma = 1, \quad (\eps, \sigma) = (\nu_1 \eps_1, \nu_1) , \qquad
\mathcal P_3 : \bar \eps = 1, \quad (\eps, \sigma) = (\nu_3, \nu_3 \sigma_3) ,
\]
and sketch the corresponding axes in Figure \ref{fig:par_space_blow-up}. Note that when $\sigma_3 > 0$, local coordinates in $\mathcal P_1$ and $\mathcal P_3$ are related via
\[
\nu_1 = \nu_3 \eps_3 , \qquad 
\eps_1 = \sigma_3^{-1} .
\]
The indices $i \in \{1, 3\}$ have been chosen to align with the corresponding regions $\mathcal R_i$ in the $(\eps, \sigma)$-plane. In particular:
\begin{itemize}
	\item $\mathcal R_1$ is considered in $\mathcal P_1$. 
	Since  
	$\eps_1 = \eps / \sigma$, the asymptotic regime $0 \leq \eps_1 \ll 1$ corresponds to a subset of $\mathcal U$ defined by $0 \leq \eps \ll \sigma \ll 1$. Notice also that $\mathcal R_1 = [0, \beta_1) \times (0, \sigma_0)$ in $(\eps_1, \sigma)$-coordinates, where $\beta_1 > 0$ is the constant defined near the start of Section \ref{sub:main_results}.
	\item $\mathcal R_3$ is considered in $\mathcal P_3$. 
	Since 
	$\sigma_3 = \sigma / \eps$, the asymptotic regime $0 < \sigma_3 \ll 1$ corresponds to a subset of $\mathcal U$ defined by $0 < \sigma \ll \eps \ll 1$. Notice also that $\mathcal R_3 = [0,\eps_0) \times (0, \beta_3)$ in $(\eps, \sigma_3)$-coordinates, where $\beta_3 > 0$ is the constant defined near the start of Section \ref{sub:main_results}.
\end{itemize}
In what follows we will write $\nu_1 = \sigma$ in $\mathcal P_1$ and $\nu_3 = \eps$ in $\mathcal P_3$, in order to minimise the number of subscripts and simplify notation. Thus we shall work with the following coordinates in $\mathcal P_1$ and $\mathcal P_3$:
\[
\mathcal P_1 : (\eps, \sigma) = (\sigma \eps_1, \sigma) , \qquad 
\mathcal P_3 : (\eps, \sigma) = (\eps, \eps \sigma_3) .
\]
In $\mathcal P_1$, system \eqref{eq:main_2} becomes \eqref{eq:main_P_sigma_results}. In $\mathcal P_3$, it becomes \eqref{eq:main_P_eps_results}.


%

\subsection{Convective-diffusive zone}
\label{sec:CV_zone}

Consider system \eqref{eq:main_2} in the convective-diffusive zone, i.e.~in $\{\theta < 1\}$. The layer problem associated with the limit $\nu \to 0$ is given by
\begin{equation}
	\label{eq:cv_zone_layer}
	\begin{split}
		\theta' &= 0 , \\
		\eta' &= 0 , \\
		\psi' &= - c - \eta + c (\theta + \psi) ,
	\end{split}
\end{equation}
and is defined for all $(\bar \eps, \bar \sigma) \in \mathbb S^1$. This system has a 2-dimensional critical manifold
\[
\mathcal M^L := \left\{ (\theta, \eta, 1 - \theta + \eta / c) : \theta \in [0,1), \eta \in \R \right\} ,
\]
which is normally hyperbolic and repelling with non-trivial eigenvalue $c > 0$ for all $(\bar \eps, \bar \sigma) \in \mathbb S^1$.

\begin{lemma}
	\label{lem:M_cv_zone}
	For each fixed $\alpha \in (0,1)$, $K > 0$, $k \in \mathbb N_{\geq 1}$ and $c > 0$, there exists an $\nu_0 > 0$ such that for all $\nu \in (0, \nu_0)$, the critical manifold $\mathcal M^L|_{\theta \in [0,\alpha]}$ perturbs to a $C^k$-smooth slow manifold of the form
	\[
	\mathcal M^L_\nu(c, \bar \sigma, \bar \eps) := \left\{ (\theta, \eta, \Psi(\theta, \eta, c, \bar \eps, \bar \sigma, \nu)) : \theta \in [0,\alpha], \eta \in [-K, K] \right\} .
	\]
	Here $\Psi(\theta, \eta, c, \bar \eps, \bar \sigma, \nu) = \Psi^L(\theta, \eta) + \nu \bar \eps \Psi_{rem} (\theta, \eta, c, \bar \eps, \bar \sigma, \nu)$, where $\Psi^L(\theta, \eta) := 1 - \theta + \eta / c$ and the remainder satisfies $\Psi_{rem} (\theta, \eta, c, \bar \eps, \bar \sigma, \nu) = \mathcal O(1)$ as $\nu \to 0$.
\end{lemma}

\begin{proof}
	This follows directly from Fenichel theory \cite{Fenichel1979,Jones1995,Wiggins2013}.
\end{proof}

The reduced dynamics on $\mathcal M^L_\nu(c, \bar \sigma, \bar \eps)$ are governed by the 2-dimensional problem
\begin{equation}
	\label{eq:reduced_cv_zone}
	\begin{split}
		\dot \theta &= \eta , \\
		\dot \eta &= c \eta - \frac{1}{2} \theta \Psi(\theta, \eta, c, \bar \eps, \bar \sigma) \nu^{-1} \bar \sigma^{-2} \e^{-(1 - \theta ) / \nu \bar \sigma} ,
	\end{split}
\end{equation}
where the dot denotes differentiation with respect to a rescaled independent variable (we have divided the right-hand side by $\nu \bar \eps$). System \eqref{eq:reduced_cv_zone} defines a nested slow-fast problem in non-standard form. The critical manifold associated with the limiting problem when $\nu \to 0$ is given by
\[
\widetilde{\mathcal C}^L := \left\{ (\theta, 0) : \theta \in [0,1) \right\} ,
\]
for all $c > 0$ and $(\bar \eps, \bar \sigma) \in \mathbb S^1$. A direct calculation shows that $\widetilde{\mathcal C}^L$ is normally hyperbolic and repelling; the non-trivial eigenvalue associated with the linearisation along $\widetilde{\mathcal C}^L$ is $c > 0$. Fast fibers are obtained by considering the equation $\dd \eta / \dd \theta = c$, and the fast fiber associated with base point $\widetilde Q_1 : (0,0)$ (which corresponds to $\mathcal Q_1$ in $(\theta, \eta, \psi)$-space) is contained within
\[
\mathfrak F^u(\widetilde Q_1) := \left\{ (\theta, c \theta) : \theta \in [0,1) \right\} .
\] 
We can also construct the smooth $2$-dimensional set
\begin{equation}
	\label{eq:Fu}
	\mathcal F^u(\mathcal Q_1) := \bigcup_{p \in \mathfrak F^u(\widetilde{\mathcal Q}_1)} \{ p \} \times [0,1] =
	\left \{ (\theta, c \theta, \psi) : \theta \in [0,1), \psi \in [0,1] \right \} .
\end{equation}
This set is analogous to the $2$-dimensional fast fiber that was denoted with the same notation in Section \ref{sec:ZFK_proof}, except that we have obtained it here by taking union over the $1$-dimensional fibers associated with $\mathcal M^L$ which have base points along $\mathfrak F^u(\widetilde{\mathcal Q}_1)$. 

\begin{figure}[t!]
	\centering
	\includegraphics[scale=0.45]{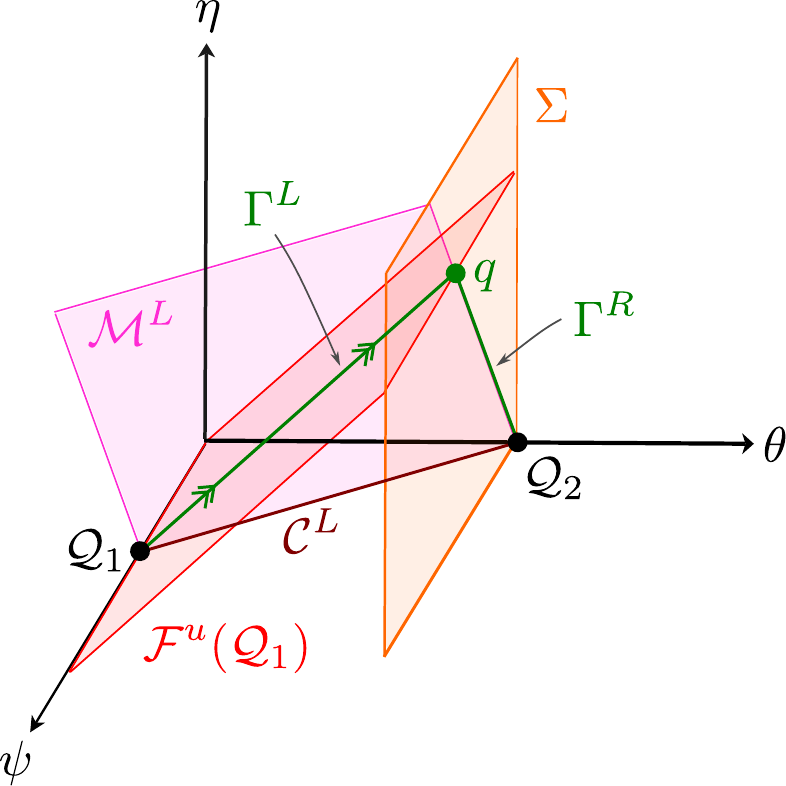}
	\caption{Singular geometry and dynamics for system \eqref{eq:main} in the convective-diffusive zone. The normally repelling critical manifold $\mathcal M^L$ is shown in shaded magenta, the nested normally repelling critical manifold $\mathcal C^L \subset \mathcal M^L$ is shown in dark red, and the set $\mathcal F^u(\mathcal Q_1)$ defined in \eqref{eq:Fu} is shown again in shaded red (the range of $\psi$-values for which this set is defined have been extended here and in subsequent figures for illustrative purposes). The orbit segment $\Gamma^L$, which coincides with the fast fiber $\mathfrak F^u(\widetilde{\mathcal Q}_1)$ contained within $\mathcal M^L$, is shown in green. The degenerate set $\Sigma$ is shown in orange, along with the (currently unresolved) orbit segment $\Gamma^R$ which connects to $\mathcal Q_2$.}
	\label{fig:cv_zone}
\end{figure}

The following result characterises the perturbation of $\mathfrak F^u(\widetilde{\mathcal Q}_1)$ as a $1$-dimensional curve in $(\theta, \eta, \psi)$-space that we shall denote by $W^{uuu}(\mathcal Q_1)$, and the perturbation of $\mathcal F^u(\mathcal Q_1)$ as a $2$-dimensional surface $W^{uu}(\mathcal Q_1)$ which coincides with the strong unstable manifold of $\mathcal Q_1$ when $\eps > 0$ is fixed. Both of these objects will play an important role in the analysis.

\begin{lemma}
	\label{lem:unstable_manifold_cv_zone}
	For each fixed $\alpha \in (0,1)$, $k \in \mathbb N_{\geq 1}$ and $c > 0$, there exists an $\nu_0 > 0$ such that for all $\nu \in [0,\nu_0)$ and $(\bar \eps, \bar \sigma) \in \mathbb S^1$, the following assertions hold true:
	\begin{enumerate}
		\item[(i)] $\mathfrak F^u(\widetilde{\mathcal Q}_1)|_{\theta \in [0, \alpha]}$ persists as a $C^k$-smooth locally invariant curve of the form
		\[
		W^{uuu}(\mathcal Q_1)|_{\theta \in [0,\alpha]} =
		\left\{ (\theta, \tilde \eta^u(\theta, c, \bar \eps, \bar \sigma), \tilde \psi^u(\theta, c, \bar \eps, \bar \sigma) ) : \theta \in [0,\alpha] \right\} ,
		\]
		where $\tilde \eta^u(\theta, c, \bar \eps, \bar \sigma) = c \theta + \mathcal O((\nu \bar \sigma)^k)$ as $\nu \to 0$ 
		and $\tilde \psi^u (\theta, c, \bar \eps, \bar \sigma) := \Psi(\theta, \tilde \eta^u(\theta, c, \bar \eps, \bar \sigma), c, \bar \eps, \bar \sigma)$.
		\item[(ii)] $\mathcal F^u(\mathcal Q_1)|_{\theta \in [0,\alpha]}$ persists as a $C^{k-1}$-smooth locally invariant manifold of the form
		\[
		W^{uu}(\mathcal Q_1)|_{\theta \in [0,\alpha]} = \left\{ (\theta, \eta^u(\theta, \psi, c, \bar \eps, \bar \sigma), \psi) : \theta \in [0,\alpha], \psi \in [0,1] \right\} ,
		\]
		where $\eta^u$ satisfies $\eta^u(\theta, \psi, c, \bar \eps, \bar \sigma ) = c \theta + \mathcal O((\nu \bar \sigma)^k)$ as $\nu \to 0$.
	\end{enumerate}
\end{lemma}

\begin{proof}
	We first prove the statements pertaining to the $1$-dimensional strong unstable manifold $W^{uuu}(\mathcal Q_1)$ within $\mathcal M^L_\nu(c, \bar \eps, \bar \sigma)$. Since $\widetilde C^L$ is normally hyperbolic as a critical manifold for system \eqref{eq:reduced_cv_zone}, Fenichel theory implies that for each $k \in \mathbb N_{> 0}$ there exists a $\nu_0 > 0$ such that for all $\nu \in (0, \nu_0)$, the unstable fiber $\mathfrak F^u(\widetilde{\mathcal Q}_1)|_{\theta \in [0,\alpha]}$ persists as a $C^k$-smooth strong unstable manifold $W^{uu}(\widetilde{\mathcal Q}_1)$. A direct calculation shows that
	\[
	W^{uu}(\widetilde{\mathcal Q}_1)|_{\theta \in [0,\alpha]} = \{ (\theta, \tilde \eta^u(\theta, c, \bar \eps, \bar \sigma)) : \theta \in [0,\alpha] \} ,
	\]
	where $\tilde \eta^u(\theta, c, \bar \eps, \bar \sigma)$ is $C^k$-smooth and satisfies $\tilde \eta^u(\theta, c, \bar \eps, \bar \sigma) = c \theta + \mathcal O((\nu \bar \sigma)^k)$ as $\nu \to 0$. The expression for $W^{uuu}(\mathcal Q_1)|_{\theta \in [0,\alpha]}$ follows from Lemma \ref{lem:M_cv_zone} and the fact that $W^{uuu}(\mathcal Q_1)|_{\theta \in [0,\alpha]} \subset \mathcal M_\nu(c, \bar \eps, \bar \sigma)$.
	
	The statements pertaining to the $2$-dimensional strong unstable manifold $W^{uu}(\mathcal Q_1)$ can now be obtained using Fenichel theory, since the flow along $W^{uuu}(\mathcal Q_1)$ defines a flow along the base for a $2$-dimensional manifold of fast fibers $W^{uu}(\mathcal Q_1)$ which converges to $\mathcal F^u(\mathcal Q_1)$ when $\nu \to 0$. This manifold is $C^{k-1}$-smooth because standard results from Fenichel theory \cite{Fenichel1979,Jones1995,Wiggins2013} only guarantee $C^{k-1}$-smoothness of the foliation with respect to base point variation.
\end{proof}

Among other things, Lemma \ref{lem:unstable_manifold_cv_zone} describes the perturbation of the singular orbit segment
\begin{equation}
	\label{eq:Gamma^L}
	\Gamma^L := \{ (\theta, c \theta, 1) : \theta \in [0,1) \}
\end{equation}
on $\theta \in [0,\alpha]$. See Figure \ref{fig:cv_zone} for a sketch of the geometry and dynamics in the singular limit.

\subsection{Region $\mathcal R_1$}
\label{sub:proof_R1}

In order to understand the geometry and dynamics in $\mathcal R_1$, we work in chart $\mathcal P_1$. In this case, system \eqref{eq:main_2} becomes
\begin{equation}
	\label{eq:main_P_sigma}
	\begin{split}
		\theta' &= \sigma \eps_1 \eta , \\
		\eta' &= \sigma \eps_1 \left[ c \eta - \frac{1}{2} \theta \psi \sigma^{-1} \e^{- (1 - \theta) / \sigma} \right] , \\
		\psi' &= - c - \eta + c ( \theta + \psi ) .
	\end{split}
\end{equation}
Since we are working in $\mathcal R_1$, we assume that $0 < \sigma \ll 1$ and $0 \leq \eps_1 \ll 1$. In order to understand the dynamics in the reactive-diffusive zone, i.e.~close to $\Sigma$, we consider the extended system
\[
\begin{split}
	\theta' &= \sigma \eps_1 \eta , \\
	\eta' &= \sigma \eps_1 \left[ c \eta - \frac{1}{2} \theta \psi \sigma^{-1} \e^{- (1 - \theta) / \sigma} \right] , \\
	\psi' &= - c - \eta + c ( \theta + \psi ) , \\
	\sigma' &= 0 ,
\end{split}
\]
and blow-up the (extended) degenerate set $\Sigma \times \{0\}$ via
\begin{equation}
	\label{eq:blow-up_1}
	r \geq 0 , \ (\bar \theta, \bar \sigma) \in \mathbb S^1 \mapsto 
	\begin{cases}
		\theta = 1 + r \bar \theta, \\
		\sigma = r \bar \sigma .
	\end{cases}
\end{equation}
Only two coordinate charts will be necessary: an entry chart $\mathcal K_1 : \bar \theta = - 1$, and the scaling chart $\mathcal K_2 : \bar \sigma = 1$. Local coordinates in charts will be denoted by
\[
\mathcal K_1 : (\theta, \eta, \psi, \sigma ) = (1 - r_1, \eta, \psi, r_1 \sigma_1) , \qquad 
\mathcal K_2 : (\theta, \eta, \psi, \sigma ) = (1 + \sigma \theta_2, \eta, \psi, \sigma) , 
\]
and the coordinate change between charts is given by
\[
\theta_2 = - \sigma_1^{-1}, \qquad 
r_2 = r_1 \sigma_1, 
\]
when $\sigma_1 > 0$.

\begin{remark}
	In contrast to the analysis in $\mathcal R_4$, we need to blow-up the entire set $\Sigma \times \{0\}$. Heuristically speaking, this is necessary here but not in $\mathcal R_4$ because we need to cover an $\mathcal O(1)$ distance in $\psi$ to `resolve' the orbit segment $\Gamma^R$ shown in Figure \ref{fig:cv_zone}.
\end{remark}

The dynamics in the reactive-diffusive zone are described in the rescaling chart $\mathcal K_2$. The equations in this chart are
\begin{equation}
	\label{eq:main_rd_zone_P1}
	\begin{split}
		\theta_2' &= \eps_1 \eta , \\
		\eta' &= \eps_1 \left[ - \frac{1}{2} (1 + \sigma \theta_2) \psi \e^{\theta_2} + \sigma c \eta \right] , \\
		\psi' &= - \eta + c \psi + c \sigma \theta_2 .
	\end{split}
\end{equation}
Note that the point $\mathcal Q_2$, which lies at the origin $(0,0,0)$ in $\mathcal K_2$ coordinates, is an equilibrium of system for all $\eps_1, \sigma \geq 0$. Moreover, system \eqref{eq:main_rd_zone_P1} is slow-fast in standard form with respect to the limit $\eps_1 \to 0$, for all $\sigma \geq 0$. Letting $\eps_1 \to 0$ yields a layer problem with a $2$-dimensional critical manifold
\[
\mathcal M^R(\sigma) = \left\{ (\theta_2, \eta, c^{-1} (\eta - c \sigma \theta_2) ) : \theta_2 \in \R, \eta \in \R \right\} ,
\]
for all $\sigma \geq 0$, which is normally hyperbolic and repelling with non-trivial eigenvalue $c > 0$. Notice that $\mathcal Q_2 \in \mathcal M^R(\sigma)$, for any $\sigma \geq 0$.

\begin{lemma}
	\label{lem:M_rd_zone}
	Fix $c > 0$ and any $K > 0$. There exists an $\eps_{10} > 0$ and $\sigma_0 > 0$ such that for all $(\eps_1, \sigma) \in [0, \eps_{10}) \times [0, \sigma_0)$, the critical manifold $\mathcal M^R(\sigma) |_{(\theta_2, \eta) \in [-K, K]^2}$ perturbs to a slow manifold of the form
	\[
	\mathcal M^R_{\eps_1}(\sigma) := \left\{ (\theta_2, \eta, \Psi_2(\theta_2, \eta, \eps_1, \sigma)) : \theta_2 \in [-K, K], \eta \in [-K, K] \right\} .
	\]
	Here $\Psi_2(\theta_2, \eta, \eps_1, \sigma) = \Psi_{2,0}(\theta_2, \eta, \sigma) + \eps_1 \Psi_{2,rem}(\theta_2, \eta, \eps_1, \sigma)$, where $\Psi_{2,0}(\theta_2, \eta, \sigma) := c^{-1} (\eta - c \sigma \theta_2)$ and the remainder satisfies $\Psi_{2,rem}(0,0,\eps_1,\sigma) \equiv 0$.
\end{lemma}

\begin{proof}
	The proof is analogous to that of Lemma \ref{lem:M_cv_zone}, and follows directly from Fenichel theory. The fact that $\Psi_{2,rem}(0,0,\eps_1,\sigma) \equiv 0$ is a consequence of the fact that $\mathcal Q_2$ is an equilibrium of system \eqref{eq:main_rd_zone_P1} for all $\eps_1, \sigma \geq 0$.
\end{proof}

The dynamics on $\mathcal M^R_{\eps_1}(\sigma)$ is governed by the planar system
\begin{equation}
	\label{eq:reduced_rd_zone_P1}
	\begin{split}
		\dot \theta_2 &= \eta, \\
		\dot \eta &= -\frac{1}{2} (1 + \sigma \theta_2) \Psi_2(\theta_2, \eta, \eps_1, \sigma) \e^{\theta_2} + \sigma c \eta ,
	\end{split}
\end{equation}
where the overdot now denotes differentiation with respect to $\zeta_1 = \eps_1 \zeta$. Notice that $\widetilde Q_2 : (0,0)$ is an equilibrium for this system all $\eps_1 \in [0, \eps_{10})$ and $\sigma \geq 0$. 
The following result uses the reduced system \eqref{eq:reduced_rd_zone_P1} in order to provide an asymptotic description of the stable manifold $W^s(\mathcal Q_2)$ in the 3-dimensional system \eqref{eq:main_rd_zone_P1} on an arbitrarily large but compact domain.

\begin{lemma}
	\label{lem:stable_manifold_rd_zone}
	Fix $c > 0$, the same $K>0$ from Lemma \ref{lem:M_rd_zone} and any $k \in \mathbb N_{\geq 1}$. There exists an $\eps_{10} > 0$ and a $\sigma_{0} > 0$ such that for all $(\eps_1, \sigma) \in (0, \eps_{10}) \times (0, \sigma_{0})$, the intersection of the stable manifold $W^s(\mathcal Q_2)$ with $\{ \theta_2 \in [-K, 0] \}$ is given by
	\[
	W^s(\mathcal Q_2)|_{\theta_2 \in [-K, 0]} = \left\{ (\theta_2, \eta^s(\theta_2, \eps_1, \sigma), \psi^s(\theta_2, \eps_1, \sigma)) : \theta_2 \in [-K, 0] \right\} .
	\]
	The functions $\eta^s$ and $\psi^s$ are $C^k$-smooth in their arguments and satisfy
	\[
	\eta^s(\theta_2, 0, 0) = \frac{1}{2 c} \left( 1 - \e^{\theta_2} \right) , \qquad 
	\psi^s(\theta_2, 0, 0) = \frac{1}{2 c^2} \left( 1 - \e^{\theta_2} \right) .
	\]
\end{lemma}

\begin{proof}
	System \eqref{eq:reduced_rd_zone_P1} is a regular perturbation problem if one considers the limit $\eps_1 \to 0$ with $\sigma > 0$ fixed or the limit $\sigma \to 0$ with $\eps_1 > 0$ fixed, but it is singularly perturbed in the dual limit $(\eps_1, \sigma) \to (0,0)$ (there is a critical manifold along the $\theta_2$-axis when $\eps_1 = \sigma = 0$). This motivates a second blow-up in parameters:
	\[
	\mu \geq 0, \ (\bar \eps_1, \bar \sigma) \in \mathbb S^1 \mapsto
	\begin{cases}
		\eps_1 = \mu \bar \eps_1 , \\
		\sigma \ = \mu \bar \sigma .
	\end{cases}
	\]
	This leads to the system
	\[
	\begin{split}
		\dot \theta_2 &= \eta, \\
		\dot \eta &= - \frac{1}{2} (1 + \mu \bar \sigma \theta_2) \Psi_2(\theta_2, \eta, \mu \bar \eps_1, \mu \bar \sigma) \e^{\theta_2} + \mu \bar \sigma c \eta ,
	\end{split}
	\]
	which is slow-fast with respect to $\mu \to 0$: the layer problem 
	\[
	\begin{split}
		\dot \theta_2 &= \eta, \\
		\dot \eta &= - \frac{1}{2 c} \e^{\theta_2} \eta ,
	\end{split}
	\]
	has a 1-dimensional critical manifold
	\begin{equation}
		\label{eq:widetilde_C^R}
		\widetilde{\mathcal C}^R = \left\{ (\theta_2, 0) : \theta_2 \in \R \right\} ,
	\end{equation}
	which is normally hyperbolic and attracting on compact intervals for $\theta_2$ (the non-trivial eigenvalue is given by $- \tfrac{1}{2} c^{-1} \e^{\theta_2} < 0$). Moreover, $\widetilde Q_2 \in \widetilde{\mathcal C}^R$ and Fenichel theory implies that the 1-dimensional stable fiber $\mathcal F^s(Q_2)$ persists for all $0 < \eps_1 \ll 1$ as a $C^k$-smooth 1-dimensional stable manifold $W^s(\widetilde Q_2)$.
	Solving
	\[
	\frac{\dd \eta}{\dd \theta_2} = - \frac{1}{2 c} \e^{\theta_2} 
	\]
	shows that fast fibers are contained within sets defined by $\eta = \alpha - \tfrac{1}{2} c^{-1} \e^{\theta_2}$, where $\alpha$ is the integration constant. It follows that
	\[
	\mathcal F^s(\widetilde Q_2) : \eta = \frac{1}{2 c} \left( 1 - \e^{\theta_2} \right) 
	\]
	and therefore that
	\begin{equation}
		\label{eq:w^s_1}
		W^s(\widetilde Q_2) : \eta = \frac{1}{2 c} \left( 1 - \e^{\theta_2} \right) + \mathcal O(\mu) 
	\end{equation}
	on compact subsets of $\R^2$ as $\mu \to 0$. Blowing down to the original parameters and lifting this to the $3$-dimensional system using the fact that $W^s(\mathcal Q_2) \subset \mathcal M^R_{\eps_1}(\sigma)$ and the parameterisation for $\mathcal M^R_{\eps_1}(\sigma)$ in Lemma \ref{lem:M_rd_zone} yields the desired parameterisation for $W^s(\mathcal Q_2)$.
	\end{proof}
	
	Lemma \ref{lem:stable_manifold_rd_zone} describes the perturbation of the orbit segment
	\begin{equation}
		\label{eq:Gamma^R_R1}
		\Gamma^R := \left\{ (\theta_2, \eta^s(\theta_2, 0, 0), \psi^s(\theta_2, 0, 0)) : \theta_2 \in (-\infty, 0] \right\} ,
	\end{equation}
	shown in Figure \ref{fig:zfk_R1}, on $\theta_2 \in [-K,0]$.

\subsubsection{Singular heteroclinic orbits and proof of Theorem \ref{thm:main_1}}

\begin{figure}[t!]
	\centering
	\includegraphics[scale=0.4]{zfk_R1}
	\qquad \qquad
	\includegraphics[scale=0.4]{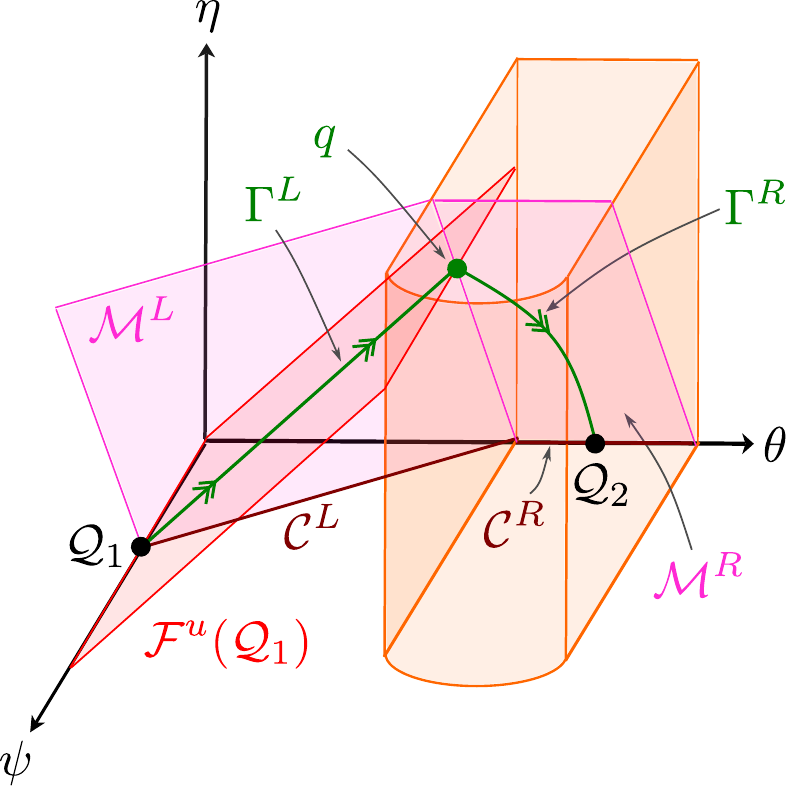}
	\caption{Singular geometry and dynamics before (left) and after (right) blowing up $\Sigma$ via \eqref{eq:blow-up_1}. The figure on the left is the same as Figure \ref{fig:cv_zone}. On the right, the blow-up manifold is shown in shaded orange. As with earlier figures, we sketch the limiting dynamics in $\{\bar \sigma = 0\}$ ($\{ r = 0 \}$) on the outside (inside) the blow-up manifold. In particular, the orbit segment $\Gamma^R$ which connects the endpoint $q$ of $\Gamma^L$ to $\mathcal Q_2$ when $c = 1 / \sqrt{2}$ is shown in green. The normally repelling critical manifold $\mathcal M^R(\sigma)$ is also shown (here with $\sigma = 0$, denoted by $\mathcal M^R = \mathcal M^R(0)$) in shaded magenta, along with the nested critical manifold $\mathcal C^R$ which is obtained by lifting $\widetilde{\mathcal C}^R$ as defined in \eqref{eq:widetilde_C^R} to $(\theta_2, \eta, \psi)$-space (which is shown in dark red). $\mathcal C^R$ is normally attracting within for the reduced flow in $\mathcal M^R$.}
	\label{fig:zfk_R1}
\end{figure}

Using the expressions for $\eta^u(\theta, 0, 0)$ and $\eta^s(\theta, 0, 0)$ given in Lemmas \ref{lem:unstable_manifold_cv_zone} and \ref{lem:stable_manifold_rd_zone} respectively, we obtain a formal leading order condition for a connection between the orbit segments $\Gamma^L$ and $\Gamma^R$ defined in \eqref{eq:Gamma^L} and \eqref{eq:Gamma^R_R1} respectively, namely
\[
c = \frac{1}{\sqrt{2}}.
\]
This single condition simultaneously satisfies both of the formal leading order conditions
\[
\lim_{\theta \to 1^-} \eta^u(\theta, 0, 0) = \lim_{\theta_2 \to -\infty} \eta^s(\theta_2, 0, 0) , \qquad 
\lim_{\theta \to 1^-} \psi^u(\theta, 0, 0) = \lim_{\theta_2 \to -\infty} \psi^s(\theta_2, 0, 0) ,
\]
and it leads to the singular heteroclinic orbit $\Gamma := \Gamma^L \cup \Gamma^R$ that is sketched in Figure \ref{fig:zfk_R1}. The orbit segments $\Gamma^L$ and $\Gamma^R$ can also be defined in chart $\mathcal K_1$ coordinates as follows:
\[
\begin{split}
	\Gamma^L &:= \left\{ (r_1, \eta^u(1 - r_1, 0, 0) , \psi^u(1 - r_1, 0, 0) , 0 ) : r_1 \in [0,1] \right\} , \\
	\Gamma^R &:= \left\{ (0, \eta^s( - \sigma_1^{-1}, 0, 0) ,  \psi^s(-\sigma_1^{-1}, 0, 0) , \sigma_1 ) : \sigma_1 \in [0,\infty) \right\} .
\end{split}
\]
In order to prove Theorem \ref{thm:main_1}, we need to show that $\Gamma$ perturbs to a nearby heteroclinic orbit in $W^{uu}(\mathcal Q_1) \cap W^s(\mathcal Q_2)$ when $c = \bar c(\eps_1, \sigma)$ with $0 \leq \eps_1 \ll 1$ and $0 < \sigma \ll 1$, i.e.~with $(\eps, \sigma) \in \mathcal R_1$. This reduces to a connection problem in chart $\mathcal K_1$.

The equations in chart $\mathcal K_1$ are given by
\begin{equation}
	\label{eq:K1_R1_original}
	\begin{split}
		r_1' &= - \eps_1 r_1 \sigma_1 \eta, \\
		\eta' &= \eps_1 \left(- \frac{1}{2} (1 - r_1) \psi \e^{-1 / \sigma_1} + c \sigma_1 r_1 \eta \right), \\
		\psi' &= - \eta + c \psi - c r_1 , \\
		\sigma_1' &= \eps_1 \sigma_1^2 \eta .
\end{split}
\end{equation}
This is a slow-fast system in standard form with $0 \leq \eps_1 \ll 1$. The corresponding layer problem, which is obtained by taking $\eps_1 \to 0$, has a 3-dimensional critical manifold
\[
\mathcal M_1 := \left\{ (r_1, \eta, c^{-1} (\eta + c r_1), \sigma_1) : r_1 \geq 0, \eta \in \R, \sigma_1 \geq 0 \right\}
\]
which coincides with the critical manifold $\mathcal M^L$ on $\{ r_1 > 0 \}$, and $\mathcal M^R(\sigma)$ on $\{ \sigma_1 > 0 \}$. Similarly to $\mathcal M^L$ and $\mathcal M^R(\sigma)$, $\mathcal M_1$ is normally hyperbolic and repelling with non-trivial eigenvalue $c > 0$.

\begin{lemma}
	\label{lem:M_connection}
	Fix $\rho, \varrho, \Delta > 0$, and any $k \in \mathbb N_{\geq 1}$. There exists an $\eps_{10} > 0$ such that for all $\eps_1 \in [0, \eps_{10})$, a compact submanifold of the critical manifold $\mathcal M_1$ perturbs to a slow manifold of the form
	\[
	\mathcal M_{1, \eps_1} := \left\{ (r_1, \eta, \Psi_1(r_1, \eta, \sigma_1, \eps_1) , \sigma_1) : r_1 \in [0, \rho], \eta \in [-\Delta, \Delta], \sigma_1 \in [0, \varrho] \right\} .
	\]
	Here $\Psi_1(r_1, \eta, \sigma_1, \eps_1) = \Psi_{1,0}(r_1, \eta) + \eps_1 \Psi_{1,rem}(r_1, \eta, \sigma_1, \eps_1)$, where $\Psi_{1,0}(r_1, \eta) = c^{-1} (\eta + c r_1)$ and the remainder satisfies $\Psi_{1,rem}(r_1, \eta, 0, \eps_1) = 0$.
\end{lemma}

\begin{proof}
	Fenichel theory. The additional property $\Psi_{1,rem}(r_1, \eta, 0, \eps_1) = 0$ follows from the fact that the equations $\sigma_1 = 0$ and $\psi = \Psi_{1,0}(r_1,\eta)$ define a 2-dimensional critical manifold of system \eqref{eq:K1_R1_original} for all $\eps_1 \geq 0$.
\end{proof}

The slow manifold $\mathcal M_{1,\eps_1}$ connects the slow manifolds $\mathcal M^L_\nu(c, \bar \eps, \bar \sigma)$ and $\mathcal M^R_{\eps_1}(\sigma)$ that were identified in the convective-diffusive and reactive-diffusive zones and described in Lemmas \ref{lem:M_cv_zone} and \ref{lem:M_rd_zone} respectively. In the following, it suffices to consider the dynamics on $\mathcal M_{1,\eps_1}$. In particular, the problem of identifying a heteroclinic connection in $W^{uu}(\mathcal Q_1) \cap W^s(\mathcal Q_2)$ reduces to the problem of identifying a heteroclinic connection in $W^{uuu}(\mathcal Q_1) \cap W^s(\mathcal Q_2)$.

\begin{remark}
	Taken together, Lemmas \ref{lem:M_cv_zone}, \ref{lem:M_rd_zone} and \ref{lem:M_connection} prove the existence of a Fenichel slow manifold $\overline{\mathcal M}_{\eps_1}(\sigma)$ within the blown-up space which is defined over the entire interval $\theta \in [0,1]$ of interest, for all $0 \leq \eps_1 \ll 1$ sufficiently small. This slow manifold blows down to an invariant manifold $\mathcal M_{\eps_1}(\sigma)$ which is (i) not a Fenichel slow manifold in the strict sense due to the loss of smoothness along $\Sigma$ as $\sigma \to 0$, but (ii) nevertheless locally invariant and normally repelling for all $0 < \sigma \ll 1$. Similar methods were recently applied in \cite{Jelbart2026} in order to prove the existence of an attracting invariant manifold which justifies the use of a quasi-steady state reduction in a model for gene regulatory dynamics.
\end{remark}

The slow dynamics on $\mathcal M_{1, \eps_1}$ are governed by
\[
\begin{split}
	\dot r_1 &= - r_1 \sigma_1 \eta, \\
	\dot \eta &= - \frac{1}{2} (1 - r_1) \Psi_1(r_1, \eta, \sigma_1, \eps_1) \e^{-1 / \sigma_1} + c r_1 \sigma_1 \eta , \\
	\dot \sigma_1 &= \sigma_1^2 \eta ,
\end{split}
\]
where the dot denotes differentiation with respect to $\zeta_1 = \eps_1 \zeta$ (this is the same as the time-scale associated with system \eqref{eq:reduced_rd_zone_P1}). Since we are interested in the dynamics close to the point $q : (0, c, 0)$ (the endpoint of $\Gamma^L$), we may divide the right-hand side by $\sigma_1 \eta$ in order to obtain a system with decoupled equations for $r_1'$ and $\sigma_1'$:
\begin{equation}
	\label{eq:K1_R1}
	\begin{split}
		\dot r_1 &= - r_1 , \\
		\dot \eta &= - \frac{1}{2} \eta^{-1} (1 - r_1) \Psi_1(r_1, \eta, \sigma_1, \eps_1) \sigma_1^{-1} \e^{-1 / \sigma_1} + c r_1 , \\
		\dot \sigma_1 &= \sigma_1 ,
	\end{split}
\end{equation}
where we have permitted an abuse of notation by using the dots to denote differentiation with respect to the new independent variable. System \eqref{eq:K1_R1} has a line of resonant saddles
\[
L := \left\{ (0, \eta, 0) : \eta \in \R \right\} ,
\]
(the nonzero eigenvalues of the Jacobian along $L$ are $\pm 1$). Our first step towards understanding the passage past $q \in L$ is to obtain a suitable local normal form.

\begin{lemma}
	\label{lem:K1_normal_form_R1}
	There exists a $\delta > 0$, an $\eps_{10} > 0$ and a fibered diffeomorphism $f : \R \times [0,\delta] \times [0,\eps_{10}) \to \R$ such that
	\begin{equation}
		\label{eq:f}
		f(u, \sigma_1, 0) = u - \frac{1}{2c} \e^{- 1 / \sigma_1} 
	\end{equation}
	and the change of coordinates defined by
	\[
	\label{eq:y1_coordinates_R1}
	(r_1, u, \sigma_1) \mapsto \eta = -c r_1 + f(u, \sigma_1, \eps_1) 
	\]
	transforms system \eqref{eq:K1_R1} into the following local normal form near $q$:
	\begin{equation}
		\label{eq:matching_eqns_R1}
		\begin{split}
			\dot r_1 &= - r_1 , \\
			\dot u &= r_1 F(r_1, u, \sigma_1, \eps_1) , \\
			\dot \sigma_1 &= \sigma_1 ,
		\end{split}
	\end{equation}
	where the function $F(r_1, u, \sigma_1, \eps_1)$ is smooth and flat with respect to $\sigma_1 \to 0$.
\end{lemma}

\begin{proof}
	Applying the transformation to the equation for $\dot \eta$ and expanding about $r_1 = 0$ leads to the following equation for $\dot u$:
	\[
	\frac{\partial f}{\partial u} \dot u = - \sigma_1 \frac{\partial f}{\partial \sigma_1} - \frac{1}{2} \left( c^{-1} + \eps_1 \frac{\Psi_{1,rem}(0, f(u, \sigma_1, \eps_1), \sigma_1, \eps_1)}{f(u, \sigma_1, \eps_1)} \right) \sigma_1^{-1} \e^{-1 / \sigma_1} + \mathcal O(r_1 \sigma_1^{-1} \e^{-1 / \sigma_1}) .
	\]
	Requiring the leading order part as $r_1 \to 0$ to be zero leads to the following solvability condition for $f$:
	\[
	\frac{\partial f}{\partial \sigma_1} = - \frac{1}{2} \left( c^{-1} + \eps_1 \frac{\Psi_{1,rem}(0, f(u, \sigma_1, \eps_1), \sigma_1, \eps_1)}{f(u, \sigma_1, \eps_1)} \right) \sigma_1^{-2} \e^{-1 / \sigma_1} .
	\]
	Setting $\eps_1 = 0$ and integrating yields the explicit form for $f(u, \sigma_1, 0)$ in equation \eqref{eq:f}. The fact that a unique solution $\tilde f$ exists for $\eps_1 \in [0, \eps_{10})$ when $\eps_{10} > 0$ follows from the Picard-Lindel\"of theorem (local existence and uniqueness of solutions and smooth dependence on parameters). Choosing $\tilde f = f$ yields the desired result.
\end{proof}

The form of the transformation described in Lemma \ref{lem:K1_normal_form_R1} was inspired by the ZFK analysis in \cite[Sec.~5.2]{Jelbart2025b}, which was in turn inspired by a normal form derivation in \cite{deMaesschalck2016}. It defines a normal form in the sense that $u = const.$ in both of the invariant planes $\{ r_1 = 0 \}$ and $\{ \sigma_1 = 0 \}$, for any $\eps_1 \in [0, \eps_{10})$. 

Now let $\pi : \Delta^L \to \Delta^R$ denote the transition map induced by the flow of system \eqref{eq:matching_eqns_R1}, where
\[
\Delta^L := \left\{ (\rho, u, \sigma_1) : |u - c| \in [-\kappa, \kappa] , \sigma_1 \in [0, \delta] \right\} , \qquad
\Delta^R := \left\{ (r_1, u, \delta) : r_1 \in [0, \rho], |u - c| \in [-\tilde \kappa, \tilde \kappa] \right\} ,
\]
where $\rho, \delta, \kappa > 0$ are small but fixed, and $\tilde \kappa > \kappa$.

\begin{proposition}
	\label{prop:pi_1_R1}
	Let $\eps_{10} > 0$ be the constant from Lemma \ref{lem:K1_normal_form_R1}. For sufficiently small but fixed $\rho, \delta, \kappa, \tilde \kappa > 0$ with $\tilde \kappa > \kappa$, and for all $\eps_1 \in [0,\eps_{10})$, the transition map $\pi : \Delta^L \to \Delta^R$ is well-defined and given by
	\begin{equation}
		\label{eq:K1_map_R1}
		\pi : (\rho, u, \sigma_1) \mapsto 
		\left( \delta^{-1} \rho \sigma_1 , \phi_u(u, \sigma_1), \delta \right) ,
	\end{equation}
	where $\phi_u(u, \sigma_1) = u + \mathcal O(\sigma_1 \ln \sigma_1)$ as $\sigma_1 \to 0$.
\end{proposition}

\begin{proof}
	The first component $\delta^{-1} \rho \sigma_1$ can be obtained by direct integration of the $\dot r_1$ and $\dot \sigma_1$ equations, or directly from the conservation property $\sigma = r_1 \sigma_1 = \varrho \sigma_1 = r_1 \delta$. In order to show that $u \mapsto u + \mathcal O(\sigma_1 \ln \sigma_1)$ under $\pi$, notice that
	\begin{equation}
		\label{eq:u_eqn}
		\dot u = r_1 \sigma_1 \widetilde F(r_1, u, \sigma_1, \eps_1 ) = \sigma \widetilde F(r_1, u, \sigma_1, \eps_1 ),
	\end{equation}
	where $\widetilde F(r_1, u, \sigma_1, \eps_1 ) := \sigma_1^{-1} F(r_1, u, \sigma_1, \eps_1 )$ is smooth and flat with respect to $\sigma_1 \to 0$. Now fix $M_u > 0$ and define
	\[
	\widetilde Z_1 := \sup \left\{ \zeta_1 \in [0,Z_1] : | u(s_1) | \leq M_u \ \forall s_1 \in [0,\zeta_1] \right\} ,
	\]
	where $Z_1 = \ln (\delta / \sigma_1(0))$ is the transition time associated with the map. Since $(r_1, u, \sigma_1) \in D := [0, \rho] \times [-M_u, M_u] \times [0, \delta]$ for all $\zeta_1 \in [0, \widetilde Z_1]$, we can integrate \eqref{eq:u_eqn} over this interval to obtain the estimate
	\[
	| u(\zeta_1) - u(0) | \leq C \sigma \zeta_1 ,
	\]
	where $C > 0$ is a uniform upper bound for $\widetilde F(r_1, u, \sigma_1, \eps_1)$ on $D \times [0,\eps_{1,0}]$. Since this is controlled up to $\widetilde Z_1 = Z_1$, we have that
	\[
	u(Z_1) = u(0) + \mathcal O(\sigma \ln \sigma)
	\]
	as $\sigma \to 0$, for all $\eps_1 \in [0,\eps_{10})$. The expression in \eqref{eq:K1_map_R1} follows from $\sigma = \rho \sigma_1(0)$.
\end{proof}

We can now extend $W^{uuu}(\mathcal Q_1)$ up to $\Delta^R$ by combining Lemma \ref{lem:unstable_manifold_cv_zone} and Proposition \ref{prop:pi_1_R1}: using Lemma \ref{lem:M_cv_zone} and the local coordinate formulae for chart $\mathcal K_1$ and \eqref{eq:y1_coordinates_R1} we obtain
\[
\eta^{u,L}(c, \eps, \sigma) := \tilde \eta^u(1 - \rho, \eps, \sigma) = 
c (1 - \rho) + \mathcal O(\sigma^k) =
 - c \rho + u^{u,L}(c, \eps_1, \sigma) - \frac{1}{2} c^{-1} \e^{-\rho / \sigma} + \mathcal O(\eps_1)
\]
which leads to
\[
u^{u,L}(c, \eps_1, \sigma) = c + R^{u,L}(c, \eps_1, \sigma) ,
\]
where the remainder $R^{u,L}(\eps, \sigma)$ is $C^k$-smooth and $\mathcal O(\eps_1, \sigma^k)$. Combining this with Proposition \ref{prop:pi_1_R1} shows that the $u$-coordinate of $W^{uuu}(Q_1) \cap \Delta^R$, which we denote by $u^{u,R}(c, \eps_1, \sigma)$, satisfies
\[
u^{u,R}(c,\eps_1,\sigma) = u^{u,L}(c, \eps_1, \sigma) + \mathcal O(\sigma \ln \sigma) = c + R^{u,R}(c, \eps_1, \sigma)
\]
where the function $R^{u,R}(c,\eps_1,\sigma)$ is $C^k$-smooth in $(c, \eps_1)$, continuous in $\sigma$, and $\mathcal O(\eps_1, \sigma \ln \sigma)$. 

We now use Lemma \ref{lem:stable_manifold_rd_zone} and the appropriate change of coordinate formulae in order to write down the $u$-coordinate of the stable manifold $W^s(Q_2) \cap \Delta^R$, which we denote by $u^{s,R}(c, \eps_1, \sigma)$. We obtain
\[
\eta^{s,R}(c, \eps_1, \sigma) := \eta^s(-\delta^{-1}, \eps_1, \sigma)  =
u^{s,R}(c, \eps_1, \sigma) - \frac{1}{2} c^{-1} \e^{- 1 / \delta} + \mathcal O(\eps_1, \sigma) ,
\]
from which it follows (using Lemma \ref{lem:stable_manifold_rd_zone}) that
\[
u^{s,R}(c, \eps_1, \sigma) = \frac{1}{2c} + R^{s,R}(c, \eps_1, \sigma) ,
\]
where the function $R^{s,R}(c, \eps_1, \sigma)$ is $C^k$-smooth and satisfies $R^{s,R}(c, 0, 0) = 0$.

Finally, we define the separation function
\[
\mathcal D(c, \eps_1, \sigma) := u^{u,R}(c, \eps_1, \sigma) - u^{s,R}(c, \eps_1, \sigma)
\]
and show that there is a regular zero corresponding to the heteroclinic orbit described in Theorem \ref{thm:main_1}.

\begin{proposition}
	\label{prop:heteroclinic_R1}
	There exist an $\eps_{10} > 0$, a $\sigma_0 > 0$ and a locally unique, continuous function $\bar c : [0,\eps_{10}) \times [0,\sigma_0) \to \R$ such that
	\[
	\mathcal D(\bar c(\eps_1, \sigma), \eps_1, \sigma) = 0
	\]
	for all $(\eps_1, \sigma) \in [0,\eps_{10}) \times [0,\sigma_0)$, with
	\[
	\bar c(0,0) = \frac{1}{\sqrt{2}} .
	\]
\end{proposition}

\begin{proof}
	Substituting the expressions for $u^{u,R}(c, \eps_1, \sigma)$ and $u^{s,R}(c, \eps_1, \sigma)$ derived just prior to the statement of the proposition shows that
	\[
	\mathcal D \left(\frac{1}{\sqrt{2}}, 0, 0 \right) = 0 , \qquad 
	\frac{\partial \mathcal D}{\partial c} \left( \frac{1}{\sqrt{2}}, 0, 0 \right) = 2 \neq 0 .
	\]
	The result then follows from the implicit function theorem. Note that $\bar c$ is only $C^0$ (as opposed to $C^1$) because $\mathcal D$ is only $C^0$ in $\sigma$.
\end{proof}

\begin{remark}
	The derivation preceding the statement of Proposition \ref{prop:heteroclinic_R1} justifies that claim in Remark \ref{rem:smoothness} that $\bar c(\eps_1, \sigma)$ is $C^k$-smooth in $\eps_1$.
\end{remark}

We now complete the proof of Theorem \ref{thm:main_1}.

\begin{proof}[Proof of Theorem \ref{thm:main_1}]
	The existence of a strong heteroclinic, i.e.~a heteroclinic connection in $W^{uuu}(\mathcal Q_1) \cap W^s(\mathcal Q_2)$ when $c = \bar c(\eps_1, \sigma)$, follows directly from Proposition \ref{prop:heteroclinic_R1} after restricting to $\sigma \in (0,\sigma_0)$ and blowing down. The fact that $\Gamma_{\eps_1, \sigma} \to \Gamma_{0,0}$ in Hausdorff distance as $(\eps_1, \sigma) \to (0,0)$ follows from Lemma \ref{lem:unstable_manifold_cv_zone}, Lemma \ref{lem:stable_manifold_rd_zone} and Proposition \ref{prop:pi_1_R1}. The fact that there are no strong heteroclinic connections when $c \neq \bar c(\eps_1, \sigma)$ follows from the fact that (i) no additional strong connections are possible within $\mathcal M_\eps(\sigma)$ (the 1-dimensional strong unstable manifold $W^{uuu}(\mathcal Q_1) \subset \mathcal M_\eps(\sigma)$ is unique), and (ii) no additional connections outside of $\overline{\mathcal M}_{\eps_1}(\sigma)$ are possible (since this manifold is normally repelling).
\end{proof}

\subsection{Region $\mathcal R_3$}
\label{sub:proof_R3}

We now turn to the geometry and dynamics in $\mathcal R_3$. Our analysis in the convective-diffusive zone (Section \ref{sec:CV_zone}) showed that the limiting component of the candidate heteroclinic orbit of interest is given by the orbit segment $\Gamma^L$, which connects $\mathcal Q_1$ to a point $q : (1,c,1) \in \Sigma$. In order to connect this to an orbit segment (or union of orbit segments) in the reactive-diffusive zone, we shall work in chart $\mathcal P_3$, in which case system \eqref{eq:main} becomes
\begin{equation}
	\label{eq:main_P_eps}
	\begin{split}
		\theta' &= \eps \eta , \\
		\eta' &= - \frac{1}{2} \theta \psi \sigma_3^{-2} \e^{- (1 - \theta) / (\eps \sigma_3)}  + c \eps \eta , \\
		\psi' &= - c - \eta + c ( \theta + \psi ) .
	\end{split}
\end{equation}
Since we are working in $\mathcal R_3$, we assume that $0 < \eps, \sigma_3 \ll 1$. System \eqref{eq:main_P_eps} is degenerate along $\Sigma$ when $\eps \sigma_3 = 0$, i.e.~when either $\eps = 0$ or $\sigma_3 = 0$. We resolve the degeneracy when $\eps = 0$ first, by considering the extended system
\[
\begin{split}
	\theta' &= \eps \eta , \\
	\eta' &= - \frac{1}{2} \theta \psi \sigma_3^{-2} \e^{- (1 - \theta) / (\eps \sigma_3)}  + c \eps \eta , \\
	\psi' &= - c - \eta + c ( \theta + \psi ) , \\
	\eps' &= 0,
\end{split}
\]
and applying the blow-up transformation
\begin{equation}
	\label{eq:blow-up_2}
	r \geq 0 , \ (\bar \theta, \bar \eps) \in \mathbb S^1 \mapsto 
	\begin{cases}
		\theta = 1 + r \bar \theta, \\
		\eps = r \bar \eps ,
	\end{cases}
\end{equation}
which blows $\Sigma^{(1)} := \Sigma \times \{0\}$ up to a cylinder. We will work in coordinate charts $\mathcal K_1: \bar \theta = - 1$ and $\mathcal K_2 : \bar \eps = 1$, denoting the local coordinates by
\[
\mathcal K_1 : (\theta, \eta, \psi, \eps ) = (1 - r_1, \eta, \psi, r_1 \eps_1) , \qquad 
\mathcal K_2 : (\theta, \eta, \psi, \eps ) = (1 + \sigma \theta_2, \eta, \psi, \eps) .
\]
Note that we have permitted an abuse of notation by (i) reusing $r$ as the radial variable for yet another blow-up, and (ii) using $\eps_1$ to denote a dynamic variable in $\mathcal K_1$ (it should not be confused with the small parameter $\eps_1$ appearing in the $\mathcal R_1$ analysis). The change of coordinates map is given by
\[
\theta_2 = - \eps_1^{-1} , \qquad
r_2 = r_1 \eps_1 ,
\]
which is defined for $\eps_1 > 0$.

\begin{figure}[t!]
	\centering
	\includegraphics[scale=0.4]{zfk_R1}
	\qquad \qquad
	\includegraphics[scale=0.4]{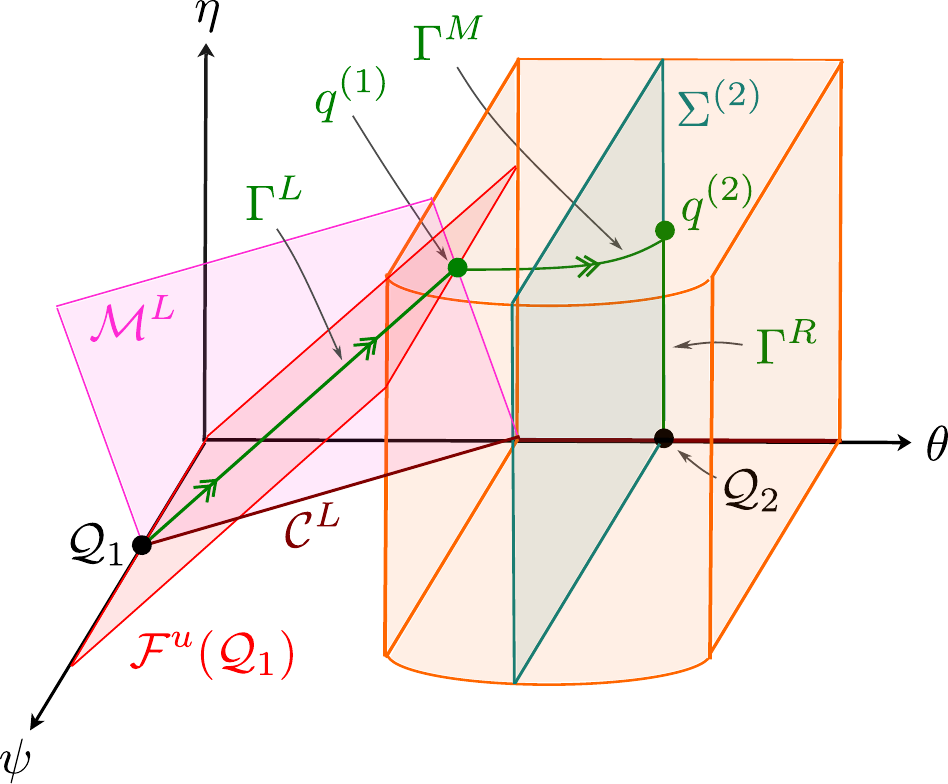}
	\caption{Geometry and dynamics before (left) and after (right) blowing up $\Sigma^{(1)} = \Sigma \times \{0\}$ via \eqref{eq:blow-up_2}. The left figure is the same as Figure \ref{fig:cv_zone}. The right figure shows the blow-up manifold that replaces $\Sigma^{(1)}$ in shaded orange and, as with earlier figures, the dynamics in $\{ \bar \eps = 0 \}$ ($r = 0$) is sketched on the outside (inside) of the blow-up manifold. A new orbit segment $\Gamma^M$ is identified in the text, and shown to connect the endpoint of $\Gamma^L$, denoted here by $q^{(1)}$, to a point $q^{(2)}$ which lies within the intersection of $\psi = 0$ and a second degenerate set $\Sigma^{(2)}$ which is shown in shaded blue. The final orbit segment $\Gamma^R$ is shown in green, but it is yet to be resolved.}
	\label{fig:zfk_blow-up_R3_1}
\end{figure}

The equations in chart $\mathcal K_2$ are given by
\begin{equation}
	\label{eq:K2_eqns_R3}
	\begin{split}
		\theta_2' &= \eta , \\
		\eta' &= - \frac{1}{2} \psi (1 + \eps \theta_2) \sigma_3^{-2} \e^{\theta_2 / \sigma_3} + c \eps \eta , \\
		\psi' &= - \eta + c \psi + c \eps \theta_2 .
	\end{split}
\end{equation}
In this case we identify an additional scaling separation between $\theta_2 = \mathcal O(1)$ negative and $\theta_2 = \mathcal O(\sigma_3)$. In particular, the vector field induced by \eqref{eq:K2_eqns_R3} is not defined along
\[
\Sigma^{(2)} := \left\{ (0, \eta, \psi) : \eta \in \R, \psi \in [0,1] \right\}
\]
when $\sigma_3 = 0$. Taking $(\eps,\sigma_3) \to (0,0)$ on $\{ \theta_2 < 0 \}$ leads to
\begin{equation}
	\label{eq:K2_layer_prob_R3}
	\begin{split}
		\theta_2' &= \eta , \\
		\eta' &= 0, \\
		\psi' &= - \eta + c \psi .
	\end{split}
\end{equation}
Let us use this system to construct an orbit segment $\Gamma^M$ which `extends' $\Gamma^L$. Since $\eta' = 0$ and we are interested in solutions that satisfy $\eta \to c$ as $\theta_2 \to -\infty$, we can set $\eta = c$ and consider the following equation for the orbits within this level set:
\[
\frac{\dd \psi}{\dd \theta_2} = \psi - 1.
\]
Solving this with an integrating factor and requiring that $\psi \to 0$ as $\theta_2 \to 0^-$ leads to the unique solution
\[
\psi(\theta_2) = 1 - \e^{\theta_2} , \qquad \theta_2 \in (-\infty, 0).
\]
We have therefore identified an orbit segment
\begin{equation}
	\label{eq:Gamma^M}
	\Gamma^M := \{(\theta_2, c, 1 - \e^{\theta_2}) : \theta_2 \in (-\infty, 0) \} ,
\end{equation}
which (i) connects to $\Gamma^L$ as $\theta_2 \to -\infty$, and (ii) connects to $q^{(2)} : (0,c,0) \in \Sigma^{(2)}$ as $\theta_2 \to 0^-$; see Figure \ref{fig:zfk_blow-up_R3_1} for a sketch.

\begin{remark}
	System \eqref{eq:K2_eqns_R3} is slow-fast in the sense that it has a 1-dimensional critical manifold along the $\theta_2$-axis when $\eps = \sigma_3 = 0$, which is not normally hyperbolic (the non-trivial eigenvalues of the associated linearisation are $c > 0$ and $0$). The slow-fast structure in this regime does not play an important role in the travelling wave construction, however, so we do not consider it further.
\end{remark}

In order to resolve the degeneracy at $q^{(2)} \in \Sigma^{(2)}$, we consider the extended system
\[
\begin{split}
	\theta_2' &= \eta , \\
	\eta' &= \eps c \eta - \frac{1}{2} \psi (1 + \eps \theta_2) \sigma_3^{-2} \e^{\theta_2 / \sigma_3} , \\
	\psi' &= - \eta + c \psi + c \eps \theta_2 , \\
	\sigma_3' &= 0,
\end{split}
\]
drop the subscripts to simplify the notation (except for those on $\sigma_3$ and $\eps$), and apply the blow-up transformation
\begin{equation}
	\label{eq:blow-up_3}
	\rho \geq 0 , \ (\bar \theta, \bar \psi, \bar \sigma_3 ) \in \mathbb S^2 \ \mapsto \ 
	\begin{cases}
		\theta = \rho \bar \theta , \\
		\psi = \rho \bar \psi , \\
		\sigma_3 = \rho \bar \sigma_3 ,
	\end{cases}
\end{equation}
which blows the degenerate line $\mathcal L := \{ (0, \eta, 0, 0) : \eta \in \R \} \subset \Sigma^{(2)} \times \{0\}$ up to a `cylinder of spheres' that is naturally identified with $\mathbb S^2 \times \R$; this is similar to the blow-up \eqref{eq:blow-up_zfk} that we applied in the analysis in $\mathcal R_4$. We will work in local coordinate charts $\mathfrak K_1: \bar \theta = - 1$ and $\mathfrak K_2: \bar \sigma_3 = 1$, with local coordinates denoted by
\[
\mathfrak K_1 : (\theta_2, \eta, \psi, \sigma_3) = (- \rho_1, \eta, \rho_1 \psi_1, \rho_1 \sigma_{31}) , \qquad
\mathfrak K_2 : (\theta_2, \eta, \psi, \sigma_3) = (\rho_2 \theta_2, \eta, \rho_2 \psi_2, \sigma_3) .
\]
The change of coordinates map is
\begin{equation}
	\label{eq:kappa_mathfrak}
	\theta_2 = - \sigma_{31}^{-1} , \qquad
	\psi_2 = \sigma_{31}^{-1} \psi_1, \qquad 
	\sigma_3 = \rho_1 \sigma_{31},
\end{equation}
which is defined for $\sigma_{31} > 0$.

The equations in chart $\mathfrak K_2$ are given by
\begin{equation}
	\label{eq:K2_eqns_R3_1}
	\begin{split}
		\theta_2' &= \eta, \\
		\eta' &= - \frac{1}{2} \psi_2 \e^{\theta_2} + \sigma_3 \eps c \eta , \\
		\psi_2' &= - \eta + \sigma_3 c (\psi_2 + c \eps \theta_2) ,
	\end{split}
\end{equation}
after applying a rescaling of the independent variable which amounts to a formal multiplication of the right-hand side by $\sigma_3$. Taking $\sigma_3 \to 0$ yields the limiting system
\[
\begin{split}
	\theta_2' &= \eta, \\
	\eta' &= - \frac{1}{2} \psi_2 \e^{\theta_2} , \\
	\psi_2' &= - \eta,
\end{split}
\]
which has 1-dimensional critical manifold $\mathcal C^R := \{ (\theta_2, 0, 0) : \theta_2 \in \R \}$. This shows that system \eqref{eq:K2_eqns_R3_1} is slow-fast in non-standard form. The slow-fast structure is expected to be helpful for studying perturbations, however, the key observation for now is that the quantity $\theta_2 + \psi_2$ is conserved when $\sigma_3 = 0$. The level set containing $Q_2 : (0, 0, 0)$ is given by $\mathcal H := \{ (\theta_2, \eta, - \theta_2) : \theta_2 \in \R \}$, and the 2-dimensional system within this set (obtained by setting $\psi_2 = - \theta_2$) is given by
\[
\begin{split}
	\theta_2' &= \eta, \\
	\eta' &= \frac{1}{2} \theta_2 \e^{\theta_2} .
\end{split}
\]
This is precisely the leading order system which appears within the reaction-diffusion zone in the special case corresponding to equal diffusivity, i.e.~to Lewis number $\textup{Le} = 1$; see e.g.~\cite{Clavin2016,Jelbart2025b} (Ch.~8.3 in the former). In particular, it is Hamiltonian with trajectories contained within constant level sets of the Hamiltonian function
\[
H(\theta_2, \eta) = \frac{\eta^2}{2} + \frac{(1 - \theta_2)}{2} \e^{\theta_2} .
\]
The level set containing $Q_2 : (0, 0)$ is given by $H(\theta_2, \eta) = 1/2$. When $\sigma_3 = 0$, the stable manifold $W^s(Q_2)$ (i.e.~the 1-dimensional stable fiber associated with $\mathcal Q_2 \in \mathcal C^R$) lies within this set. It follows that the orbit segment corresponding to the positive branch of $W^s(\mathcal Q_1)$ is given by
\begin{equation}
	\label{eq:Gamma^R}
	\Gamma^R := \left\{ (\theta_2, \eta^s_0(\theta_2), -\theta_2) : \theta_2 \in (-\infty, 0] \right\} ,
\end{equation}
where
\begin{equation}
	\label{eq:eta_0}
	\eta^s_0(\theta_2) := \sqrt{1 - \e^{\theta_2} (1 - \theta_2)} .
\end{equation}

\begin{figure}[t!]
	\centering
	\includegraphics[scale=0.4]{R3_blow-up_zfk_1_2}
	\qquad \qquad
	\includegraphics[scale=0.4]{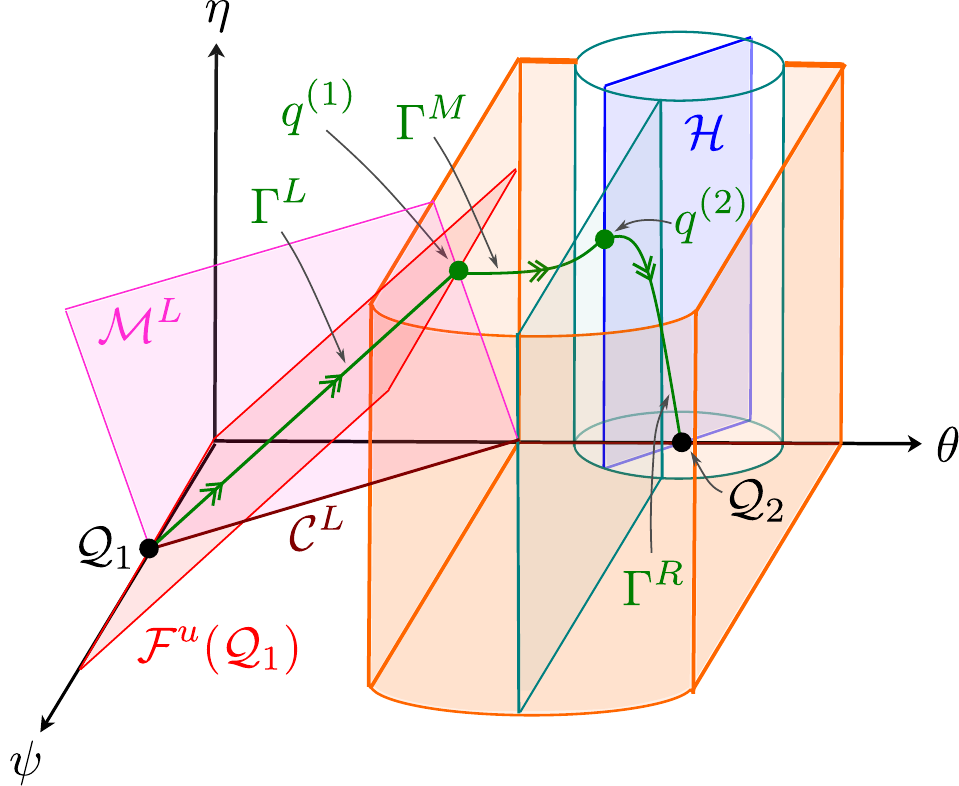}
	\caption{Geometry and dynamics before (left) and after (right) the successive blow-up \eqref{eq:blow-up_3}. The left figure is the same as the right figure in Figure \ref{fig:zfk_blow-up_R3_1}. The line $\mathcal L$ obtained by intersecting $\Sigma^{(2)}$ with $\psi = 0$ is blown-up to a cylinder of spheres; this is sketched as a cylinder (similarly to Figure \ref{fig:zfk_blow-up}), which appears in light blue. We sketch the limiting dynamics for $\rho = 0$ inside the cylinder. The level set $\mathcal H$ containing $\mathcal Q_2$ is shown in shaded blue, and the (now resolved) orbit segment $\Gamma^R$ is contained in $\mathcal H$. A singular heteroclinic connection $\Gamma^L \cup \Gamma^M \cup \Gamma^R$ is obtained when $c = 1$.}
	\label{fig:zfk_blow-up_R3_2}
\end{figure}

We now have explicit expressions for all three of the orbit segments $\Gamma^L$, $\Gamma^M$ and $\Gamma^R$ that are needed to define the candidate heteroclinic orbit
\[
\Gamma := \Gamma^L \cup \Gamma^M \cup \Gamma^R ,
\]
see equations \eqref{eq:Gamma^L}, \eqref{eq:Gamma^M} and \eqref{eq:Gamma^R}. The orbit segments $\Gamma^L \cup \Gamma^M$ forms a connected component for all $c > 0$. A connection to $\Gamma^R$, however, occurs if and only if
\[
c = \lim_{\theta_2 \to -\infty} \eta_0^s(\theta_2) = 1 .
\]
The singular heteroclinic orbit $\Gamma$ corresponding to this particular $c$-value is sketched in Figure \ref{fig:zfk_blow-up_R3_2}.

\subsubsection{Proof of Theorem \ref{thm:main_3}}

In order to prove Theorem \ref{thm:main_3}, we need to show that $\Gamma$ persists as a strong heteroclinic between $\mathcal Q_1$ and $\mathcal Q_2$. Lemma \ref{lem:unstable_manifold_cv_zone} characterises the set $W^{uu}(\mathcal Q_1)$ in the convective-diffusive zone up to its intersection with a section
\begin{equation}
	\label{eq:Delta^1L}
	\Delta^{(1),L} := \{ (1 - \rho, \eta, \psi) : |\eta - c (1 - \rho)| \leq \kappa , \psi \in [1 - \gamma, 1] \} ,
\end{equation}
for small but fixed constants $\rho, \kappa, \gamma > 0$. Specifically, for each $(\eps, \sigma) \in [0,\eps_0) \times [0, \sigma_0)$ with sufficiently small $\eps_0, \sigma_0 > 0$ we have
\[
W^{uu}(\mathcal Q_1) \cap \Delta^{(1),L} = \left\{ (1 - \rho, \eta^{u,L,(1)}(1 - \rho, \eps, \sigma), \psi) : \psi \in [1-\gamma,1] \right\} , 
\]
where $\eta^{u,L,(1)} : [0,1-\rho] \times [0,\eps_0) \times [0,\sigma_0) \to \R$ is a $C^k$-smooth function which satisfies $\eta^{u,(1),L}(\theta, \eps, \sigma) = c \theta + \mathcal O(\sigma^k)$ as $\sigma \to 0$. Our approach in the following is (i) extend the stable manifold $W^s(\mathcal Q_2)$ under the backwards flow up to $\Delta^{(1),L}$, and (ii) study the distance between $W^{uu}(\mathcal Q_1) \cap \Delta^{(1),L}$ and $W^s(\mathcal Q_2) \cap \Delta^{(1),L}$ in order to identify an intersection $W^{uu}(\mathcal Q_1) \cap W^s(\mathcal Q_2)$ corresponding to a strong heteroclinic connection when $c = \bar c(\eps, \sigma_3)$.

We start with the following result, which describes $W^s(\mathcal Q_2)$ on compact domains in $\mathfrak K_2$; we are working with system \eqref{eq:K2_eqns_R3_1}.

\begin{lemma}
	\label{lem:stable_manifold_rd_zone_3}
	Fix $c > 0$, a $\delta > 0$ and any $k \in \mathbb N_{\geq 1}$. There exists $\eps_0, \sigma_{30} > 0$ such that for all $(\eps, \sigma_3) \in [0,\eps_0) \times [0, \sigma_{30})$, the intersection of the stable manifold $W^s(Q_2)$ with $\{ \theta_2 \in [-\delta^{-1}, 0] \}$ is given by
	\[
	W^s(Q_2)|_{\theta_2 \in [-\delta^{-1}, 0]} = \left\{ (\theta_2, \eta^s(\theta_2, \eps, \sigma_3), \psi_2^s(\theta_2, \eps, \sigma_3)) : \theta_2 \in [-\delta^{-1}, 0] \right\} .
	\]
	The functions $\eta^s$ and $\psi_2^s$ are $C^k$-smooth in their arguments and satisfy
	\[
	\eta^s(\theta_2, \eps, \sigma_3) = \eta^s_0(\theta_2) + \mathcal O(\sigma_3) , \qquad
	\psi_2^s(\theta_2, \eps, \sigma_3) = - \theta_2 + \mathcal O(\sigma_3) , 
	\]
	as $\sigma_3 \to 0$, uniformly in $\eps \in [0,\eps_0)$. Here $\eta_0(\theta_2)$ is given by \eqref{eq:eta_0}.
\end{lemma}

\begin{proof}
	The proof is similar to the proof of Lemma \ref{lem:stable_manifold_rd_zone}, which is the corresponding statement when $\eps > 0$ is fixed, so the details are omitted for brevity.
\end{proof}

Lemma \ref{lem:stable_manifold_rd_zone_3} shows that $W^s(\mathcal Q_2)$ intersects a section with $\theta_2 = - \delta^{-1}$ with coordinates $\eta^{s,R,(2)}(\eps, \sigma_3) := \eta^s(-\delta^{-1}, \eps, \sigma_3)$ and $\psi_2^{s,R,(2)}(\eps, \sigma_3) := \psi_2^s(-\delta^{-1}, \eps, \sigma_3)$, where
\[
\eta^{s,R,(2)}(\eps, \sigma_3) = \sqrt{1 - \e^{-\delta^{-1}} \left( 1 + \delta^{-1} \right)}  + \mathcal O(\sigma_3), \qquad 
\psi_2^{s,R,(2)}(\eps, \sigma_3) = \delta^{-1} + \mathcal O(\sigma_3) ,
\]
as $\sigma_3 \to 0$. In order to extend $W^s(\mathcal Q_2)$ further, we move to chart $\mathfrak K_1$ coordinates. After an orientation reversing desingularisation which amounts to a formal division of the right-hand side by $- \rho_1 \eta$ (we focus on the dynamics near $\eta = c > 0$), the equations in $\mathfrak K_1$ take the form
\begin{equation}
	\label{eq:mathfrak_k1_eqns}
	\begin{split}
		\rho_1' &= \rho_1 , \\
		\eta' &= \frac{1}{2} (1 - \eps \rho_1) \psi_1 \eta^{-1} \sigma_{31}^{-2} \e^{-1 / \sigma_{31}} - \eps c \rho_1 , \\
		\psi_1' &= - \psi_1 + 1 - c \rho_1 \eta^{-1} ( \psi_1 - \eps ) , \\
		\sigma_{31}' &= - \sigma_{31} .
	\end{split}
\end{equation} 
We are interested in the local passage through a neighbourhood of the point $q^{(2)} : (0, c, 1, 0) \in L^{(2)}$, where
\[
L^{(2)} := \left\{ (0, \eta, 1, 0) : \eta \in \R \right\} 
\]
is a line of resonant saddle equilibria. This is very similar to the local passage past the line $L$ defined in \eqref{eq:L_zfk} in the ZFK strip analysis in Section \ref{sec:ZFK_proof}, so we follow the same line of reasoning and omit a lot of details.

In order to describe the passage past $L^{(2)}$ we introduce the sections
\begin{equation}
	\label{eq:sections}
	\begin{split}
		\Delta^{L,(2)} &:= \left\{ (\rho, \eta, \psi_1, \sigma_{31}) : | \eta - \eta^{s,(2),R}(0,0) | \leq \kappa, | \psi_1 - 1 | \leq \gamma, \sigma_{31} \in [0, \delta] \right\} , \\
		\Delta^{R,(2)} &:= \left\{ (\rho_1, \eta, \psi_1, \delta) : \rho_1 \in [0, \varrho], | \eta - \eta^{s,R,(2)}(0,0) | \leq \kappa \rho_1 \ln 	\rho_1, |\psi_1 - 1| \leq \gamma \rho_1 \ln \rho_1 \right\} ,
	\end{split}
\end{equation}
for arbitrarily small but fixed constants $\varrho, \kappa, \gamma, \delta > 0$, and consider the map $\pi^{(2)} : \Delta^{R,(2)} \to \Delta^{L,(2)}$ induced by the flow of system \eqref{eq:mathfrak_k1_eqns}. Note restrict attention to initial conditions which satisfy $u = c + \mathcal O(\sigma_3 \ln \sigma_3)$ and $v = \mathcal O(\sigma_3 \ln \sigma_3)$ as $\sigma \to 0$ (since $\rho_1 = \sigma_3 \delta^{-1}$ in $\Delta^{R,(2)}$). This restriction is made to facilitate sufficient control over the $\psi'$ equation, and will be sufficient for our purposes.

\begin{proposition}
	\label{prop:k1_R3}
	For sufficiently small but fixed $\varrho, \kappa, \gamma, \delta > 0$ and any fixed $c, \eps > 0$, the transition map $\pi^{(2)} : \Delta^{(2),R} \to \Delta^{(2),L}$ is well-defined, $C^0$-continuous and satisfies
	\begin{equation}
		\label{eq:pi_R3}
		\pi^{(2)} : \left( \rho_1, \eta, \psi, \delta \right) \mapsto 
		\left( \varrho, \phi_\eta^{(2)}(\rho_1, \eta, \psi, c, \eps), \phi_\psi^{(2)}(\rho_1, \eta, \psi, c, \eps) , \delta \varrho^{-1} \rho_1 \right) ,
	\end{equation}
	where
	\[
	\begin{split}
		\phi_\eta^{(2)}(\rho_1, \eta, \psi, c, \eps) &= \sqrt{ \eta^2 + \left( 1 + \delta^{-1} \right) \e^{-1/\delta} } - c \varrho \eps + \mathcal O(\rho_1 \ln(\rho_1)) , \\
		\phi_\psi^{(2)}(\rho_1, \eta, \psi, c, \eps) &= \rho_1^{-1} \left( 1 - (1 - \eps \rho_1)^{1/\eps} \right) + \mathcal O(\rho_1 \ln(\rho_1)) 
		= 1 + \mathcal O(\rho_1 \ln(\rho_1)) , \\
	\end{split}
	\]
	as $\rho_1 \to 0$. The intersection $W^s(\mathcal Q_2) \cap \Delta^{L,(2)}$ has coordinates $\eta = \eta^{s,L,(2)}(\rho_1, c, \eps)$ and $\psi = \psi^{s,L,(2)}(\rho_1, c, \eps)$, where
	\begin{equation}
		\label{eq:W^s_L2}
		\begin{split}
			\eta^{s,L,(2)}(\rho_1, c, \eps) &= 1 - c \rho \eps + \mathcal O(\rho_1 \ln \rho_1) , \\
			\psi^{s,L,(2)}(\rho_1, c, \eps) &= \rho_1^{-1} \left( 1 - (1 - \eps \rho_1)^{1/\eps} \right) + \mathcal O(\rho_1 \ln \rho_1) ,
		\end{split}
	\end{equation}
	as $\rho_1 \to 0$.
\end{proposition}

\begin{proof}
	This is similar to the proof of Proposition \ref{prop:K1_zfk}, which is the corresponding result in the ZFK strip when $\eps > 0$ is fixed, so we simply provide an overview and omit many details. The first step is to obtain a local normal form. Following analogous arguments, we introduce the nonlinear transformation defined by
	\begin{equation}
		\label{eq:u_transformation_R3}
		\eta = - c \eps \rho_1 + f(u, v, \sigma_{31}), \qquad 
		\psi_1 = v + g(\rho_1, \eps) ,
	\end{equation}
	where
	\[
	f(u,v,\sigma_{31}) = \sqrt{u^2 - \left( 1 + (v + 1) \sigma_{31}^{-1} \right) \e^{- 1 / \sigma_{31}} } , \qquad
	g(\rho_1, \eps) = \rho_1^{-1} \left( 1 - (1 - \eps \rho_1)^{1/\eps} \right) .
	\]
	We note that $g(\rho_1, \eps) = 1 + \mathcal O(\rho_1)$ as $\rho_1 \to 0$, for all $\eps \geq 0$ (it has a smooth extension to $\eps = 0$). Applying \eqref{eq:u_transformation_R3} to system \eqref{eq:mathfrak_k1_eqns} leads to the following local normal form:
	\begin{equation}
		\label{eq:mathcal_K3_eqns_zfk_transformed}
		\begin{split}
			\rho_1' &= \rho_1, \\
			u' &= \rho_1 F_1(\rho_1, u, v, \sigma_{31}, \eps) , \\
			v' &= - v + \rho_1 G_1(\rho_1, u, v, \sigma_{31}, \eps) , \\
			\sigma_{31}' &= - \sigma_{31} ,
		\end{split}
	\end{equation}
	where $F$ is smooth and flat with respect to $\sigma_{31} \to 0$, and $G$ is smooth and satisfies $G(\rho_1, c, 0, 0, \eps) \equiv 0$. In these coordinates, the transition map can be shown using arguments that are similar to those in the proof of Proposition \ref{prop:K1_zfk} to be well-defined and $C^0$ with asymptotics
	\begin{equation}
		\label{eq:transformed_pi}
		(\rho_1, u, v, \delta) \mapsto (\rho, u + \mathcal O(\rho_1 \ln \rho_1), \mathcal O(\rho_1 \ln \rho_1), \delta \rho^{-1} \rho_1) 
	\end{equation}
	as $\rho_1 \to 0$. We note that this is where the restriction on the initial conditions comes in: using the definition of $\Delta^{R,(2)}$ in \eqref{eq:sections} one can show that $u = c + \mathcal O(\sigma_3 \ln \sigma_3)$. Using this together with $v(0) = \mathcal O(\sigma_3 \ln \sigma_3)$ and $G_1(\rho_1, c, 0, 0, \eps) \equiv 0$ allows one to obtain the expression in \eqref{eq:transformed_pi} using arguments that are similar to those which are presented in detail in the proof of Proposition \ref{prop:K1_zfk}. Transforming back to $(\rho_1, \eta, \psi, \sigma_{31})$-coordinates yields the form given in \eqref{eq:pi_R3}.
	
	Finally, the formulae for $\eta^{s,L,(2)}$ and $\psi^{s,L,(2)}$ in \eqref{eq:W^s_L2} are obtained directly after plugging the asymptotic estimates
	\[
	\eta = \sqrt{1 - (1 + \delta^{-1}) \e^{-1/\delta}} + \mathcal O(\rho_1) , \qquad
	\psi_1 = 1 + \mathcal O(\rho_1) ,
	\]
	for the initial coordinates in $W^s(\mathcal Q_1) \cap \Delta^{R,(2)}$ into \eqref{eq:pi_R3} (these are obtained using Lemma \ref{lem:stable_manifold_rd_zone_3} and the change of coordinates map \eqref{eq:kappa_mathfrak}).
\end{proof}

Proposition \ref{prop:k1_R3} extends $W^s(\mathcal Q_2)$ up to $\Delta^{L,(2)}$. We now blow down, view $\Delta^{L,(2)}$ as an entry section in chart $\mathcal K_2$, and consider the (parameterised) transition map induced by the backwards flow of system \eqref{eq:K2_eqns_R3} up to
\[
\Delta^{R,(1)} := \left\{ (- \delta^{-1}, \eta, \psi) : |\eta - c| \leq \kappa, \psi \in [1 - \gamma, 1] \right\} .
\]
The regular orbit segment $\Gamma^M$ defined in \eqref{eq:Gamma^M} intersects the `interiors' of both $\Delta^{L,(2)}$ and $\Delta^{R,(1)}$ on the parameter sets of interest, so this map is a diffeomorphism. In particular, $W^s(\mathcal Q_2) \cap \Delta^{L,(2)}$ is mapped to an intersection $W^s(\mathcal Q_2) \cap \Delta^{R,(1)}$ with coordinates $\eta = \eta^{s,L,(1)}(c, \eps, \sigma_3)$ and $\psi = \psi^{s,L,(1)}(c, \eps, \sigma_3)$ which satisfy
\[
\eta^{s,R,(1)}(c, \eps, \sigma_3) = 1 + \mathcal O(\eps, \sigma_3 \ln \sigma_3) , \qquad 
\psi^{s,R,(1)}(c, \eps, \sigma_3) = 1 - \e^{-1/\delta} + \mathcal O(\eps, \sigma_3 \ln \sigma_3) .
\]
Finally we view $\Delta^{R,(1)}$ as an entry section in $\mathcal K_1$ can consider the transition map $\pi^{(1)} : \Delta^{R,(1)} \to \Delta^{L,(1)}$ induced by the flow of the system obtained after an orientation reversing transformation of the independent variable which amounts to division by $- \eta < 0$ in chart $\mathcal K_1$, namely
\begin{equation}
	\label{eq:k1_eqns}
	\begin{split}
		r_1' &= r_1 \eps_1 , \\
		\eta' &= \frac{1}{2} \psi (1 - r_1) \eta^{-1} \sigma_3^{-2} \e^{-1 / \eps_1 \sigma_3} - c r_1 \eps_1 , \\
		\psi' &= 1 - c ( \psi - r_1 ) \eta^{-1} , \\
		\eps_1' &= - \eps_1^2 .
	\end{split}
\end{equation}
We are interested in the local passage past $q^{(1)} : (0, c, 1, 0) \in L^{(1)}$, where
\[
L^{(1)} := \left\{ (0, \eta, c^{-1} \eta, 0) : \eta \in \R \right\}
\]
is a line of partially hyperbolic equilibria (the eigenvalues are $0, 0, -c\eta^{-1}<0$ and $0$) that coincides with the extension of the critical manifold $\mathcal M^L$ from the convective-diffusive zone up to the blow-up surface. We define the entry and exit sections associated with $\pi^{(1)} : \Delta^{R,(1)} \to \Delta^{L,(1)}$ via
\[
\begin{split}
	\Delta^{L,(1)} &:= \left\{ (\rho, \eta, \psi, \eps_1) : | \eta - c(1 - \rho) | \leq \kappa , \psi \in [1-\gamma, 1], \eps_1 \in [0, \delta] \right\} , \\
	\Delta^{R,(1)} &:= \left\{ (r_1, \eta, \psi, \delta) : r_1 \in [0, \rho], | \eta - c | \leq \kappa , \psi \in [ 1 - \e^{-1/\delta} - \gamma, 1] \right\} ,
\end{split}
\]
where $\rho, \kappa, \gamma, \delta > 0$ are small but fixed constants. Note in particular that the definitions for $\Delta^{L,(1)}$ given here and in \eqref{eq:Delta^1L} coincide. The passage past $q^{(1)} \in L^{(1)}$ is described by the following result.

\begin{proposition}
	\label{prop:K1_R3}
	For any $c > 0$ and sufficiently small but fixed $\rho, \kappa, \gamma, \delta > 0$, there exists a $\sigma_{30} > 0$ such that for all $\sigma_3 \in (0, \sigma_{30})$, the transition map $\pi^{(1)} : \Delta^{(1),R} \to \Delta^{(1),L}$ is well-defined, $C^k$-smooth and given by
	\begin{equation}
		\label{eq:pi^1_R3}
		\pi^{(1)} : \left( r_1, \eta, \psi, \delta \right) \mapsto 
		\left( \rho, \phi_\eta^{(1)}(r_1, \eta, \psi, \eps_1, c, \sigma_3), \phi_\psi^{(1)}(r_1, \eta, \psi, \eps_1, c, \sigma_3) , \delta \rho^{-1} r_1 \right) ,
	\end{equation}
	where
	\[
	\begin{split}
		\phi_\eta^{(1)}(r_1, \eta, \psi, \eps_1, c, \sigma_3) &= \eta + c( r_1 - \rho) + \mathcal O(\sigma_3^{-1} \e^{-1/\delta \sigma_3}) , \\
		\phi_\psi^{(1)}(r_1, \eta, \psi, \eps_1, c, \sigma_3) &= c^{-1} \eta + r_1 + \mathcal O(r_1, \sigma_3^{-1} \e^{-1/\delta \sigma_3}) , \\
	\end{split}
	\]
	After blowing down, the intersection $W^s(\mathcal Q_2) \cap \Delta^{L,(1)}$ occurs for
	\begin{equation}
		\label{eq:W^s_L1}
		\begin{split}
			\eta &= \eta^{s,L,(1)}(c, \eps, \sigma_3) = 1 - c \rho + \mathcal O(\eps, \sigma_3 \ln \sigma_3) \\
			\psi &= \psi^{s,L,(1)}(c, \eps, \sigma_3) = c^{-1} + \mathcal O(\eps, \sigma_3 \ln \sigma_3) .
		\end{split}
	\end{equation}
\end{proposition}

\begin{proof}
	We consider solutions $(r_1, \eta, \psi, \eps_1)(\zeta_1)$ to system \eqref{eq:k1_eqns} with $(r_1, \eta, \psi, \eps_1)(0) \in \Delta^{R,(1)}$. Solving the (decoupled) $(\eps_1, r_1)$-system directly leads to the $\eps_1$-component in the right-hand side of \eqref{eq:pi^1_R3} and the following formula for the transition time:
	\[
	Z = \delta^{-1} r_1(0)^{-1} \left( \rho - r_1(0) \right) .
	\]
	It remains to estimate $\eta(Z)$ and $\psi(Z)$. The key observation is that system \eqref{eq:k1_eqns} has an attracting, 3-dimensional local center manifold $W^c_{loc}(\sigma_3)$ for each $\sigma_3 > 0$, which extends the slow manifold $\mathcal M_\eps(\sigma)$ from the convective-diffusive zone that is described by Lemma \ref{lem:M_cv_zone}. In particular, $W^c_{loc}(\sigma_3)$ has base along $r_1 = \eps_1 = 0$, $\psi = c^{-1} \eta$, and can be written as a graph of the form
	\[
	W^c_{loc}(\sigma_3) : \psi = \Psi_1( r_1, \eta, \eps_1, \sigma_3) := \Psi_{1,0}(r_1, \eta) + \eps_1 \Psi_{1,rem}(r_1, \eta, \eps_1, \sigma_3) ,
	\]
	where $\Psi_{1,0}(r_1, \eta): = r_1 + c^{-1} \eta$ and the remainder function $\Psi_{1,rem}(r_1, \eta, \eps_1, \sigma_3)$ is $C^k$-smooth on the (local) domain of interest. Center manifold theory implies that initial conditions in $\Delta^{R,(1)}$ are contracted towards base points on $W^c_{loc}(\sigma_3)$ along $1$-dimensional fibers; in particular, we have that
	\begin{equation}
		\label{eq:psi(Z)}
		\psi(Z) = \Psi_1 \left(\rho, \eta(Z), \delta \rho^{-1} r_1(0), \sigma_3 \right) + \mathcal O(\e^{-c Z}) 
		= \Psi_1 \left(\rho, \eta(Z), \delta \rho^{-1} r_1(0), \sigma_3 \right) + \mathcal O(\e^{-K/r_1(0)}) 
	\end{equation}
	as $r_1(0) \to 0$, as long as $\eta(Z)$ is well-defined for all $\zeta_1 \in [0,Z]$.
	
	The relevant dynamics in $\eta$ can be determined by considering the base flow in $W_{loc}^c(\sigma_3)$, which is governed by
	\[
	\begin{split}
		r_1' &= r_1 \eps_1 , \\
		\eta' &= \frac{1}{2} \Psi_1( r_1, \eta, \eps_1, \sigma_3) (1 - r_1) \eta^{-1} \sigma_3^{-2} \e^{-1 / \eps_1 \sigma_3} - c r_1 \eps_1 , \\
		\eps_1' &= - \eps_1^2 .
	\end{split}
	\]
	This system is singular for $\eps_1 = 0$, so we perform a desingularisation which amounts to division by $\eps_1$ and consider
	\begin{equation}
		\label{eq:matching_eqns_R3}
		\begin{split}
			r_1' &= r_1 , \\
			\eta' &= \frac{1}{2} \Psi_1( r_1, \eta, \eps_1, \sigma_3) (1 - r_1) \eta^{-1} \eps_1^{-1} \sigma_3^{-2} \e^{-1 / \eps_1 \sigma_3} - c r_1 , \\
			\eps_1' &= - \eps_1 .
		\end{split}
	\end{equation}
	Finally, we let $u = \eta + c r_1$, consider
	\[
	\begin{split}
		r_1' &= - r_1 , \\
		u' &= - \frac{1}{2} \Psi_1( r_1, u - c r_1, \eps_1, \sigma_3) (1 - r_1) (u - c r_1)^{-1} \eps_1^{-1} \sigma_3^{-2} \e^{-1 / \eps_1 \sigma_3} , \\
		\eps_1' &= \eps_1 ,
	\end{split}
	\]
	and show that the $u$-component is well controlled. This is achieved by considering
	\[
	\frac{\dd u}{\dd \eps_1} = - \frac{1}{2} \Psi_1( r_1, u - c r_1, \eps_1, \sigma_3) (1 - r_1) (u - c r_1)^{-1} (\eps_1 \sigma_3)^{-2} \e^{-1 / \eps_1 \sigma_3} ,
	\]
	where $u = u(\eps_1)$ is viewed as a function of the independent variable $\eps_1$. Since $(\eps_1 \sigma_3)^{-2} \e^{-1 / \eps_1 \sigma_3} \leq \delta^{-2} \sigma_3^{-2} \e^{-1 / \delta \sigma_3}$ for sufficiently small $\delta > 0$, and $\Psi_1( r_1, u - c r_1, \eps_1, \sigma_3) (1 - r_1) (u - c r_1)^{-1}$ is bounded on the relevant domain, we obtain the following estimate after integrating and using the fact that $\int_0^\delta (\eps_1 \sigma^3)^{-2} \e^{-1/\eps_1 \sigma_3} = \sigma_3^{-1} \e^{-1/\sigma_3 \delta}$:
	\[
	u(\delta) = u(0) + \mathcal O(\sigma_3^{-1} \e^{-1 / \delta \sigma_3}) .
	\]
	Rearranging this for $\eta(\delta) = u(\delta) - c \rho$ yields the desired expression for $\eta(Z) = \phi_\eta^{(1)}(r_1,\eta,\psi,\eps_1,c,\sigma_3)$. Since this is well-defined, the expression for $\psi(Z) =  \phi_\psi^{(1)}(r_1,\eta,\psi,\eps_1,c,\sigma_3)$ follows from \eqref{eq:psi(Z)}. Evaluating $\eta(Z)$ and $\psi(Z)$ at $\Delta^{L,(1)}$ and blowing down to obtain expressions in terms of $\eps$ and $\sigma_3$ leads to the asymptotic formulae in \eqref{eq:W^s_L1}.
\end{proof}

We now complete the proof of Theorem \ref{thm:main_3}.

\begin{proof}[Proof of Theorem \ref{thm:main_3}]
We may proceed in a similar fashion to the proof of Theorem \ref{thm:main_0}. Intersections between $W^{uu}(\mathcal Q_1) \cap \Delta^{(1),L}$ and $W^s(\mathcal Q_2) \cap \Delta^{(1),L}$ correspond to zeros of the distance function
\[
\mathcal D (\psi, c, \eps, \sigma_3) := 
\begin{pmatrix}
	\eta^{u,L,(1)}(c, \eps, \sigma_3) - \eta^{s,L,(1)}(c, \eps, \sigma_3) \\
	\psi - \psi^{s,L,(1)}(c, \eps, \sigma_3)
\end{pmatrix} .
\]
It follows that $\mathcal D (\psi, c, \eps, \sigma_3)$ has asymptotics
\[
\mathcal D (\psi, c, \eps, \sigma_3) = 
\begin{pmatrix}
	c - 1 + \mathcal O(\eps, \sigma_3 \ln \sigma_3) \\
	\psi - c^{-1} + \mathcal O(\eps, \sigma_3 \ln \sigma_3)
\end{pmatrix}.
\]
It is clear from this expression that $\mathcal D(1, 1, 0, 0) = 0$ and
\begin{equation}
	\label{eq:Jacobian_R3}
	\frac{\partial \mathcal D}{\partial (\psi, c)} \left( 1, 1, 0, 0 \right) = 
	\begin{pmatrix}
		0 & 1 \\
		1 & 1 
	\end{pmatrix} 
\end{equation}
which is non-singular with determinant $-1$. Thus, by the implicit function theorem, there exists an $\eps_0 > 0$, a $\sigma_{3,0} > 0$ and locally unique $C^0$-functions $\bar \psi : [0,\eps_0) \times [0,\sigma_{3,0}) \to \R$ and $\bar c : [0,\eps_0) \times [0,\sigma_{3,0}) \to \R$ such that
\[
\mathcal D(\bar \psi(\eps, \sigma_3), \bar c(\eps, \sigma_3), \eps, \sigma_3) = 0 
\]
for all $(\eps, \sigma_3) \in [0,\eps_0) \times [0,\sigma_{3,0})$, with
\[
\bar \psi(0,0) = 1 , \qquad
\bar c(0,0) = 1 .
\]
The existence the strong heteroclinic connection described by Theorem \ref{thm:main_3} when $c = \bar c(\eps, \sigma_3)$ follows directly from from this fact. The remaining assertions follow along similar lines to the proof of Theorem \ref{thm:main_0}, so we omit the details here for brevity.
\end{proof}

\section{Discussion and Outlook}
\label{sec:conclusion}

One of the primary motivations for this work was to demonstrate the use and applicability of recent advances within the field of GSPT in the context of an important and well-known application. In an effort to understand the existence and characteristics of travelling waves in \eqref{eq:main_original}, we identified a total of 5 distinct asymptotic regions $\mathcal R_i$ of the $(\eps, \sigma)$-plane, each with a distinct singular limit. This included three different regions in the neighbourhood $\mathcal U$ for which both $\eps$ and $\sigma$ are small; namely, $\mathcal R_1$, $\mathcal R_2$ and $\mathcal R_3$. It worth reiterating that the number of regions in $\mathcal U$ is not known a priori, and will in general vary depending on the application. In this work, we followed the approach put forward in \cite{Baumgartner2024}, applying a preliminary blow-up of $(\eps, \sigma) = (0,0)$ in the parameter space. This led naturally to the local parameter charts $\mathcal P_1$ and $\mathcal P_3$ that were well-suited to the asymptotic analyses in regions $\mathcal R_1$ and $\mathcal R_3$ respectively. Throughout the course of the analysis itself, we encountered an extensive number of analytical obstacles due to e.g.~slow-fast dynamics beyond the standard form, nested slow manifolds, a singular exponential nonlinearity, and, of course, the presence of two independent small parameters. What is significant in the author's opinion is that not so long ago, any one of these obstacles could have been significant enough to make analytical progress seem insurmountable. Nowadays, thanks to significant contributions by many authors over the past two decades or so (many of whom are cited herein), much more is possible.

With regards to the existence problem in the ZFK system \eqref{eq:main_original} in particular, the primary contributions of this work were summarised in Figures \ref{fig:par_plane_regions}-\ref{fig:par_plane_regions_new}. In particular:
\begin{itemize}
	\item Theorem \ref{thm:main_0} extends and complements existing results from \cite{Berestycki1985}, and provides additional grounding for formal asymptotic results based on HAEA. It covers existence of travelling waves in $\mathcal R_4$, and shows that the minimum wave speed satisfies $\bar c \sim 1 / \sqrt{\eps}$ as $\sigma \to 0$ in this regime.
	\item Theorem \ref{thm:main_1} extends the existence results from \cite{Ghazaryan2012}, which hold in $\mathcal R_0$, to the sector $\mathcal R_1$. This includes a novel rigorous asymptotic estimate for the minimum wave speed $c = \sqrt{\sigma} \bar c(\eps_1,\sigma)$, where $\bar c(0,0) = 1 / \sqrt{2}$. Moreover, we showed that $\bar c$ is a continuous function of $\sigma$ and a $C^k$ function of the \textit{ratio} $\eps_1 = \eps / \sigma$.
	\item Theorem \ref{thm:main_3} extends the existence results obtained in $\mathcal R_4$, described above, to the sector $\mathcal R_3$. This includes a novel rigorous asymptotic estimate for the minimum wave speed $c = \sqrt{\eps} \bar c(\eps, \sigma_3)$, where $\bar c(0,0) = 1$. 
\end{itemize}
The relatively systematic nature of the approach put forward in \cite{Baumgartner2024}, which was adopted herein, also makes it clear where the gaps are. The most obvious omission here is that no candidate heteroclinic orbit has been presented for the limiting problem associated with region $\mathcal R_2$, where $\eps \sim \sigma$. Although it is possible to fully resolve the relevant regions of phase space with the same geometric blow-up adopted in the $\mathcal R_1$ analysis, the author was unable to find an explicit parameterisation for a suitable orbit segment in the reactive-diffusive zone; recall the `missing branch' indicated with question marks in Figure \ref{fig:par_plane_regions_new}.
One would hope that by addressing this gap, all 5 of the asymptotic regions $\mathcal R_i$ in Figures \ref{fig:par_plane_regions}-\ref{fig:par_plane_regions_new} could be shaded blue. The question of whether or not this is possible remains for future work.

\section*{Acknowledgements}

This work built heavily upon earlier work and conversations with Kristian Uldall Kristiansen and Peter Szmolyan, and would not have been possible without it. I am particularly grateful to Lukas Baumgartner and Peter Szmolyan for teaching me most of what I know about problems with multiple small parameters during my time as a postdoc at TU Wien, and to Kristian Uldall Kristiansen for thorough and constructive suggestions during the final stages of preparation. Many of the results obtained herein, including Theorem \ref{thm:main_3}, would not have been possible if it were not for Kristian's thoughtful suggestions. Finally, the author acknowledges the use of ChatGPT (OpenAI, GPT-6) for checking calculations, finding typos and literature search purposes.

\bibliographystyle{siam}
\bibliography{references}

@article{Kristiansen2020,
	author = {Kristiansen, K Uldall},
	journal = {Nonlinearity},
	number = {6},
	pages = {2960--3037},
	publisher = {IOP Publishing},
	title = {A new type of relaxation oscillation in a model with rate-and-state friction},
	volume = {33},
	year = {2020}}

@article{Kristiansen2026,
	author = {Kristiansen, Kristian Uldal and Szmolyan, Peter},
	journal = {arXiv preprint arXiv:2611.23117},
	title = {Tropicalization and slow manifolds: A case study of the {M}ichaelis--{M}enten reaction},
	year = {2026}}

@article{Berestycki1985,
	author = {Berestycki, Henri and Nicolaenko, Basil and Scheurer, Bruno},
	journal = {SIAM Journal on Mathematical Analysis},
	number = {6},
	pages = {1207--1242},
	publisher = {SIAM},
	title = {Traveling wave solutions to combustion models and their singular limits},
	volume = {16},
	year = {1985}}

@article{Gasser2016,
	author = {Gasser, Ingenuin and Szmolyan, Peter and W{\"a}chtler, Johannes},
	journal = {SIAM Journal on Mathematical Analysis},
	number = {2},
	pages = {1400--1422},
	publisher = {SIAM},
	title = {Existence of {C}hapman--{J}ouguet Detonation and Deflagration Waves},
	volume = {48},
	year = {2016}}

@article{Gasser1993,
	author = {Gasser, Ingenuin and Szmolyan, Peter},
	journal = {SIAM Journal on Journal on Mathematical Analysis},
	number = {4},
	pages = {968--986},
	publisher = {SIAM},
	title = {A geometric singular perturbation analysis of detonation and deflagration waves},
	volume = {24},
	year = {1993}}

@article{Brauner2026,
	author = {Brauner, Claude-Michel and Jing, Jinlong and Roussarie, Robert},
	journal = {arXiv preprint arXiv:2602.18841},
	title = {Slow-fast system in {R}osales-{M}ajda combustion model with fractional order kinetics},
	year = {2026}}

@article{Clavin1985,
	author = {Clavin, Paul},
	journal = {Progress in energy and combustion science},
	number = {1},
	pages = {1--59},
	publisher = {Elsevier},
	title = {Dynamic behavior of premixed flame fronts in laminar and turbulent flows},
	volume = {11},
	year = {1985}}

@article{Weber1997,
	author = {Weber, RO and Mercer, GN and Sidhu, HS and Gray, BF},
	journal = {Proceedings: Mathematical, Physical and Engineering Sciences},
	pages = {1105--1118},
	publisher = {JSTOR},
	title = {Combustion waves for gases ({$\text{Le}= 1$}) and solids ({$\text{Le} \to \infty$})},
	year = {1997}}

@article{Jelbart2026b,
	author = {Baumgartner, Lukas and Jelbart, Samuel},
	journal = {arXiv preprint arXiv:2607.14716},
	title = {Different Singular Limits in a Gene Regulatory Network with Multiple Small Parameters},
	year = {2026}}

@article{Jelbart2026,
	author = {Jelbart, Samuel and Kristiansen, Kristian Uldall and Szmolyan, Peter},
	journal = {Journal of Mathematical Biology},
	number = {1},
	pages = {23},
	publisher = {Springer},
	title = {Switching, multiple time-scales and geometric blow-up in a low-dimensional gene regulatory network},
	volume = {92},
	year = {2026}}

@incollection{Clavin1984,
	author = {Clavin, Paul and Li{\~n}{\'a}n, Amable},
	booktitle = {Nonequilibrium cooperative phenomena in physics and related fields},
	pages = {291--338},
	publisher = {Springer},
	title = {Theory of gaseous combustion},
	year = {1984}}

@article{Ghazaryan2009b,
	author = {Ghazaryan, Anna and Jones, Christopher},
	journal = {Discrete and Continuous Dynamical Systems, Series A},
	number = {3},
	title = {On the stability of high {L}ewis number combustion fronts},
	volume = {24},
	year = {2009}}

@article{Ghazaryan2009,
	author = {Ghazaryan, Anna},
	journal = {Indiana University Mathematics Journal},
	pages = {181--212},
	publisher = {JSTOR},
	title = {Nonlinear stability of high {L}ewis number combustion fronts},
	year = {2009}}

@article{Zeldovich1938,
	author = {Zeldovich, Ya B and Frank-Kamenetskii, DA},
	journal = {Journal of Physical Chemistry},
	pages = {100--105},
	title = {Theory of thermal flame propagation (in {R}ussian)},
	volume = {12},
	year = {1938}}

@article{Popovic2024,
	author = {Popovi{\'c}, Nikola and Miao, Zhouqian},
	journal = {Topics in Multiple Time Scale Dynamics},
	pages = {151},
	publisher = {American Mathematical Society},
	title = {The effect of a cut-off on a model of invasion with dispersive variability},
	volume = {806},
	year = {2024}}

@inproceedings{Popovic2011,
	author = {Popovi{\'c}, N},
	booktitle = {Journal of Physics: Conference Series},
	number = {1},
	organization = {IOP Publishing},
	pages = {012023},
	title = {A geometric classification of traveling front propagation in the {N}agumo equation with cut-off},
	volume = {268},
	year = {2011}}

@article{Popovic2007,
	author = {Popovic, Nikola},
	journal = {Contemporary Mathematics},
	pages = {187},
	publisher = {Providence, RI; American Mathematical Society; 1999},
	title = {Front speeds, cut-offs, and desingularization: a brief case study},
	volume = {440},
	year = {2007}}

@article{Dumortier2010,
	author = {Dumortier, Freddy and Popovi{\'c}, Nikola and Kaper, Tasso J},
	journal = {Physica D: Nonlinear Phenomena},
	number = {20-22},
	pages = {1984--1999},
	publisher = {Elsevier},
	title = {A geometric approach to bistable front propagation in scalar reaction--diffusion equations with cut-off},
	volume = {239},
	year = {2010}}

@book{Williams1985,
	author = {Williams, Forman A},
	publisher = {CRC Press},
	title = {Combustion theory},
	year = {1985}}

@book{Buckmaster1982,
	author = {Buckmaster, John David and Ludford, Geoffrey Stuart Stephen},
	publisher = {Cambridge University Press},
	title = {Theory of laminar flames},
	year = {1982}}

@article{Ghazaryan2012,
	author = {Ghazaryan, Anna and Jones, Christopher},
	journal = {Mathematics and Computers in Simulation},
	number = {6},
	pages = {1133--1141},
	publisher = {Elsevier},
	title = {On the existence of high {L}ewis number combustion fronts},
	volume = {82},
	year = {2012}}

@article{Balasuriya2007,
	author = {Balasuriya, Sanjeeva and Gottwald, Georg and Hornibrook, John and Lafortune, Stephane},
	journal = {SIAM Journal on Applied Mathematics},
	number = {2},
	pages = {464--486},
	publisher = {SIAM},
	title = {High {L}ewis number combustion wavefronts: a perturbative {M}elnikov analysis},
	volume = {67},
	year = {2007}}

@article{deMaesschalck2016,
	author = {De Maesschalck, Peter and Schecter, Stephen},
	journal = {Journal of Differential Equations},
	number = {8},
	pages = {6697--6715},
	publisher = {Elsevier},
	title = {The entry--exit function and geometric singular perturbation theory},
	volume = {260},
	year = {2016}}

@book{Clavin2016,
	author = {Clavin, Paul and Searby, Geoff},
	publisher = {Cambridge University Press},
	title = {Combustion waves and fronts in flows: flames, shocks, detonations, ablation fronts and explosion of stars},
	year = {2016}}

@article{Jelbart2025b,
	author = {Jelbart, Samuel and Kristiansen, Kristian Uldall and Szmolyan, Peter},
	journal = {SIAM Journal on Applied Dynamical Systems},
	number = {1},
	pages = {530--556},
	publisher = {SIAM},
	title = {Traveling Waves and Exponential Nonlinearities in the {Z}eldovich--{F}rank-{K}amenetskii Equation},
	volume = {24},
	year = {2025}}

@article{Baumgartner2024,
	author = {Baumgartner, Lukas and Szmolyan, Peter},
	journal = {Studies in Applied Mathematics},
	number = {2},
	pages = {e70020},
	publisher = {Wiley Online Library},
	title = {A Multiparameter Singular Perturbation Analysis of the {R}obertson Model},
	volume = {154},
	year = {2025}}

@article{Kristiansen2019c,
	author = {Kristiansen, K Uldall},
	journal = {Journal of Nonlinear Science},
	number = {6},
	pages = {2463--2511},
	publisher = {Springer},
	title = {The regularized visible fold revisited},
	volume = {30},
	year = {2020}}

@article{Kuehn2022b,
	author = {Kuehn, Christian and Berglund, Nils and Bick, Christian and Engel, Maximilian and Hurth, Tobias and Iuorio, Annalisa and Soresina, Cinzia},
	journal = {Physica D: Nonlinear Phenomena},
	pages = {133105},
	publisher = {Elsevier},
	title = {A general view on double limits in differential equations},
	volume = {431},
	year = {2022}}

@article{Kristiansen2024,
	author = {Kristiansen, K Uldall},
	journal = {Journal of Nonlinear Science},
	number = {1},
	pages = {6},
	publisher = {Springer},
	title = {Blowup analysis of a hysteresis model based upon singular perturbations},
	volume = {34},
	year = {2024}}

@article{deMaesschalck2011,
	author = {De Maesschalck, Peter and Dumortier, Freddy},
	journal = {Journal of Differential Equations},
	number = {2},
	pages = {1000--1025},
	publisher = {Elsevier},
	title = {Slow--fast {B}ogdanov--{T}akens bifurcations},
	volume = {250},
	year = {2011}}

@article{Jelbart2022c,
	author = {Jelbart, Samuel and Kristiansen, K Uldall and Szmolyan, Peter and Wechselberger, Martin},
	journal = {Journal of Dynamics and Differential Equations},
	number = {3},
	pages = {1823--1875},
	publisher = {Springer},
	title = {Singularly perturbed oscillators with exponential nonlinearities},
	volume = {34},
	year = {2022}}

@article{Bossolini2017b,
	author = {Bossolini, Elena and Br{\o}ns, Morten and Kristiansen, Kristian Uldall},
	journal = {Nonlinearity},
	number = {7},
	pages = {2805},
	publisher = {IOP Publishing},
	title = {Singular limit analysis of a model for earthquake faulting},
	volume = {30},
	year = {2017}}

@book{Dumortier1996,
	author = {Dumortier, Freddy and Roussarie, Robert},
	number = {577},
	publisher = {American Mathematical Society},
	series = {Memoirs of the American Mathematical Society},
	title = {Canard cycles and center manifolds},
	year = {1996}}

@article{Fenichel1979,
	author = {Fenichel, Neil},
	journal = {Journal of Differential Equations},
	number = {1},
	pages = {53--98},
	publisher = {Elsevier},
	title = {Geometric singular perturbation theory for ordinary differential equations},
	volume = {31},
	year = {1979}}

@incollection{Jones1995,
	address = {Berlin},
	author = {Jones, Christopher KRT},
	booktitle = {Dynamical systems (Montecatini Terme, 1994)},
	pages = {44--118},
	publisher = {Springer},
	series = {Lecture Notes in Mathematics},
	title = {Geometric singular perturbation theory},
	volume = {1609},
	year = {1995}}

@article{Kristiansen2017,
	author = {Kristiansen, Kristian Uldall},
	journal = {Nonlinearity},
	number = {5},
	pages = {2138},
	publisher = {IOP Publishing},
	title = {Blowup for flat slow manifolds},
	volume = {30},
	year = {2017}}

@article{Krupa2001a,
	author = {Krupa, Martin and Szmolyan, Peter},
	journal = {SIAM Journal on Mathematical Analysis},
	number = {2},
	pages = {286--314},
	publisher = {SIAM},
	title = {Extending geometric singular perturbation theory to nonhyperbolic points---fold and canard points in two dimensions},
	volume = {33},
	year = {2001}}

@book{Kuehn2015,
	address = {Berlin},
	author = {Kuehn, Christian},
	publisher = {Springer},
	series = {Applied Mathematical Sciences},
	title = {Multiple time scale dynamics},
	volume = {191},
	year = {2015}}

@incollection{Wechselberger2019,
	address = {New York},
	author = {Wechselberger, Martin},
	booktitle = {Frontiers in Applied Dynamical Systems: Reviews and Tutorials},
	isbn = {9783030363987},
	publisher = {Springer International Publishing},
	title = {Geometric singular perturbation theory beyond the standard form},
	volume = {6},
	year = {2020}}

@book{Wiggins2013,
	address = {New York},
	author = {Wiggins, Stephen},
	publisher = {Springer Science \& Business Media},
	title = {Normally hyperbolic invariant manifolds in dynamical systems},
	volume = {105},
	year = {1994}}

\end{document}